\documentclass[11pt,a4paper]{amsart}
\usepackage[T1]{fontenc}
\usepackage{lmodern}
\usepackage{amsmath,amssymb,mathtools,extarrows}
\usepackage{mathrsfs}
\usepackage[left=2.7cm, right=2.7cm, top=2.6cm, bottom=2.6cm]{geometry}

\usepackage{microtype,booktabs,array,enumitem}
\usepackage{needspace}
\usepackage{xcolor}
\usepackage[colorlinks=true,linkcolor=blue!50!black,citecolor=blue!50!black,urlcolor=blue!50!black]{hyperref}
\hypersetup{
  colorlinks=false,
  pdfborder={0 0 0.7},
  linkbordercolor={1 0 0},
  citebordercolor={0 1 0}
}
\hypersetup{pdftitle={Right derivatives of ECH spectral invariants and applications},pdfauthor={Huagui Duan and Jiahui Ma}}
\setlist[enumerate]{label=\textup{(\roman*)},leftmargin=2em}
\newtheorem{theorem}{Theorem}[section]
\newtheorem{lemma}[theorem]{Lemma}
\newtheorem{proposition}[theorem]{Proposition}
\newtheorem{corollary}[theorem]{Corollary}
\theoremstyle{definition}
\newtheorem{definition}[theorem]{Definition}
\theoremstyle{remark}
\newtheorem{remark}[theorem]{Remark}
\theoremstyle{definition}
\newtheorem{example}[theorem]{Example}
\numberwithin{equation}{section}

\newcommand{\Z}{\mathbb Z}

\newcommand{\R}{\mathbb R}
\newcommand{\C}{\mathbb C}

\title[ECH Spectral Invariants of Zoll Contact Forms]{Right derivatives of ECH spectral invariants and applications}
\author{Huagui Duan}
\address{Huagui Duan, School of Mathematics, Jilin University, Changchun, Jilin, 130012, P. R. China}
\email{duanhg@nankai.edu.cn}
\author{Jiahui Ma}
\address{Jiahui Ma, School of Mathematical Sciences, Nankai University, Tianjin 300071, P. R. China}
\email{1120250033@mail.nankai.edu.cn}
\date{}
\subjclass[2020]{53D42, 37J55, 53D10}
\keywords{ECH spectral invariants, Zoll contact forms, right derivatives, equidistribution}
\begin{document}
\begin{abstract}
	We establish the existence of right derivatives of embedded contact homology (ECH) spectral invariants of Zoll contact forms on closed connected three-manifolds for all nonzero ECH classes with positive spectral invariant, and express them in terms of the critical values of the orbit average of the initial conformal variation.
		
	As a first application, we derive an exact representation of finitely many contact volume integrals in terms of the G\^ateaux derivatives of the resulting right derivative functionals, simultaneously for all such classes. This yields an equidistribution result for closed Reeb orbits. As a second application, we characterize the oddness of infinitesimal conformal variations of the round two-sphere through the vanishing of the derivative of either of two fixed ECH spectral invariants of minimal positive action, thereby providing an alternative proof of Funk's classical necessary condition for Zoll deformations with fixed common minimal period.
\end{abstract}
\maketitle


\tableofcontents

\section{Introduction and main results}
\subsection{Introduction}
Embedded contact homology (ECH) provides a family of spectral invariants that relate the dynamics of Reeb flows to the geometry and topology of contact three-manifolds. These invariants have played an important role in the study of symplectic embeddings, the existence and multiplicity of closed Reeb orbits \cite{Hutchings2011, Hutchings2014, CristofaroGardinerHutchings2016, CristofaroGardinerHutchingsRamos2015, Irie2015,Irie2021}.

Let $(Y,\lambda)$ be a closed connected contact three-manifold and write $\xi=\ker\lambda$. To each nonzero class $\zeta\in\mathrm{ECH}(Y,\xi)$, one associates an ECH spectral invariant $c_\zeta^{\mathrm{ECH}}(Y,\lambda)$. By spectrality, this invariant is realized as the total symplectic action of an orbit set of $\lambda$. Moreover, ECH spectral invariants satisfy monotonicity, conformality and $C^0$-continuity \cite{Hutchings2011, Hutchings2014, Hutchings2024}. In particular, they are well defined even when the contact form is degenerate.

A fundamental connection between ECH spectral invariants and contact volume is provided by the ECH volume theorem of Cristofaro-Gardiner, Hutchings and Ramos \cite{CristofaroGardinerHutchingsRamos2015}. More precisely, let $\Gamma\in H_1(Y;\mathbb Z)$ be such that $c_1(\xi)+2\operatorname{PD}(\Gamma)$ is torsion, and fix an absolute $\mathbb Z$-grading $I$ on $\mathrm{ECH}(Y,\xi,\Gamma)$. For any sequence of nonzero homogeneous classes $\{\zeta_k\}_{k\geq1}$ in $\mathrm{ECH}(Y,\xi,\Gamma)$ satisfying $\lim_{k\to\infty}I(\zeta_k)=+\infty$, one has
$$\lim_{k\to\infty}\frac{c_{\zeta_k}^{\mathrm{ECH}}(Y,\lambda)^2}{I(\zeta_k)}=\operatorname{vol}(Y,\lambda):=\int_Y\lambda\wedge\mathrm{d}\lambda.$$
Thus the asymptotic behaviour of ECH spectral invariants determines the contact volume.

The ECH volume theorem has important consequences for the distribution of closed Reeb orbits. Using this theorem, Irie \cite{Irie2015} proved that, for a $C^\infty$-generic contact form on a closed contact three-manifold, the union of closed Reeb orbits is dense. He also established the corresponding density result for closed geodesics for a $C^{\infty}$-generic Riemannian metric on a closed surface.

Motivated by the work of Marques, Neves and Song \cite{MarquesNevesSong2019} on the equidistribution of minimal hypersurfaces, Irie \cite[Theorem~1.1]{Irie2021} subsequently proved that, for a $C^\infty$-generic contact form $\lambda$, there exists a sequence of positive Reeb currents converging weakly to $\mathrm{d}\lambda$. As a consequence, he obtained an equidistributed sequence of simple closed Reeb orbits \cite{Irie2021}.

An important ingredient in Irie's argument is a formula for the derivatives of ECH spectral invariants under perturbations of contact forms \cite[Lemma~3.4]{Irie2021}. This formula expresses these derivatives in terms of positive Reeb currents. More precisely, consider a smooth finite-dimensional family of contact forms $\{\lambda_\tau\}$ defining the same contact structure. Suppose that $\lambda_{\tau^0}$ is nondegenerate and that the function $\tau\longmapsto c_\zeta^{\mathrm{ECH}}(Y,\lambda_\tau)$ is differentiable at $\tau^0$. By \cite{Irie2021}, there exists a positive Reeb current $C$ with integer multiplicities such that
$$C(\lambda_{\tau^0})=c_\zeta^{\mathrm{ECH}}(Y,\lambda_{\tau^0}),\qquad\left.\frac{\partial}{\partial\tau_i}c_\zeta^{\mathrm{ECH}}(Y,\lambda_\tau)\right|_{\tau=\tau^0}=C\left(\left.\frac{\partial}{\partial\tau_i}\lambda_\tau\right|_{\tau=\tau^0}\right)$$
for every parameter direction $\tau_i$. This formula connects the infinitesimal variation of an ECH spectral invariant with the closed Reeb orbits realizing its spectral value.

The variational argument to equidistribution has also been developed in several related settings. Using ECH spectral invariants, H.~Liu and L.~Liu \cite{LiuLiu2025} established equidistribution results for closed geodesics on closed surfaces equipped with generic Finsler, symmetric Finsler or Riemannian metrics. In the setting of area-preserving surface diffeomorphisms, Prasad \cite{Prasad2024} proved a generic equidistribution theorem for periodic orbits using periodic Floer homology.

Another direction in the study of spectral invariants concerns the characterization of contact forms whose Reeb orbits are all closed. A contact form is called \emph{Besse} if all its Reeb orbits are closed, and \emph{Zoll} if, in addition, all its Reeb orbits have the same minimal period. The geometry and dynamics of such contact forms have been studied from several perspectives \cite{BoothbyWang1958,Besse1978, CristofaroGardinerMazzucchelli2020, GinzburgGurelMazzucchelli2021, AbbondandoloBenedetti2023}.

Cristofaro-Gardiner and Mazzucchelli \cite{CristofaroGardinerMazzucchelli2020} established a spectral characterization of Besse contact forms in dimension three. In particular, they proved that a contact form $\lambda$ is Besse if there exists a class $\sigma\in\mathrm{ECH}(Y,\xi)$ with $U\sigma\neq0$ such that
$$c_\sigma^{\mathrm{ECH}}(Y,\lambda) =	c_{U\sigma}^{\mathrm{ECH}}(Y,\lambda),$$
where $U$ denotes the $U$-map in ECH. Related spectral characterizations of Besse and Zoll Reeb flows on convex contact spheres were obtained by Ginzburg, G\"urel and Mazzucchelli \cite{GinzburgGurelMazzucchelli2021} using $S^1$-equivariant spectral invariants.

The ECH of prequantization bundles provides an important setting for the study of Zoll contact forms. Indeed, by the Boothby--Wang construction \cite{BoothbyWang1958}, the Reeb flow of a Zoll contact form on a closed three-manifold induces a principal $S^1$-bundle over a closed symplectic surface. After a suitable normalization, the contact form can be regarded as a connection form on this bundle.

The computation of ECH for nontrivial circle bundles over closed surfaces was first studied by Farris \cite{Farris2011}. Building on his work, Nelson and Weiler \cite{NelsonWeiler2023} computed the embedded contact homology of prequantization bundles over closed symplectic surfaces. An important ingredient in their computation is the use of Morse functions on the base surface to perturb the contact form. More precisely, they showed that, for a prescribed action bound and a sufficiently small perturbation, every closed Reeb orbit below this bound projects to a critical point of the perturbing Morse function \cite{NelsonWeiler2023}.

The computation of ECH spectral invariants for prequantization bundles has also attracted considerable attention. Ferreira and Ramos \cite{FerreiraRamos2022} computed the ECH capacities of the unit disk cotangent bundles of the standard round two-sphere and the standard real projective plane. By computing the ECH cobordism maps induced by disk prequantization bundles, Chen \cite{Chen2026} obtained explicit formulas for the ECH spectrum of prequantization bundles over the two-sphere and partial results for those over the two-torus. These computations also yield obstructions to symplectic embeddings of balls into disk prequantization bundles.

Another important development concerns the spectral characterization of Zoll contact forms on lens spaces. Fernandes and Ferreira \cite{FernandesFerreira2025} proved that a contact form $\lambda$ on $Y=L(p,1)$ is Zoll if and only if there exists a class $\sigma\in\mathrm{ECH}(Y,\xi)$ with $U\sigma\neq0$
such that
$$c_\sigma^{\mathrm{ECH}}(Y,\lambda)=c_{U\sigma}^{\mathrm{ECH}}(Y,\lambda)=\mathcal A_{\min}(Y,\lambda),$$
where $\mathcal A_{\min}(Y,\lambda)$ denotes the minimal symplectic action of a closed Reeb orbit of $\lambda$.

These results motivate the study of the first-order behaviour of ECH spectral invariants under smooth deformations of Zoll contact forms. A difficulty arises from the degeneracy of the Reeb flow. Indeed, if $\lambda$ is Zoll with common minimal Reeb period $T_0$, then
$$\varphi_\lambda^{T_0}=\mathrm{id}_Y.$$
Consequently, every closed Reeb orbit of $\lambda$ is degenerate. Moreover, by spectrality, every ECH spectral invariant belongs to the discrete set $T_0\mathbb Z_{\geq0}$. A positive spectral value may therefore be realized by many different orbit sets. In particular, the nondegeneracy assumption in \cite{Irie2021} is not satisfied.

This leads to the following question.

\medskip
\noindent
\textbf{Question.}
\textit{For a nonzero class $\zeta\in \mathrm{ECH}(Y,\xi)$ with positive spectral invariant, given a smooth one-parameter family of contact forms $\lambda_\varepsilon=e^{f_\varepsilon}\lambda$ with $f_0\equiv0$ and $\lambda$ Zoll, does the function $$\varepsilon\longmapsto c_\zeta^{\mathrm{ECH}}(Y,\lambda_\varepsilon)$$ admit one-sided derivatives at $\varepsilon=0$? If so, how are these derivatives determined by the initial variation of the contact form and the Reeb dynamics of $\lambda$?}

\medskip

In this paper, we answer this question for every nonzero ECH class with positive spectral invariant. We prove that the right derivative exists and depends only on the average of the initial conformal variation along the Reeb orbits of $\lambda$. More precisely, it is given by a sum of critical values of the orbit average, counted with multiplicities and multiplied by the common minimal Reeb period. 

We present two applications of these results. First, we express finitely many contact volume integrals exactly in terms of G\^ateaux derivatives of the functionals determined by the right derivatives of ECH spectral invariants. This construction also yields weak convergence of positive Reeb currents and a sequence of pairwise distinct equidistributed simple closed Reeb orbits.

Second, we obtain a spectral characterization of the oddness of the initial conformal variation of the standard round two-sphere. As a consequence, we give an alternative proof of Funk's classical necessary condition for conformal Zoll deformations with fixed common minimal period \cite{Funk1913}.

\subsection{Main results}
Let $(Y,\lambda)$ be a closed connected contact three-manifold, and write $\xi=\ker\lambda$. Assume that $\lambda$ is Zoll, and denote by $T_0>0$ the common minimal period of its Reeb orbits. The Reeb flow of $\lambda$ induces a smooth action of $S^1=\mathbb{R}/(T_0\mathbb{Z})$ on $Y$ given by
$$ S^1\times Y \rightarrow Y,\qquad ([t],y)\mapsto [t]\cdot y:=\varphi_{\lambda}^{t}(y).$$
Since every orbit has minimal period $T_0$, the action is free. Thus the orbit space $\Sigma:=Y/S^1$ is a smooth compact surface, and the orbit projection $b$ defines a principal $S^1$-bundle
$$S^1\longrightarrow Y\xrightarrow{\ b\ }\Sigma$$
as in the Boothby--Wang construction \cite[Theorem~2]{BoothbyWang1958}, which satisfies $b\circ\varphi_{\lambda}^t=b$. Let $\omega\in\Omega^2(\Sigma)$ be the symplectic form determined by
$$b^*\omega=\mathrm{d}\lambda.$$

Throughout this paper, ECH is taken with coefficients in $\Z/2$. For every nonzero class $\zeta\in\mathrm{ECH}(Y,\xi)$, denote by $c_\zeta^{\mathrm{ECH}}(Y,\lambda)$ the corresponding ECH spectral invariant. Since $\lambda$ is Zoll, spectrality implies that every positive ECH spectral invariant of $(Y,\lambda)$ is a positive integer multiple of $T_0$.

Let $f:\R\times Y \rightarrow \R$ be smooth with $f(0,y)=0$, and set
\begin{equation}\label{eq:f-H-F}
	\begin{alignedat}{2}
		f_{\varepsilon}(y)&:=f(\varepsilon,y),\qquad  &H&:=\left.\frac{\partial f_{\varepsilon}}{\partial\varepsilon}\right|_{\varepsilon=0},\\[0.5ex]
		F&:\Sigma\rightarrow \R,\qquad &F(b(y))&=\frac{1}{T_0}\int_0^{T_0} H\bigl(\varphi_{\lambda}^t(y)\bigr)\,dt.
	\end{alignedat}
\end{equation}
Consider a smooth one-parameter family of contact forms
$$\{\lambda_{\varepsilon}=e^{f_{\varepsilon}}\lambda\}_{\varepsilon\in\R}.$$

Our first main result shows that ECH spectral invariants admit right derivatives for Zoll contact forms and provides an explicit formula for these derivatives in terms of the critical values of the orbit average $F$.

\begin{theorem}
	\label{thm:ECH-right-derivative}
	Let $\zeta\in\mathrm{ECH}(Y,\xi)$ be a nonzero class satisfying
	$$c_\zeta^{\mathrm{ECH}}(Y,\lambda)=m_\zeta T_0$$
	for some integer $m_\zeta\geq1$. Then the function $\varepsilon\mapsto c_\zeta^{\mathrm{ECH}} (Y,\lambda_\varepsilon)$ admits a right derivative at $\varepsilon=0$. This derivative depends only on $F$ and is given by
	\begin{equation}\label{eq:ECH-right-derivative}
		a_\zeta(F):=\left.\frac{\mathrm{d}}{\mathrm{d}\varepsilon}c_\zeta^{\mathrm{ECH}}(Y,\lambda_\varepsilon)\right|_{\varepsilon=0^+}=T_0\sum_{j=1}^{m_\zeta}F(p_j^\zeta),
	\end{equation}
	where $p_1^\zeta,\ldots,p_{m_\zeta}^\zeta$ are critical points of $F$, with repetitions allowed.
\end{theorem}	

Theorem~\ref{thm:ECH-right-derivative} allows us to regard the right derivatives of ECH spectral invariants as functionals $a_\zeta$ on $C^\infty(\Sigma,\mathbb R)$. We use their G\^ateaux derivatives to obtain an exact representation of contact volume integrals, which further leads to weak convergence of positive Reeb currents and an equidistribution result for closed Reeb orbits of Zoll contact forms.

Set
$$V:=\int_Y\lambda\wedge\mathrm{d}\lambda,\qquad \mathscr{E}_+(Y,\lambda):= \left\{\zeta\in\mathrm{ECH}(Y,\xi)\setminus\{0\}\;\middle|\;c_\zeta^{\mathrm{ECH}}(Y,\lambda)>0\right\}.$$
For every $\zeta\in \mathscr{E}_+(Y,\lambda)$, write
$$E_\zeta:=c_\zeta^{\mathrm{ECH}}(Y,\lambda)=m_\zeta T_0,$$
where $m_\zeta\in\mathbb Z_{>0}$. For $\psi\in C^\infty(Y,\mathbb R)$, define $F_\psi\in C^\infty(\Sigma,\mathbb R)$ by
$$F_\psi(b(y)):=\frac{1}{T_0}\int_0^{T_0}\psi\bigl(\varphi_\lambda^t(y)\bigr)\,\mathrm{d}t.$$
For $K,G\in C^\infty(\Sigma,\mathbb R)$, denote by
$$Da_\zeta(K)[G]:=\left.\frac{\mathrm{d}}{\mathrm{d}t}a_\zeta(K+tG)\right|_{t=0}$$
the G\^ateaux derivative of $a_\zeta$ at $K$ in the direction $G$, whenever it exists. For every $K\in C^\infty(\Sigma,\mathbb R)$ and every Hamiltonian diffeomorphism $\phi\in\operatorname{Ham}(\Sigma,\omega)$, set $K_\phi:=K\circ\phi^{-1}$.

\begin{theorem}
	\label{thm:contact-volume}
	Let $K\in C^\infty(\Sigma,\mathbb R)$ have finitely many critical points, and write $\operatorname{Crit}(K)=\{q_1,\ldots,q_d\}$, where $q_1,\ldots,q_d$ are pairwise distinct. Suppose that
	\begin{equation}\label{eq:distinct-critical-value-sums}
		K(q_1)-K(q_d),\ldots,K(q_{d-1})-K(q_d)\quad\text{\itshape are linearly independent over $\mathbb Q$.}
	\end{equation}
	
	For every $N\geq1$ and every $\psi_1,\ldots,\psi_N\in C^\infty(Y,\mathbb R)$ with $\psi_1\equiv1$, there exist Hamiltonian diffeomorphisms $\phi_1,\ldots,\phi_s \in\operatorname{Ham}(\Sigma,\omega)$, $1\leq s\leq dN$, and positive weights $w_1,\ldots,w_s$ with $\sum_{h=1}^s w_h=1$ such that
	\begin{equation}\label{eq:contact-volume-spectral-derivative}
		\frac1V\int_Y\psi_i\lambda\wedge\mathrm{d}\lambda	=\frac1{E_\zeta}\sum_{h=1}^s w_hDa_\zeta(K_{\phi_h})[F_{\psi_i}]
	\end{equation}
	for all $1\leq i\leq N$ and $\zeta\in\mathscr{E}_+(Y,\lambda)$.
	
	Moreover, there exists a positive Reeb current $C_N\in\mathscr{C}(Y,\lambda)$, independent of $\zeta$, such that
	\begin{equation}\label{eq:common-Reeb-current}
		C_N=\frac{V}{E_\zeta}\sum_{h=1}^s w_h C_{\phi_h}^\zeta
	\end{equation}
	for all $\zeta\in \mathscr{E}_+(Y,\lambda)$, where $C_{\phi_h}^\zeta$ is defined by \eqref{eq:ECH-Reeb-current}. In particular,
	\begin{equation}\label{eq:contact-volume-current}
		C_N(\psi_i\lambda)=\int_Y \psi_i\lambda\wedge d\lambda ,\qquad 1\leq i\leq N.
	\end{equation}
	The current $C_N$ is supported on at most $dN$ simple closed Reeb orbits, and its support can be chosen to be disjoint from any prescribed finite collection of simple closed Reeb orbits of $\lambda$.
\end{theorem}

The second application concerns the classical problem of characterizing infinitesimal conformal Zoll deformations of the round sphere. We establish a spectral characterization of the oddness of the initial conformal variation in terms of a single ECH spectral invariant and thereby obtain an alternative proof of Funk's classical necessary condition \cite{Funk1913}.

Let $M=S^2$ be equipped with the standard round metric $g_0$ of constant Gaussian curvature $1$. Set $Y:=S_{g_0}^*M$ and $\lambda:=\lambda_M|_Y$, where $\lambda_M$ is the canonical Liouville form on $T^*M$. Since $Y\cong L(2,1)$ and $\lambda$ is a Zoll contact form with common minimal period $2\pi$, by \cite{FernandesFerreira2025}, we may fix a class $\sigma\in\mathrm{ECH}(Y,\ker\lambda)$ with $U\sigma\neq0$ such that
\begin{equation}\label{eq:round-common-ECH}
	c_\sigma^{\mathrm{ECH}}(Y,\lambda) =c_{U\sigma}^{\mathrm{ECH}}(Y,\lambda)=2\pi.
\end{equation}

\begin{theorem}
	\label{thm:Funk-spectral-characterization}
	Let $\{g_\varepsilon=e^{2h_\varepsilon}g_0\}_{|\varepsilon|<\varepsilon_0}$ be a smooth one-parameter family of conformal metrics on $M$ with $h_0\equiv0$. Set
	$$H:=\left.\frac{\partial h_\varepsilon} {\partial\varepsilon}\right|_{\varepsilon=0}, \qquad\lambda_\varepsilon:=e^{h_\varepsilon\circ\pi}\lambda,$$
	where $\pi\colon Y\to M$ is the canonical projection.
	
	Then, for each $\zeta\in\{\sigma,U\sigma\}$, the following statements are equivalent.
	\begin{enumerate}
		\item The function $\varepsilon\mapsto c_\zeta^{\mathrm{ECH}}(Y,\lambda_\varepsilon)$ is differentiable at $\varepsilon=0$.
		
		\item The average of $H$ over every great circle is the same.
		
		\item There exists $c\in\mathbb R$ such that $H(q)+H(-q)=2c$ for every $q\in M$.
	\end{enumerate}
	In this case,
	\begin{equation}\label{eq:round-ECH-derivative}
		\left.\frac{\mathrm{d}}{\mathrm{d}\varepsilon}
		c_\zeta^{\mathrm{ECH}}(Y,\lambda_\varepsilon)
		\right|_{\varepsilon=0}=2\pi c.
	\end{equation}
	In particular, the derivative exists and vanishes at $\varepsilon=0$ if and only if $H$ is odd.
\end{theorem}

\smallskip\noindent
\emph{Organization.}
In Section~\ref{sec:ECH-Zoll-perturbations}, we recall the basic facts about ECH spectral invariants and establish several preliminary results concerning their behaviour under perturbations of Zoll contact forms. In Section~\ref{sec:ECH-right-derivative}, we prove Theorem~\ref{thm:ECH-right-derivative}, investigate the properties of the right derivatives, and discuss the failure of differentiability of ECH spectral invariants at Zoll contact forms.
Section~\ref{sec:contact-volume-equidistribution} is devoted to the first application of Theorem~\ref{thm:ECH-right-derivative}. We prove Theorem~\ref{thm:contact-volume}, which provides an exact representation of contact volume integrals via the right derivatives of ECH spectral invariants, and derive equidistribution results for closed Reeb orbits
of Zoll contact forms. Finally, in Section~\ref{sec:Funk}, we prove Theorem~\ref{thm:Funk-spectral-characterization} and derive, as a consequence, Funk's classical necessary condition for conformal Zoll deformations of the round sphere \cite{Funk1913}.

\medskip
\textbf{Acknowledgements.} H. Duan was partially supported by the National Natural Science Foundation of China (12631007, 12271268 and 12361141812), and both of authors were partially supported by the Natural Science Foundation of Tianjin (25JCZDJC01030).
\medskip

\textbf{AI disclosure.} ChatGPT was only used to check the calculations for potential errors and polish language. Based on its suggestion, the linear independence assumption in Theorem~\ref{thm:contact-volume} was added. The authors take full responsibility for the mathematical content of this paper.

\section{ECH spectral invariants and perturbations of Zoll contact forms}
\label{sec:ECH-Zoll-perturbations}

\subsection{Preliminaries on ECH spectral invariants}
We recall some basic facts about embedded contact homology (ECH) and ECH spectral invariants. For further background, see \cite{CristofaroGardinerHutchings2016, Hutchings2011, Hutchings2014}.

Let $(Y,\lambda)$ be a closed contact three-manifold and write $\xi=\ker\lambda$. Suppose that $\lambda$ is nondegenerate. The chain complex $\mathrm{ECC}(Y,\lambda,\Gamma,J)$ is generated by finite sets of pairs $\alpha=\{(\alpha_i,m_i)\}$, called ECH generators, where the $\alpha_i$ are distinct embedded Reeb orbits, the $m_i$ are positive integers, $m_i=1$ if $\alpha_i$ is hyperbolic, and
$$\sum_i m_i[\alpha_i]=\Gamma\in H_1(Y).$$

Let $J$ be a generic admissible almost complex structure on $\R\times Y$, and let $r$ denote the coordinate on $\R$. For two chain complex generators $\alpha$ and $\beta$, the differential coefficient $\langle \partial \alpha,\beta\rangle \in \Z/2$ is a mod $2$ count of $J$-holomorphic curves of ECH index $1$ in $\R\times Y$, modulo translation of the $\R$ coordinate, that are asymptotic as currents to $\R\times\alpha$ as $r\to\infty$ and to $\R\times\beta$ as $r\to-\infty$. 

For each $\Gamma\in H_1(Y)$, the homology of $\mathrm{ECC}(Y,\lambda,\Gamma,J)$ is independent of $J$ and the choice of nondegenerate contact form. By summing over all $\Gamma\in H_1(Y)$, one also obtains a well-defined $\Z/2$-module $\mathrm{ECH}(Y,\xi)$. (ECH can actually be defined over $\Z$, see \cite{HutchingsTaubes2009}, but $\Z/2$ coefficients are sufficient for the applications in this paper).

Assuming that $Y$ is connected, there is a degree $-2$ map
$$U:\mathrm{ECH}_*(Y,\xi,\Gamma)\rightarrow \mathrm{ECH}_{*-2}(Y,\xi,\Gamma),$$
induced by a chain map that counts ECH index $2$ curves passing through a base point $(0,z)
\in \R\times Y$, where $z\in Y$ is not contained in any Reeb orbit. The $U$ map does not depend on the choice of base point $z$ because of the connectedness of $Y$.

Recall that the symplectic action of a closed Reeb orbit $\gamma\colon\mathbb R/T\mathbb Z\to Y$ is defined by
$$\mathcal A_\lambda(\gamma):=\int_\gamma\lambda=T.$$
The symplectic action of an ECH generator $\alpha$ is
$$\mathcal{A}_{\lambda}(\alpha):=\sum_i m_i \mathcal{A}_{\lambda}(\alpha_i)=\sum_i m_i\int_{\alpha_i}\lambda.$$
The ECH differential decreases the symplectic action.  Thus, for any $l\in\mathbb R$, the generators with action strictly less than $l$ span a subcomplex $\mathrm{ECC}^l(Y,\lambda,\Gamma,J)$. Its homology is denoted by $\mathrm{ECH}^{l}(Y,\lambda,\Gamma)$. Taking the direct sum over $\Gamma\in H_1(Y;\mathbb Z)$ gives a $\Z/2$-module $\mathrm{ECH}^l(Y,\lambda)$. Inclusion of chain complexes induces a map
$$i_l:\mathrm{ECH}^l(Y,\lambda)\rightarrow \mathrm{ECH}(Y,\lambda)=\mathrm{ECH}(Y,\xi).$$

Given a nonzero class $\zeta\in\mathrm{ECH}(Y,\xi)$, there is an associated ECH spectral invariant $c_{\zeta}^{\mathrm{ECH}}(Y,\lambda)\in\R$. Set
$$c_{\zeta}^{\mathrm{ECH}}(Y,\lambda)=\inf\{l>0\mid \zeta\in\operatorname{im}i_l\}$$
when $\lambda$ is nondegenerate. For a degenerate contact form $\lambda$, choose positive smooth functions $f_n:Y\rightarrow \R$ such that $f_n\lambda$ is nondegenerate and $\lim_{n\to\infty}f_n =1$ in the $C^0$ topology. Define
$$c_{\zeta}^{\mathrm{ECH}}(Y,\lambda)=\lim_{n\to\infty}c_{\zeta}^{\mathrm{ECH}}(Y,f_n\lambda).$$
The ECH spectral invariants satisfy the following properties:
\begin{itemize}
	\item (Monotonicity)\ If $f:Y\rightarrow \R$ is a smooth function with $f\geq 1$, then $c_{\zeta}^{\mathrm{ECH}}(Y,\lambda)\leq c_{\zeta}^{\mathrm{ECH}}(Y,f\lambda)$.
	\item (Conformality)\ If $\kappa>0$ is a constant, then $c_{\zeta}^{\mathrm{ECH}}(Y,\kappa\lambda)=\kappa c_{\zeta}^{\mathrm{ECH}}(Y,\lambda)$.
	\item (Continuity)\ If $g_n:Y\rightarrow \R$ are positive smooth functions with $\lim_{n\to\infty}g_n =1$ in the $C^0$ topology, then $\lim_{n\to\infty}c_{\zeta}^{\mathrm{ECH}}(Y,g_n \lambda)=c_{\zeta}^{\mathrm{ECH}}(Y,\lambda)$.
\end{itemize}

\begin{lemma}[{\cite[Lemma~3.1]{CristofaroGardinerHutchings2016}}]
	Let $Y$ be a closed connected three-manifold, and let $\lambda$ be a (possibly degenerate) contact form on $Y$ with kernel $\xi$. Assume that $\lambda$ has only finitely many embedded Reeb orbits $\gamma_1,\ldots,\gamma_m$. Then:
	\begin{enumerate}
		\item[(a)] If $0\ne\zeta\in\mathrm{ECH}(Y,\xi)$, then $c_{\zeta}^{\mathrm{ECH}}(Y,\lambda)$ is a nonnegative integer linear	combination of $\mathcal{A}_{\lambda}(\gamma_1),\ldots,\mathcal{A}_{\lambda}(\gamma_m)$.
		\item[(b)] If $\zeta\in\mathrm{ECH}(Y,\xi)$ and $U\zeta\ne 0$, then $c_{U\zeta}^{\mathrm{ECH}}(Y,\lambda)<c_{\zeta}^{\mathrm{ECH}}(Y,\lambda)$.
	\end{enumerate}
\end{lemma}

The following lemma is an application of spectrality and $C^0$-continuity.

\begin{lemma}
	Let $(Y,\lambda)$ be a closed contact three-manifold, and write $\xi=\ker\lambda$. Let $\{\psi_t\}_{t\in[0,1]}$ be a smooth contact isotopy of $(Y,\lambda)$ with $\psi_0=\mathrm{id}_Y$. For every nonzero class $\zeta\in\mathrm{ECH}(Y,\xi)$ and every $t\in[0,1]$, we have
	\begin{equation}\label{eq:contact-isotopy-ECH}
		c_\zeta^{\mathrm{ECH}}(Y,\psi_t^*\lambda)=c_\zeta^{\mathrm{ECH}}(Y,\lambda).
	\end{equation}
\end{lemma}

\begin{proof}
	Set $\widetilde{\lambda}_t=\psi_t^*\lambda$. By the definition of contact isotopy, there exists a smooth family of functions $g_t:Y\rightarrow \R$ such that $\widetilde{\lambda}_t=e^{g_t}\lambda$. For every $t_0\in[0,1]$, we have
	$$\widetilde{\lambda}_t=e^{g_t-g_{t_0}}\widetilde{\lambda}_{t_0},\qquad \lim_{t\to t_0}e^{g_t-g_{t_0}}=1\quad\text{in }C^0(Y).$$
	By the $C^0$-continuity of ECH spectral invariants, the function
	$$\Psi(t):=c_\zeta^{\mathrm{ECH}}(Y,\widetilde{\lambda}_t)$$
	is continuous on $[0,1]$.
	
	Fix $t\in[0,1]$. For every $y\in Y$ and $\nu\in T_yY$, we have
	\begin{align*}
		\lambda_{\psi_t(y)}\bigl(d\psi_t(y)R_{\widetilde{\lambda}_t}(y)\bigr)
		&=(\widetilde{\lambda}_t)_y \bigl(R_{\widetilde{\lambda}_t}(y)\bigr)=1,\\
		(d\lambda)_{\psi_t(y)}\bigl(d\psi_t(y)R_{\widetilde{\lambda}_t}(y),d\psi_t(y)\nu\bigr)
		&=(d\widetilde{\lambda}_t)_y\bigl(R_{\widetilde{\lambda}_t}(y),\nu\bigr)=0.
	\end{align*}
	Since $d\psi_t(y)\colon T_yY\to T_{\psi_t(y)}Y$ is an isomorphism, the second identity holds with any vector in $T_{\psi_t(y)}Y$ in its second argument. The uniqueness of the Reeb vector field then gives
	$$d\psi_t(y)R_{\widetilde{\lambda}_t}(y)=R_\lambda(\psi_t(y)).$$
	Consequently, $\psi_t$ conjugates the two Reeb flows with the same time parameter $s$,
	$$\psi_t\circ\phi_{\widetilde{\lambda}_t}^{s}=\phi_\lambda^{s}\circ\psi_t.$$
	Thus the map $\gamma\mapsto\psi_t\circ\gamma$ gives a bijection from the closed Reeb orbits of $\widetilde{\lambda}_t=\psi_t^*\lambda$ to the closed Reeb orbits of $\lambda$. The corresponding actions agree by
	$$\mathcal{A}_{\widetilde{\lambda}_t}(\gamma)=\int_\gamma\widetilde{\lambda}_t=\int_\gamma\psi_t^*\lambda=\int_{\psi_t\circ\gamma}\lambda=\mathcal{A}_{\lambda}(\psi_t\circ\gamma).$$
	Thus the generalized action spectrums of $(Y,\widetilde{\lambda}_t)$ and $(Y,\lambda)$ coincide for every $t\in[0,1]$,
	$$\mathcal{A}_+(Y,\widetilde{\lambda}_t)=\mathcal{A}_+(Y,\lambda)\qquad\text{for every }t\in[0,1].$$
	By spectrality, the continuous function $\Psi$ takes values in the fixed set $\mathcal{A}_+(Y,\lambda)$, which has Lebesgue measure zero by \cite[Lemma~2.2]{Irie2015}. Hence $\Psi$ is constant. Since  $\widetilde{\lambda}_0=\lambda$, we conclude that
	$$c_\zeta^{\mathrm{ECH}}(Y,\psi_t^*\lambda)=\Psi(t)=\Psi(0)=c_\zeta^{\mathrm{ECH}}(Y,\lambda).$$
\end{proof}

\subsection{ECH spectral invariants under perturbations of Zoll contact forms}
We first recall a standard fact about conformal perturbations of a Zoll contact form by functions pulled back from its orbit space. The following statement is a direct consequence of the Reeb vector field formula in \cite{Hutchings2010} and \cite{NelsonWeiler2023}. The period formula is also a special case of \cite{AbbondandoloBenedetti2023}.

\begin{lemma}\label{lem:critical-fibres}
	Let $(Y,\lambda)$ be a closed connected contact three-manifold with $\lambda$ Zoll. Denote by $T_0>0$ the common minimal period of its Reeb orbits and by $b\colon Y\to\Sigma$ the associated principal $S^1$-bundle over the orbit surface $\Sigma$. Let $K\in C^\infty(\Sigma,\mathbb R)$ and $u\in\mathbb R\setminus\{0\}$, and set 
	$$\lambda_{u,K}=e^{u(K\circ b)}\lambda.$$
	For $ \forall\ p\in\Sigma$, the fibre $b^{-1}(p)$ is the image of a simple closed orbit of $R_{\lambda_{u,K}}$ if and only if $p$ is a critical point of $K$. In this case, the minimal period of this orbit is $T_0e^{uK(p)}$.
\end{lemma}

Lemma~\ref{lem:critical-fibres} identifies the fibres that remain closed Reeb orbits and determines their minimal periods. We now use this description to study ECH spectral invariants under small perturbations by functions on the orbit surface. The additional observation is that closed Reeb orbits with nonconstant projection have periods tending uniformly to infinity as the perturbation parameter tends to zero.

\begin{proposition}\label{pro:Zoll-critical-value-sum}
	Under the same assumptions as in Lemma~\ref{lem:critical-fibres}, write $\xi=\ker\lambda$. Fix a nonzero class $\zeta\in\mathrm{ECH}(Y,\xi)$ such that
	$$c_\zeta^{\mathrm{ECH}}(Y,\lambda)=m_{\zeta}T_0$$
	for some integer $m_{\zeta}\geq1$. Then there exists $u_{\zeta,K}>0$ such that, for every $0<u<u_{\zeta,K}$, there are critical points $p_1,\ldots,p_{m_{\zeta}}$ of $K$ satisfying
	\begin{equation}\label{eq:Zoll-critical-value-sum}
		c_\zeta^{\mathrm{ECH}}(Y,\lambda_{u,K})=T_0\sum_{j=1}^{m_{\zeta}}e^{uK(p_j)}.
	\end{equation}
	The points $p_1,\ldots,p_{m_{\zeta}}$ need not be distinct.
\end{proposition}

\begin{proof}
	Since $\Sigma$ is compact and has no boundary, $K$ attains its maximum and minimum at critical points. In particular, $\operatorname{Crit}(K)\neq\emptyset$.
	
	Let $\omega\in\Omega^2(\Sigma)$ be the symplectic form determined by $b^*\omega=\mathrm{d}\lambda$. Define the Hamiltonian vector field $X_K$ by $\iota_{X_K}\omega=-\mathrm{d}K$.
	
	We first consider the Reeb vector field of $\lambda_{u,K}$. Since $\lambda_{u,K}(R_{\lambda_{u,K}})=1$ and $\lambda_{u,K}=e^{u(K\circ b)}\lambda$, we have
	$$\lambda_y\bigl(R_{\lambda_{u,K}}(y)\bigr)=e^{-uK(b(y))},\qquad\forall y\in Y.$$
	For every $W\in\xi_y$, since $\lambda(W)=0$, we have
	$$0=\mathrm{d}\lambda_{u,K}\bigl(R_{\lambda_{u,K}},W\bigr)=-u\,\mathrm{d}K_{b(y)}(\mathrm{d}b_yW)+e^{uK(b(y))}\omega_{b(y)}\bigl(\mathrm{d}b_yR_{\lambda_{u,K}},\mathrm{d}b_yW\bigr).$$
	Since $\mathrm{d}b_y|_{\xi_y}\colon\xi_y\to T_{b(y)}\Sigma$ is an isomorphism and $\iota_{X_K}\omega=-\mathrm{d}K$, we obtain
	\begin{equation}\label{eq:Zoll-projected-Reeb-field}
		\mathrm{d}b_y\bigl(R_{\lambda_{u,K}}(y)\bigr)=V_u\bigl(b(y)\bigr),\qquad V_u:=-u e^{-uK}X_K.
	\end{equation}
	This is the standard Reeb vector field formula for a conformal perturbation by a function on
	the orbit surface.
	
	We next establish a lower bound for the periods of nonconstant periodic trajectories of $V_u$. By the Whitney embedding theorem, choose a smooth embedding $i\colon\Sigma\hookrightarrow\mathbb R^N$ for some $N$, and define
	$$\widehat V_u(i(p)):=\mathrm{d}i_p\bigl(V_u(p)\bigr).$$
	The family
	$$u^{-1}\widehat V_u(i(p))=-e^{-uK(p)}\mathrm{d}i_p\bigl(X_K(p)\bigr)$$
	extends smoothly to $u=0$. Using a fixed tubular neighbourhood projection, extend this family of vector-valued functions to a neighbourhood of $i(\Sigma)$. Multiply the extensions by a fixed smooth cutoff function that equals $1$ near $i(\Sigma)$ and has compact support in that neighbourhood, and extend the resulting functions by zero to $\mathbb R^N$. Their first spatial derivatives are uniformly bounded for $u\in[0,1]$. Consequently, there exists $C_K>0$ such that
	\begin{equation}
		\label{eq:Zoll-projected-field-Lipschitz}
		|\widehat V_u(x)-\widehat V_u(x')|\leq C_Ku\,|x-x'|
	\end{equation}
	for all $x,x'\in i(\Sigma)$ and $0<u\leq1$.
	
	Let $z\colon\mathbb R/T\mathbb Z\to\Sigma$ be a nonconstant periodic trajectory of $V_u$, and set $x=i\circ z$. Then
	$$\dot x(t)=\widehat V_u(x(t)),\qquad\int_0^T\widehat V_u(x(s))\,\mathrm{d}s=0.$$
	Set
	$$D:=\max_{s,t\in[0,T]}|x(t)-x(s)|>0.$$
	Using \eqref{eq:Zoll-projected-field-Lipschitz},
	we obtain
	$$|\dot x(t)|=\left|\frac1T\int_0^T\bigl(\widehat V_u(x(t))-\widehat V_u(x(s))\bigr)\,\mathrm{d}s \right|\leq C_KuD.$$
	Choose two points on the trajectory at distance $D$ and join them along the shorter of the two parameter intervals in $\mathbb R/T\mathbb Z$. This interval has length at most $T/2$, so
	$$D\leq\frac{T}{2}C_KuD.$$
	Since $D>0$, it follows that
	\begin{equation}\label{eq:Zoll-projected-period-bound}
		T\geq\frac{2}{C_Ku}.
	\end{equation}
	
	Write
	$$c(u):=c_\zeta^{\mathrm{ECH}}(Y,\lambda_{u,K}),\qquad L_{\zeta }^*:=(m_{\zeta}+1)T_0.$$
	By continuity of ECH spectral invariants,
	$$\lim_{u\to0}c(u)=c_\zeta^{\mathrm{ECH}}(Y,\lambda)=m_{\zeta} T_0.$$
	Hence, for all sufficiently small $u>0$,
	\begin{equation}\label{eq:Zoll-fixed-action-window}
		0<c(u)<L_{\zeta}^*,\qquad \frac{2}{C_Ku}>L_{\zeta}^*.
	\end{equation}
	If $\gamma$ is a closed Reeb orbit of $\lambda_{u,K}$ with period $T<L_{\zeta}^*$, then $z=b\circ\gamma$ satisfies
	$$\dot z=V_u(z), \qquad z(T)=z(0).$$
	Equations \eqref{eq:Zoll-projected-period-bound} and \eqref{eq:Zoll-fixed-action-window} imply that $z$ is constant. Thus every such orbit is contained in a fibre of $b$.
	
	By spectrality of ECH spectral invariants, there exists a nonempty orbit set
	$$\alpha_u=\{(\alpha_i,m^{\zeta}_i)\}_{i=1}^{r}$$
	such that
	$$c(u)=\mathcal A_{\lambda_{u,K}}(\alpha_u)=\sum_{i=1}^{r}m^{\zeta}_i\mathcal A_{\lambda_{u,K}}(\alpha_i),$$
	where the $\alpha_i$ are distinct simple closed Reeb orbits and the $m^{\zeta}_i$ are positive integers, see \cite[Section~6.1]{Hutchings2024}. Since every summand is positive and $c(u)<L_{\zeta}^*$, each $\alpha_i$ has period less than $L_{\zeta}^*$. Consequently, the image of each $\alpha_i$ is a fibre over a point $q_i\in\Sigma$.
	
	Lemma~\ref{lem:critical-fibres} now implies that every $q_i$ is a critical point of $K$ and
	$$\mathcal A_{\lambda_{u,K}}(\alpha_i)=T_0e^{uK(q_i)}.$$
	Therefore,
	\begin{equation}\label{eq:Zoll-orbit-set-action}
		c(u)=T_0\sum_{i=1}^{r}m^{\zeta}_i e^{uK(q_i)}.
	\end{equation}
	
	It remains to show that the total multiplicity equals $m_{\zeta}$. Set
	$$N^{\zeta}(u):=\sum_{i=1}^{r}m^{\zeta}_i\in\mathbb Z_{>0},\qquad B:=\|K\|_{C^0}.$$
	Equation \eqref{eq:Zoll-orbit-set-action} yields
	$$N^{\zeta}(u)T_0e^{-uB}\leq c(u)\leq N^{\zeta}(u)T_0e^{uB}.$$
	Equivalently,
	$$\frac{c(u)}{T_0}e^{-uB}\leq N^{\zeta}(u)\leq\frac{c(u)}{T_0}e^{uB}.$$
	Both bounds converge to $m_{\zeta}$ as $u\to 0^+$. After decreasing the upper bound on $u$, we therefore have
	$$m_{\zeta}-\frac12<N^{\zeta}(u)<m_{\zeta}+\frac12.$$
	Since $N^{\zeta}(u)$ is an integer, this gives $N^{\zeta}(u)=m_{\zeta}$. Listing each $q_i$ exactly $m^{\zeta}_i$ times produces critical points $p_1,\ldots,p_{m_{\zeta}}$ satisfying \eqref{eq:Zoll-critical-value-sum}. Choosing $u_{\zeta,K}>0$ sufficiently small ensures that the argument applies to every $0<u<u_{\zeta,K}$.
\end{proof}

The proof of Proposition~\ref{pro:Zoll-critical-value-sum} also gives the following uniform version. With $m_{\zeta}T_0$ fixed and $\|K\circ b\|_{C^2(Y)}$ bounded by a prescribed constant, the upper bound on $u$ can be chosen independently of both $K$ and the nonzero class $\zeta$.

\begin{corollary}\label{cor:Zoll-uniform-critical-value-sum}
	Let $(Y,\lambda)$, $T_0$, $b\colon Y\to\Sigma$, $\xi$, $\zeta$ and $m_{\zeta}$ be as in Proposition~\ref{pro:Zoll-critical-value-sum}. Fix Riemannian metrics $g_Y$ on $Y$ and $g_\Sigma$ on $\Sigma$, and denote the corresponding $C^2$ norms by $\|\cdot\|_{C^2(Y)}$ and $\|\cdot\|_{C^2(\Sigma)}$, respectively. For every $B_Y>0$, there exists $u_Y>0$ with the following property.
	
	Let $K\in C^\infty(\Sigma,\mathbb R)$ satisfy
	$$\|K\circ b\|_{C^2(Y)}\leq B_Y,$$
	and let $0<u<u_Y$. Then every closed Reeb orbit of $\lambda_{u,K}=e^{u(K\circ b)}\lambda$ of action at most $L_{\zeta}^*=(m_{\zeta}+1)T_0$ has image $b^{-1}(p)$ for some $p\in\operatorname{Crit}(K)$. 
	
	Moreover, there exist critical points $p_1,\ldots,p_{m_{\zeta}}$ of $K$, with repetitions allowed, such that
	$$c_\zeta^{\mathrm{ECH}}(Y,\lambda_{u,K})=T_0\sum_{j=1}^{m_{\zeta}} e^{uK(p_j)}.$$
\end{corollary}

\begin{proof}
	For each $x\in\Sigma$, choose an open neighbourhood $\mathcal O_x$ over which $b$ admits a smooth local section $s_x\colon\mathcal O_x\to Y$. Choose an open neighbourhood $U_x$ of $x$ such that
	$$x\in U_x\subset\overline{U_x}\subset\mathcal O_x.$$
	By compactness of $\Sigma$, there exist $x_1,\ldots,x_r\in\Sigma$ such that $\Sigma=\bigcup_{i=1}^{r}U_{x_i}$. Write
	$$U_i:=U_{x_i},\qquad \mathcal O_i:=\mathcal O_{x_i},\qquad s_i:=s_{x_i}\qquad (1\leq i\leq r).$$
	Then
	$$\Sigma=\bigcup_{i=1}^r U_i,\qquad \overline{U_i}\subset\mathcal O_i,\qquad b\circ s_i=\operatorname{id}_{\mathcal O_i}.$$
	Since $K|_{\mathcal O_i}=(K\circ b)\circ s_i$, the chain rule on the finitely many compact sets $\overline{U_i}$ gives a constant $C_b>0$, independent of $K$, such that
	$$\|K\|_{C^2(\Sigma)} \leq C_b\|K\circ b\|_{C^2(Y)} \leq C_b B_Y.$$
	Also, surjectivity of $b$ gives $\|K\|_{C^0(\Sigma)}=\|K\circ b\|_{C^0(Y)}\leq B_Y$.
	
	By \eqref{eq:Zoll-projected-Reeb-field}, the Reeb vector field of $\lambda_{u,K}$ projects to $V_u=-u e^{-uK}X_K$, where $\iota_{X_K}\omega=-\mathrm{d}K$. The preceding $C^2$ bound on $K$ gives a uniform $C^1$ bound on $u^{-1}V_u=-e^{-uK}X_K$ for $0<u\leq 1$. Using the same embedding, tubular neighbourhood projection, and cutoff function as in the proof of Proposition~\ref{pro:Zoll-critical-value-sum}, we obtain
	$$|\widehat V_u(x)-\widehat V_u(x')|\leq C_Yu\,|x-x'|$$
	for all $x,x'\in i(\Sigma)$ and $0<u\leq1$, where $C_Y>0$ depends only on $B_Y$ and the choices made above. By the argument giving \eqref{eq:Zoll-projected-period-bound}, every period $T$ of a nonconstant periodic trajectory of $V_u$ satisfies
	$$T\geq \frac{2}{C_Yu}.$$
	
	Choose
	$$u_Y:=\min\left\{1,\,\frac{2}{C_YL_{\zeta}^*},\,\frac{1}{2B_Y}\ln\!\left(1+\frac{1}{2m_{\zeta}}\right)\right\}.$$
	For every $0<u<u_Y$, we have
	$$\frac{2}{C_Yu}>L_{\zeta}^*,\qquad m_{\zeta} e^{2uB_Y}<m_{\zeta}+\frac12.$$
	Let $\gamma$ be a closed Reeb orbit of $\lambda_{u,K}$ of action $T\leq L_{\zeta}^*$. Its projection $b\circ\gamma$ is a $T$-periodic trajectory of $V_u$. Since $T\leq L_{\zeta}^*<2/(C_Yu)$, this projection is constant. Thus $\gamma$ is contained in a fibre of $b$. Since $\gamma$ is periodic and its velocity is nowhere zero, its image is the entire fibre. Lemma~\ref{lem:critical-fibres} then implies that this fibre lies over a critical point of $K$.
	
	Recall that $\zeta$ satisfies $c_\zeta^{\mathrm{ECH}}(Y,\lambda)=m_{\zeta}T_0$. Since $e^{-uB_Y}\leq e^{u(K\circ b)}\leq e^{uB_Y}$, monotonicity and conformality of ECH spectral invariants give
	$$0<m_{\zeta}T_0e^{-uB_Y}\leq c_\zeta^{\mathrm{ECH}}(Y,\lambda_{u,K})\leq m_{\zeta}T_0e^{uB_Y}<\left(m_{\zeta}+\frac12\right)T_0<L_{\zeta}^*,$$
	where $m_{\zeta} e^{uB_Y}\leq m_{\zeta} e^{2uB_Y}<m_{\zeta}+\frac12$. By spectrality, there exists a nonempty orbit set whose action equals $c_\zeta^{\mathrm{ECH}}(Y,\lambda_{u,K})$. Each simple orbit in this set has action less than $L_{\zeta}^*$ and hence is a fibre over a critical point of $K$. By Lemma~\ref{lem:critical-fibres}, there are therefore critical points $q_1,\ldots,q_\ell$ of $K$ and positive integers $m^{\zeta}_1,\ldots,m_\ell^{\zeta}$ such that
	$$c_\zeta^{\mathrm{ECH}}(Y,\lambda_{u,K})=T_0\sum_{i=1}^{\ell}m_i^{\zeta} e^{uK(q_i)}.$$
	
	Set $N^{\zeta}:=\sum_{i=1}^{\ell}m^{\zeta}_i$. Since $|K(q_i)|\leq B_Y$, the action formula gives
	$$N^{\zeta}T_0e^{-uB_Y}\leq c_\zeta^{\mathrm{ECH}}(Y,\lambda_{u,K}) \leq N^{\zeta}T_0e^{uB_Y}.$$
	Combining these inequalities with the preceding bounds on $c_\zeta^{\mathrm{ECH}}(Y,\lambda_{u,K})$ yields
	$$m_{\zeta} e^{-2uB_Y}\leq N^{\zeta}\leq m_{\zeta} e^{2uB_Y}.$$
	By the choice of $u_Y$, the upper bound is less than $m_{\zeta}+\frac12$, while the lower bound satisfies
	$$m_{\zeta} e^{-2uB_Y}>\frac{m_{\zeta}}{1+1/(2m_{\zeta})}=m_{\zeta}-\frac{m_{\zeta}}{2m_{\zeta}+1}>m_{\zeta}-\frac12.$$
	Consequently, $m_{\zeta}-\frac12<N^{\zeta}<m_{\zeta}+\frac12$. Since $N^{\zeta}$ is an integer, we conclude that $N^{\zeta}=m_{\zeta}$. Listing each $q_i$ exactly $m^{\zeta}_i$ times gives critical points $p_1,\ldots,p_{m_{\zeta}}$ satisfying
	$$c_\zeta^{\mathrm{ECH}}(Y,\lambda_{u,K})=T_0\sum_{j=1}^{m_{\zeta}} e^{uK(p_j)}.$$
	For fixed $B_Y$ and $m_{\zeta}$, the same $u_Y$ works for every such $K$ and every nonzero class $\zeta$ satisfying $c_\zeta^{\mathrm{ECH}}(Y,\lambda)=m_{\zeta}T_0$.
\end{proof}

The preceding results concern conformal perturbations induced by functions on the orbit surface. We now turn to general smooth conformal deformations of a Zoll contact form. Following the method of \cite[Section~4]{AlvarezPaivaBalacheff2014}, we construct a contact isotopy such that the coefficient of $\varepsilon$ in the logarithmic conformal factor of the pulled-back family is $F\circ b$, the average of $H$ along the Reeb orbits of $\lambda$. The following lemma gives the corresponding $O(\varepsilon^2)$ remainder estimate in each fixed $C^j$ norm.
\begin{lemma}\label{lem:average}
	Let $(Y,\lambda)$ be a closed connected contact three-manifold with $\lambda$ Zoll. Denote by $T_0$ the common minimal period of its Reeb orbits and by $b\colon Y\to\Sigma$ the associated principal $S^1$-bundle. Let $f_\varepsilon$ and $F$ be as in \eqref{eq:f-H-F}, and set $\lambda_\varepsilon=e^{f_\varepsilon}\lambda$. Fix a Riemannian metric $g_Y$ on $Y$, and denote the induced $C^j$ norm by $\|\cdot\|_{C^j(Y)}$.
	
	There exist a smooth contact isotopy $\{\psi_\varepsilon\}_{\varepsilon\in[0,1]}$ of $(Y,\lambda)$ with $\psi_0=\mathrm{id}_Y$ and a smooth family of functions $\{\widetilde f_\varepsilon\}_{\varepsilon\in[0,1]}$ on $Y$ such that
	$$\psi_{\varepsilon}^*\lambda_{\varepsilon}=e^{\tilde{f}_{\varepsilon}}\lambda.$$
	For each integer $j\geq 0$, there exists $C_j>0$ such that
	$$\bigl\|\widetilde f_\varepsilon-\varepsilon F\circ b \bigr\|_{C^j(Y)}\leq C_j\varepsilon^2$$
	for all $\varepsilon \in [0,1]$.
\end{lemma}

\begin{proof}
	Let $\varphi_\lambda^t$ denote the Reeb flow of $\lambda$. Set $G=F\circ b-H$, where $H$ and $F$ are as in \eqref{eq:f-H-F}. Since $F\circ b$ is constant along each Reeb orbit and equals the average of $H$ along that orbit, we have
	$$\int_0^{T_0}G\bigl(\varphi_\lambda^t(y)\bigr)\,\mathrm{d}t=0,\qquad\forall y\in Y.$$
	Define
	$$k(y)=\frac{1}{T_0}\int_0^{T_0}t\,G\bigl(\varphi_\lambda^t(y)\bigr)\,\mathrm{d}t.$$
	Using the flow property and integrating by parts, we obtain
	$$(R_\lambda k)(y)=\frac{1}{T_0}\int_0^{T_0}t\,\frac{\mathrm{d}}{\mathrm{d}t} \bigl(G(\varphi_\lambda^t(y))\bigr)\,\mathrm{d}t=\frac{1}{T_0}\bigl[t\,G(\varphi_\lambda^t(y))\bigr]_0^{T_0}-\frac{1}{T_0}\int_0^{T_0}G(\varphi_\lambda^t(y))\,\mathrm{d}t=G(y).$$
	The last equality follows from $\varphi_\lambda^{T_0}=\mathrm{id}_Y$ and the vanishing of the integral above.
	
	Let $X_k$ be the unique smooth vector field satisfying
	$$\lambda(X_k)=k,\qquad \iota_{X_k}\mathrm{d}\lambda=(R_\lambda k)\lambda-\mathrm{d}k.$$
	The first equation determines the $R_\lambda$ component of $X_k$ to be $kR_\lambda$. The right-hand side of the second equation vanishes on $R_\lambda$, and the nondegeneracy of $\mathrm{d}\lambda$ on $\ker\lambda$ determines the remaining component uniquely and smoothly. By Cartan's formula,
	$$\mathcal{L}_{X_k}\lambda=\mathrm{d}k+\iota_{X_k}\mathrm{d}\lambda=(R_\lambda k)\lambda=G\lambda.$$
	Since $Y$ is closed, $X_k$ is complete. Let $\psi_\varepsilon$ be its time-$\varepsilon$ flow map, with $\psi_0=\mathrm{id}_Y$. It satisfies
	$$\frac{\mathrm{d}}{\mathrm{d}\varepsilon} \psi_\varepsilon^*\lambda =(G\circ\psi_\varepsilon)\,\psi_\varepsilon^*\lambda.$$
	Solving this equation gives
	$$\psi_\varepsilon^*\lambda=\exp\ \left(\int_0^\varepsilon G\circ\psi_s\,\mathrm{d}s\right)\lambda.$$
	The factor is positive, so $\{\psi_\varepsilon\}_{\varepsilon\in[0,1]}$ is a smooth contact isotopy of $(Y,\lambda)$.
	
	For $\varepsilon\in[0,1]$, define
	$$\widetilde f_\varepsilon:=f_\varepsilon\circ\psi_\varepsilon+\int_0^\varepsilon G\circ\psi_s\,\mathrm{d}s.$$
	This family is jointly smooth in $(\varepsilon,y)$, and
	$$\psi_\varepsilon^*\lambda_\varepsilon=e^{f_\varepsilon\circ\psi_\varepsilon}\psi_\varepsilon^*\lambda=e^{\widetilde f_\varepsilon}\lambda.$$
	Since $f_0\equiv0$ and $\psi_0=\mathrm{id}_Y$, we have $\widetilde f_0=0$. The chain rule and the fundamental theorem of calculus give
	$$\left.\partial_\varepsilon\widetilde f_\varepsilon\right|_{\varepsilon=0}=H+\mathrm{d}f_0(X_k)+G=H+G=F\circ b.$$
	Taylor's formula with integral remainder gives
	$$\widetilde f_\varepsilon-\varepsilon F\circ b =\int_0^\varepsilon(\varepsilon-s)\,\partial_s^2\widetilde f_s\,\mathrm{d}s.$$
	Fix an integer $j\geq0$. Let $\nabla$ denote the Levi-Civita connection of $g_Y$, and use the convention $\nabla^0u=u$. By joint smoothness, for each $\ell=0,\ldots,j$, the function
	$$(s,y)\longmapsto\bigl|\nabla^\ell(\partial_s^2\widetilde f_s)(y)\bigr|_{g_Y}$$
	is continuous on the compact set $[0,1]\times Y$ and hence bounded there. Consequently, there exists $M_j>0$ such that
	$$\bigl\|\partial_s^2\widetilde f_s\bigr\|_{C^j(Y)}\leq M_j,\qquad\forall s\in[0,1].$$
	Taking the $C^j$ norm in the remainder formula, we obtain
	$$\bigl\|\widetilde f_\varepsilon-\varepsilon F\circ b \bigr\|_{C^j(Y)}\leq \int_0^\varepsilon(\varepsilon-s)\bigl\|\partial_s^2\widetilde f_s\bigr\|_{C^j(Y)}\,\mathrm{d}s\leq M_j\int_0^\varepsilon(\varepsilon-s)\,\mathrm{d}s=\frac{M_j}{2}\varepsilon^2.$$
	Setting $C_j=M_j/2$ gives the desired estimate for every $\varepsilon\in[0,1]$.
\end{proof}

\section{Right derivatives of ECH spectral invariants}
\label{sec:ECH-right-derivative}
\subsection{Proof of Theorem~\ref{thm:ECH-right-derivative}}
\begin{proof}[Proof of Theorem~\ref{thm:ECH-right-derivative}]
	Fix a nonzero class $\zeta\in\mathrm{ECH}(Y,\xi)$ satisfying $c_\zeta^{\mathrm{ECH}}(Y,\lambda)=m_\zeta T_0$ for some integer $m_\zeta\geq1$. Lemma~\ref{lem:average} gives a contact isotopy $\{\psi_\varepsilon\}$ such that
	$$\psi_\varepsilon^*\lambda_\varepsilon=e^{\widetilde f_\varepsilon}\lambda,\qquad\bigl\|\widetilde f_\varepsilon-\varepsilon(F\circ b)\bigr\|_{C^0(Y)}\leq C_0\varepsilon^2.$$
	Recall that $\lambda_{\varepsilon,F}=e^{\varepsilon(F\circ b)}\lambda$. By \eqref{eq:contact-isotopy-ECH} and the monotonicity and conformality of ECH spectral invariants, we obtain
	$$e^{-C_0\varepsilon^2} c_\zeta^{\mathrm{ECH}}(Y,\lambda_{\varepsilon,F}) \leq c_\zeta^{\mathrm{ECH}}(Y,\lambda_\varepsilon) \leq e^{C_0\varepsilon^2} c_\zeta^{\mathrm{ECH}}(Y,\lambda_{\varepsilon,F}).$$
	Since $c_\zeta^{\mathrm{ECH}}(Y,\lambda_{\varepsilon,F})\longrightarrow m_\zeta T_0$ as $\varepsilon\to0^+$, it follows that
	\begin{equation}\label{eq:comparison-with-orbit-average}
		c_\zeta^{\mathrm{ECH}}(Y,\lambda_\varepsilon)=c_\zeta^{\mathrm{ECH}}(Y,\lambda_{\varepsilon,F})+O(\varepsilon^2).
	\end{equation}
	
	By the density of Morse functions in the $C^2$ topology, choose a sequence of smooth Morse functions $F_\nu\colon\Sigma\to\mathbb R$ converging to $F$ in $C^2(\Sigma)$. Since $b$ is smooth and $Y$ is compact, there exists $B_Y>0$ such that
	$$\|F\circ b\|_{C^2(Y)}\leq B_Y,\qquad\|F_\nu\circ b\|_{C^2(Y)}\leq B_Y\quad\text{for every }\nu.$$
	By Corollary~\ref{cor:Zoll-uniform-critical-value-sum}, there exists a single $u_*>0$ such that the conclusions of the corollary hold for $F$ and every $F_\nu$ whenever $0<u<u_*$. For each such function $K$, set
	$$D_{\zeta,K}(u):=\frac{c_\zeta^{\mathrm{ECH}}(Y,\lambda_{u,K})-m_\zeta T_0}{u},\qquad 0<u<u_*.$$
	
	\medskip
	\noindent
	\textbf{Claim.}
	\textit{The functions $D_{\zeta,F_\nu}$ are uniformly Lipschitz continuous on $(0,u_*)$.}
	
	\medskip
	Fix $\nu$. For each $\mathbf p=(p_1,\ldots,p_{m_\zeta}) \in\operatorname{Crit}(F_\nu)^{m_\zeta}$, define
	$$h_{\nu,\mathbf p}(u):=T_0\sum_{j=1}^{m_\zeta}F_\nu(p_j)\int_0^1 e^{tuF_\nu(p_j)}\,\mathrm{d}t.$$
	Since $F_\nu$ is Morse and $\Sigma$ is compact, $F_\nu$ has only finitely many critical points.
	By Corollary~\ref{cor:Zoll-uniform-critical-value-sum} and the identity
	$$\frac{e^{ux}-1}{u}=x\int_0^1e^{tux}\,\mathrm{d}t,$$
	we have
	\begin{equation}\label{eq:normalized-ECH-finite-values}
		D_{\zeta,F_\nu}(u)\in\bigl\{h_{\nu,\mathbf p}(u)\mid\mathbf p\in \operatorname{Crit} (F_\nu)^{m_\zeta}\bigr\},\qquad 0<u<u_*.
	\end{equation}
	
	Each function $h_{\nu,\mathbf p}$ is real analytic on $\mathbb R$ and satisfies
	$$h_{\nu,\mathbf p}(0)=T_0\sum_{j=1}^{m_\zeta}F_\nu(p_j).$$
	Since $|F_\nu(p_j)|\leq B_Y$, differentiation under the integral sign gives
	\begin{equation}\label{eq:critical-value-derivative-bound}
		|h'_{\nu,\mathbf p}(u)|=\left|T_0\sum_{j=1}^{m_\zeta}F_\nu(p_j)^2\int_0^1 t e^{tuF_\nu(p_j)}\,\mathrm{d}t\right|\leq\frac{m_\zeta T_0}{2}B_Y^2e^{u_*B_Y}=:D_Y
	\end{equation}
	for every $u\in[0,u_*]$. The constant $D_Y$ is independent of $\nu$ and of the choice of $\mathbf p$.
	
	Let $Z_\nu\subset(0,u_*)$ be the set of parameters at which two distinct functions appearing in \eqref{eq:normalized-ECH-finite-values} agree. The difference of any two distinct such functions is real analytic on a neighbourhood of $[0,u_*]$ and is not identically zero. Hence it has only finitely many zeros in $[0,u_*]$. Since only finitely many distinct functions occur in \eqref{eq:normalized-ECH-finite-values}, the set $Z_\nu$ is finite.
	
	Let $I$ be a connected component of $(0,u_*)\setminus Z_\nu$. For each distinct function $h_{\nu,\mathbf p}$ appearing in \eqref{eq:normalized-ECH-finite-values}, consider the set
	$$\{u\in I\mid D_{\zeta,F_\nu}(u)=h_{\nu,\mathbf p}(u)\}.$$
	By continuity of ECH spectral invariants, each of these sets is closed in $I$. By \eqref{eq:normalized-ECH-finite-values} and the definition of $Z_\nu$, these sets form a finite disjoint closed cover of $I$. Each of them is therefore also open in $I$. Since $I$ is connected, there exists $\mathbf p\in\operatorname{Crit}(F_\nu)^{m_\zeta}$ such that
	$$D_{\zeta,F_\nu}(u)=h_{\nu,\mathbf p}(u),\qquad\forall u\in I.$$

	For $0<u_1<u_2<u_*$, partition $[u_1,u_2]$ at the points of $Z_\nu\cap(u_1,u_2)$. Applying \eqref{eq:critical-value-derivative-bound} on each subinterval, using continuity at the partition points, and summing the resulting inequalities, we obtain
	\begin{equation}\label{eq:normalized-ECH-Lipschitz}
		|D_{\zeta,F_\nu}(u_1)-D_{\zeta,F_\nu}(u_2)|\leq D_Y|u_1-u_2|,\qquad 0<u_1,u_2<u_*.
	\end{equation}
	This completes the proof of the Claim.
	
	For each fixed $u\in(0,u_*)$, the convergence $F_\nu\to F$ in $C^2(\Sigma)$ and the continuity of ECH spectral invariants imply that
	$$D_{\zeta,F_\nu}(u)\longrightarrow D_{\zeta,F}(u)\qquad\text{as }\nu\to\infty.$$
	Since $D_Y$ is independent of $\nu$, passing to the limit in \eqref{eq:normalized-ECH-Lipschitz} yields
	$$|D_{\zeta,F}(u_1)-D_{\zeta,F}(u_2)|\leq D_Y|u_1-u_2|,\qquad 0<u_1,u_2<u_*.$$
	Hence $D_{\zeta,F}$ admits a unique continuous extension to $u=0$. Fixing $u_1=u$ and letting $u_2\to0^+$ in the preceding inequality gives
	\begin{equation}\label{eq:normalized-ECH-slope}
		|D_{\zeta,F}(u)-D_{\zeta,F}(0)|\leq D_Yu,\qquad 0<u<u_*.
	\end{equation}
	
	We now return to the original $\lambda_\varepsilon$. By \eqref{eq:comparison-with-orbit-average} and the identity $c_\zeta^{\mathrm{ECH}}(Y,\lambda)=m_\zeta T_0$, we have
	$$\frac{c_\zeta^{\mathrm{ECH}}(Y,\lambda_\varepsilon)-c_\zeta^{\mathrm{ECH}}(Y,\lambda)}{\varepsilon}=D_{\zeta,F}(\varepsilon)+O(\varepsilon).$$
	As $\varepsilon\to0^+$, the right-hand side converges to $D_{\zeta,F}(0)$. Thus the right derivative exists and satisfies
	$$a_\zeta(F):=\left.\frac{\mathrm{d}}{\mathrm{d}\varepsilon}c_\zeta^{\mathrm{ECH}}(Y,\lambda_\varepsilon)\right|_{\varepsilon=0^+}=\lim_{u\to0^+}\frac{c_\zeta^{\mathrm{ECH}}(Y,e^{u(F\circ b)}\lambda)-m_\zeta T_0}{u}=D_{\zeta,F}(0).$$
	In particular, for fixed $\lambda$ and $\zeta$, the right derivative depends on the deformation only through the orbit average $F$.
	
	It remains to identify $D_{\zeta,F}(0)$. Choose a sequence $u_k\in(0,u_*)$ with $u_k\to0^+$. Applying Corollary~\ref{cor:Zoll-uniform-critical-value-sum} to $F$, we obtain critical points 	$p_{k,1},\ldots,p_{k,m_\zeta}$ of $F$, with repetitions allowed, such that
	$$c_\zeta^{\mathrm{ECH}}(Y,\lambda_{u_k,F})=T_0\sum_{j=1}^{m_\zeta}e^{u_kF(p_{k,j})}.$$
	Subtracting $m_\zeta T_0$ from both sides and dividing by $u_k$, we obtain
	$$D_{\zeta,F}(u_k)=T_0\sum_{j=1}^{m_\zeta}F(p_{k,j})\int_0^1 e^{tu_kF(p_{k,j})}\,\mathrm{d}t.$$
	By compactness of $\operatorname{Crit}(F)^{m_\zeta}$, after passing to a subsequence, we have
	$$p_{k,j}\longrightarrow p_j^\zeta\in\operatorname{Crit}(F),\qquad 1\leq j\leq m_\zeta.$$
	Since $F$ is bounded, the integrands converge uniformly to $1$ on $[0,1]$. Taking the limit as $k\to\infty$, we conclude that
	$$D_{\zeta,F}(0)=T_0\sum_{j=1}^{m_\zeta}F(p_j^\zeta).$$
	Consequently,
	$$a_\zeta(F)=\left.\frac{\mathrm{d}}{\mathrm{d}\varepsilon}c_\zeta^{\mathrm{ECH}}(Y,\lambda_\varepsilon)\right|_{\varepsilon=0^+}=T_0\sum_{j=1}^{m_\zeta}F(p_j^\zeta),$$
	where the critical points $p_1^\zeta,\ldots,p_{m_\zeta}^\zeta$ need not be distinct.
\end{proof}

\begin{remark}
	\label{remark:Besse-right-derivative}
	Theorem~\ref{thm:ECH-right-derivative} can ce extended to Besse contact forms with the following modifications.
	
	Let $(Y,\lambda)$ be a closed connected contact three-manifold with $\lambda$ Besse, and write $\xi=\ker\lambda$. Denote by $T_0$ the minimal positive period of the Reeb flow, namely
	$$T_0:=\min\{T>0\mid\varphi_\lambda^T=\operatorname{id}_Y\}.$$
	For each $y\in Y$, let $T_y$ denote the minimal period of the $R_\lambda$-orbit through $y$. Then $T_y=T_0/k_y$ for some positive integer $k_y$, and the set $\mathcal T:=\{T_y\mid y\in Y\}$ is finite, as recalled in \cite[Section~4.1]{CristofaroGardinerMazzucchelli2020}.
	
	Retain the same assumptions on the smooth deformation $\lambda_\varepsilon=e^{f_\varepsilon}\lambda$ and set
	\begin{equation}\label{eq:Besse-orbit-average}
		H:=\left.\frac{\partial f_\varepsilon}{\partial\varepsilon}\right|_{\varepsilon=0},\qquad\widehat F(y):=\frac{1}{T_0}\int_0^{T_0}H\bigl(\varphi_\lambda^t(y)\bigr)\,\mathrm{d}t.
	\end{equation}
	The function $\widehat F$ is smooth on $Y$ and constant along each Reeb orbit of $\lambda$.
	
	Let $\zeta\in\mathrm{ECH}(Y,\xi)$ be a nonzero class satisfying
	$$E_\zeta:=c_\zeta^{\mathrm{ECH}}(Y,\lambda)>0.$$
	Then the function $\varepsilon\mapsto c_\zeta^{\mathrm{ECH}}(Y,\lambda_\varepsilon)$ admits a right derivative at $\varepsilon=0$. This derivative depends only on $\widehat F$ and is given by
	\begin{equation}\label{eq:Besse-ECH-right-derivative}
		a_\zeta(\widehat F):=\left.\frac{\mathrm{d}}{\mathrm{d}\varepsilon}c_\zeta^{\mathrm{ECH}}(Y,\lambda_\varepsilon)\right|_{\varepsilon=0^+}=\sum_{j=1}^{r_\zeta}m_j^\zeta T_{y_j^\zeta}\widehat F(y_j^\zeta),
	\end{equation}
	where $y_1^\zeta,\ldots,y_{r_\zeta}^\zeta$ are critical points of $\widehat F$ lying on distinct Reeb orbits of $\lambda$, and $m_1^\zeta,\ldots,m_{r_\zeta}^\zeta$ are positive integers satisfying
	\begin{equation}\label{eq:Besse-ECH-multiplicity}
		\sum_{j=1}^{r_\zeta}m_j^\zeta T_{y_j^\zeta}=E_\zeta.
	\end{equation}
	
	In particular, when $\lambda$ is Zoll, we have $T_y=T_0$ for every $y\in Y$ and $\widehat F=F\circ b$. In this case, \eqref{eq:Besse-ECH-multiplicity} reduces to
	$$\sum_{j=1}^{r_\zeta}m_j^\zeta=m_\zeta,$$
	and \eqref{eq:Besse-ECH-right-derivative} recovers \eqref{eq:ECH-right-derivative} by counting each critical point $b(y_j^\zeta)$ with multiplicity $m_j^\zeta$.
\end{remark}

\subsection{Properties of the right derivatives}
For $K\in C^\infty(\Sigma,\mathbb R)$ and $u\in\mathbb R$, consider $\lambda_{u,K}:=e^{u(K\circ b)}\lambda$. Since the average of $K\circ b$ along each Reeb orbit of $\lambda$ is $K$, Theorem~\ref{thm:ECH-right-derivative} defines a functional
$$a_\zeta\colon C^\infty(\Sigma,\mathbb R)\longrightarrow \mathbb R, \qquad a_\zeta(K)=\left.\frac{\mathrm{d}}{\mathrm{d}u}c_\zeta^{\mathrm{ECH}}(Y,\lambda_{u,K})\right|_{u=0^+}.$$
We next establish some basic properties of this functional, which follow easily from its definition and the properties of ECH spectral invariants.

\begin{proposition}\label{pro:right-derivative-properties}
	Let $\zeta\in\mathrm{ECH}(Y,\xi)$ be a nonzero class satisfying $c_\zeta^{\mathrm{ECH}}(Y,\lambda)=m_\zeta T_0$ for some integer $m_\zeta\geq1$. Then the functional $a_\zeta$ is monotone and
	positively homogeneous. Moreover, for every $K,G\in C^\infty(\Sigma,\mathbb R)$ and every $r\in\mathbb R$, the following hold.
	\begin{flalign}
		&\qquad\bullet\quad |a_\zeta(K)-a_\zeta(G)| \leq m_\zeta T_0\|K-G\|_{C^0(\Sigma)}.
		&&\label{eq:right-derivative-Lipschitz}\\[1ex]
		&\qquad\bullet\quad a_\zeta(K+r)=a_\zeta(K)+rm_\zeta T_0.
		&&\label{eq:right-derivative-translation}\\[1ex]
		&\qquad\bullet\quad m_\zeta T_0\min K \leq a_\zeta(K) \leq m_\zeta T_0\max K.
		&&\label{eq:right-derivative-single-bounds}
	\end{flalign}
\end{proposition}

The preceding proposition gives upper and lower bounds for $a_\zeta(K)$ in terms of the maximum and minimum of $K$. We now refine these bounds by exploiting the critical value formula \eqref{eq:ECH-right-derivative}. The key observation is that a smooth function on $\Sigma$ may have precisely two critical values even when its critical points are degenerate.

\begin{proposition}
	\label{pro:right-derivative-extrema}
	Under the assumptions of Theorem~\ref{thm:ECH-right-derivative}, there exist nonnegative integers $\ell_\zeta^+$ and $\ell_\zeta^-$, depending only on $\lambda$ and $\zeta$, such that
	\begin{equation}\label{eq:right-derivative-integer-bounds}
		\ell_\zeta^++\ell_\zeta^-\leq m_\zeta
	\end{equation}
	and
	\begin{equation}\label{eq:right-derivative-extrema}
		T_0\bigl((m_\zeta-\ell_\zeta^+)\min K+\ell_\zeta^+\max K\bigr)\leq a_\zeta(K)\leq T_0\bigl(\ell_\zeta^-\min K+(m_\zeta-\ell_\zeta^-)\max K\bigr)
	\end{equation}
	for every $K\in C^\infty(\Sigma,\mathbb R)$. Both bounds are sharp.
	
	In particular, if $\ell_\zeta^++\ell_\zeta^-=m_\zeta$, then
	\begin{equation}\label{eq:right-derivative-extrema-exact}
		a_\zeta(K)=T_0\bigl(\ell_\zeta^-\min K+\ell_\zeta^+\max K\bigr)
	\end{equation}
	for every $K\in C^\infty(\Sigma,\mathbb R)$.
\end{proposition}

\begin{proof}
	Fix a nonzero class $\zeta\in\mathrm{ECH}(Y,\xi)$ satisfying $c_\zeta^{\mathrm{ECH}}(Y,\lambda)=m_\zeta T_0$ for some integer $m_\zeta\geq1$. Fix a Riemannian metric $g_\Sigma$ on $\Sigma$. Denote by $\operatorname{dist}_\Sigma$ the induced Riemannian distance and by $\operatorname{inj}(\Sigma,g_\Sigma)$ the injectivity radius. Since $\Sigma$ is compact, choose
	$$0<r_0<\operatorname{inj}(\Sigma,g_\Sigma).$$
	
	Consider the smooth function $\rho\colon[0,\infty)\to[0,1]$ defined by
	$$\rho(s):=
	\begin{cases}
		\displaystyle \exp\!\left(-\frac{s}{1-s}\right), &0\leq s<1,\\[1ex]
		0,&s\geq1.
	\end{cases}
	$$
	Then
	$$\rho(0)=1,\qquad\rho'(s)<0\quad\text{for }0<s<1.$$
	For every $p\in\Sigma$ and $0<r<r_0$, define
	\begin{equation}\label{eq:right-derivative-cutoff}
		\chi_{p,r}(x):=\rho\left(\frac{\operatorname{dist}_\Sigma(p,x)^2}{r^2}\right),\qquad x\in\Sigma.
	\end{equation}
	Since the squared distance from $p$ is smooth on $B_{r_0}(p)$ and $\rho$ vanishes to infinite order at $s=1$, the function $\chi_{p,r}$ is smooth on $\Sigma$. Moreover,
	$$0\leq\chi_{p,r}\leq1,\qquad\chi_{p,r}(p)=1,\qquad\operatorname{supp}(\chi_{p,r})=\overline{B_r(p)}.$$
	Since
	$$\mathrm{d}_x\bigl(\operatorname{dist}_\Sigma(p,x)^2\bigr)\neq0\qquad\text{for every }x\in B_r(p)\setminus\{p\},$$
	we have
	$$\operatorname{Crit}(\chi_{p,r})=\{p\}\cup\bigl(\Sigma\setminus B_r(p)\bigr).$$
	In particular,
	\begin{equation}\label{eq:cutoff-critical-values}
		\chi_{p,r}\bigl(\operatorname{Crit}(\chi_{p,r})\bigr)=\{0,1\}.
	\end{equation}
	
	\medskip
	\noindent
	\textbf{Claim.}
	\textit{There exist nonnegative integers $\ell_\zeta^+, \ell_\zeta^-\leq m_\zeta$ such that}
	\begin{equation}\label{eq:cutoff-right-derivatives}
		a_\zeta(\chi_{p,r})=\ell_\zeta^+T_0,\qquad a_\zeta(-\chi_{p,r})=-\ell_\zeta^-T_0
	\end{equation}
	\textit{for every $p\in\Sigma$ and $0<r<r_0$.}
	
	\medskip
	
	Indeed, by Theorem~\ref{thm:ECH-right-derivative} and \eqref{eq:cutoff-critical-values}, we have
	$$a_\zeta(\chi_{p,r})\in T_0\{0,1,\ldots,m_\zeta\},\qquad a_\zeta(-\chi_{p,r})\in T_0\{-m_\zeta,\ldots,-1,0\}.$$
	On the other hand, the map
	$$\Sigma\times(0,r_0)\longrightarrow C^0(\Sigma,\mathbb R),\qquad(p,r)\longmapsto\chi_{p,r}$$
	is continuous with respect to the uniform norm. By \eqref{eq:right-derivative-Lipschitz}, both functions
	$$(p,r)\longmapsto a_\zeta(\chi_{p,r}),\qquad(p,r)\longmapsto a_\zeta(-\chi_{p,r})$$
	are continuous. Since $\Sigma\times(0,r_0)$ is connected and each of these functions takes values in a finite subset of $\mathbb R$, both functions are constant. This proves the claim.
	
	\medskip
	
	We next establish \eqref{eq:right-derivative-extrema}. Fix a nonconstant function $K\in C^\infty(\Sigma,\mathbb R)$ and set
	$$A:=\min K,\qquad B:=\max K.$$
	Choose $p_+,p_-\in\Sigma$ such that
	$$K(p_+)=B,\qquad K(p_-)=A.$$
	For every $0<\delta<B-A$, consider the open neighbourhoods
	$$\mathcal U_+:=\{x\in\Sigma\mid K(x)>B-\delta\},\qquad\mathcal U_-:=\{x\in\Sigma\mid K(x)<A+\delta\}$$
	of $p_+$ and $p_-$, respectively. Choose $r_+,r_-\in(0,r_0)$ sufficiently small that
	$$\overline{B_{r_+}(p_+)}\subset\mathcal U_+,\qquad\overline{B_{r_-}(p_-)}\subset\mathcal U_-.$$
	Write
	$$\chi_+:=\chi_{p_+,r_+},\qquad\chi_-:=\chi_{p_-,r_-}.$$
	By \eqref{eq:cutoff-right-derivatives},
	$$a_\zeta(\chi_+)=\ell_\zeta^+T_0,\qquad a_\zeta(-\chi_-)=-\ell_\zeta^-T_0.$$
	
	Define
	$$K_\delta^-:=A+(B-A-\delta)\chi_+,\qquad K_\delta^+:=B-(B-A-\delta)\chi_-.$$
	If $x\in\mathcal U_+$, then
	$$K_\delta^-(x)\leq B-\delta<K(x).$$
	If $x\notin\mathcal U_+$, then $\chi_+(x)=0$, and hence
	$$K_\delta^-(x)=A\leq K(x).$$
	Thus $K_\delta^-\leq K$ on $\Sigma$. Similarly, $K\leq K_\delta^+$ on $\Sigma$. Consequently,
	\begin{equation}\label{eq:cutoff-function-comparison}
		A+(B-A-\delta)\chi_+
		\leq K\leq
		B-(B-A-\delta)\chi_-.
	\end{equation}
	
	By monotonicity, positive homogeneity and \eqref{eq:right-derivative-translation}, we obtain
	$$a_\zeta(K)\geq a_\zeta(K_\delta^-)=Am_\zeta T_0
		+(B-A-\delta)a_\zeta(\chi_+)=T_0\bigl((m_\zeta-\ell_\zeta^+)A+\ell_\zeta^+B\bigr)-\delta\ell_\zeta^+T_0.$$
	Similarly,
	$$a_\zeta(K)\leq a_\zeta(K_\delta^+)=Bm_\zeta T_0+(B-A-\delta)a_\zeta(-\chi_-)=T_0\bigl(\ell_\zeta^-A+(m_\zeta-\ell_\zeta^-)B\bigr)+\delta\ell_\zeta^-T_0.$$
	Letting $\delta\to0^+$, we obtain
	$$T_0\bigl((m_\zeta-\ell_\zeta^+)A+\ell_\zeta^+B\bigr)\leq a_\zeta(K)\leq T_0\bigl( \ell_\zeta^- A+(m_\zeta-\ell_\zeta^-)B\bigr).$$
	This proves \eqref{eq:right-derivative-extrema} for every nonconstant $K$. For constant $K$, the same estimate follows immediately from \eqref{eq:right-derivative-translation}.
	
	Comparing the lower and upper bounds for any nonconstant $K$, we obtain
	$$(\ell_\zeta^++\ell_\zeta^-)(B-A)\leq m_\zeta(B-A).$$
	Since $B>A$, it follows that
	$$\ell_\zeta^++\ell_\zeta^-\leq m_\zeta.$$
	This proves \eqref{eq:right-derivative-integer-bounds}.
	
	To see that both bounds are sharp, take 	$K=\chi_{p,r}$ in the lower bound and $K=-\chi_{p,r}$ in the upper bound. By \eqref{eq:cutoff-right-derivatives}, equality holds in each case. In particular,
	\begin{equation}\label{eq:optimal-right-derivative-coefficients}
		\ell_\zeta^+=\inf_{\substack{
				K\in C^\infty(\Sigma,\mathbb R)\\
			\max K>\min K}}
			\frac{a_\zeta(K)-m_\zeta T_0\min K}{T_0(\max K-\min K)},\qquad\ell_\zeta^-=\inf_{\substack{
					K\in C^\infty(\Sigma,\mathbb R)\\
					\max K>\min K}}
			\frac{m_\zeta T_0\max K-a_\zeta(K)}{T_0(\max K-\min K)}.
	\end{equation}
	Hence $\ell_\zeta^+$ and $\ell_\zeta^-$ depend only on $\lambda$ and $\zeta$.
	
	Finally, if $\ell_\zeta^++\ell_\zeta^-=m_\zeta$, then the lower and upper bounds in \eqref{eq:right-derivative-extrema} coincide, giving \eqref{eq:right-derivative-extrema-exact}. This completes the proof.
\end{proof}

We now study the first-order expansion of ECH spectral invariants. We show that the remainder is of order $\varepsilon^2$ and vanishes identically for a special class of conformal perturbations.

\begin{proposition}
	\label{pro:ECH-first-order-expansion}
	Under the assumptions of Theorem~\ref{thm:ECH-right-derivative}, there exist constants $C_\zeta\geq0$ and $\varepsilon_\zeta>0$ such that
	\begin{equation}\label{eq:ECH-first-order-expansion}
		\left| c_\zeta^{\mathrm{ECH}}(Y,\lambda_\varepsilon) -m_\zeta T_0-\varepsilon a_\zeta(F) \right| \leq C_\zeta\varepsilon^2
	\end{equation}
	for every $0<\varepsilon<\varepsilon_\zeta$.
	
	Suppose, in addition, that
	$$f_\varepsilon(y)=\ln\bigl(1+\varepsilon F(b(y))\bigr)$$
	for every $y\in Y$ and all sufficiently small $\varepsilon>0$. Then, after decreasing $\varepsilon_\zeta$ if necessary, one has
	\begin{equation}\label{eq:ECH-affine-expansion}
		c_\zeta^{\mathrm{ECH}}(Y,\lambda_\varepsilon)=m_\zeta T_0+\varepsilon a_\zeta(F)
	\end{equation}
	for every $0<\varepsilon<\varepsilon_\zeta$.
\end{proposition}

\begin{proof}
	Fix a nonzero class $\zeta\in\mathrm{ECH}(Y,\xi)$ satisfying
	$c_\zeta^{\mathrm{ECH}}(Y,\lambda)=m_\zeta T_0$ for some integer $m_\zeta\geq1$.
	
	We first establish the quadratic remainder estimate. Recall from the proof of Theorem~\ref{thm:ECH-right-derivative} that
	$$D_{\zeta,F}(u):= \frac{c_\zeta^{\mathrm{ECH}}(Y,\lambda_{u,F}) -m_\zeta T_0}{u},\qquad\lambda_{u,F}=e^{u(F\circ b)}\lambda,$$
	and that $D_{\zeta,F}$ extends continuously to $u=0$ with $D_{\zeta,F}(0)=a_\zeta(F)$. By \eqref{eq:normalized-ECH-slope}, there exist constants $D_Y>0$ and $u_*>0$ such that
	$$|D_{\zeta,F}(u)-a_\zeta(F)|\leq D_Yu$$
	for every $0<u<u_*$. Taking $u=\varepsilon$ and multiplying both sides by $\varepsilon$, we obtain
	\begin{equation}\label{eq:ECH-basic-expansion}
		\left|c_\zeta^{\mathrm{ECH}}(Y,\lambda_{\varepsilon,F})-m_\zeta T_0-\varepsilon a_\zeta(F)\right|\leq D_Y\varepsilon^2
	\end{equation}
	for every $0<\varepsilon<u_*$.
	
	On the other hand, by Lemma~\ref{lem:average},
	$$\psi_\varepsilon^*\lambda_\varepsilon=e^{\widetilde f_\varepsilon}\lambda,\qquad\bigl\|\widetilde f_\varepsilon-\varepsilon(F\circ b)\bigr\|_{C^0}\leq C_0\varepsilon^2,$$
	where $C_0$ is the constant in Lemma~\ref{lem:average} for $j=0$. Thus
	$$e^{-C_0\varepsilon^2}\lambda_{\varepsilon,F}\leq\psi_\varepsilon^*\lambda_\varepsilon\leq e^{C_0\varepsilon^2}\lambda_{\varepsilon,F}.$$
	By \eqref{eq:contact-isotopy-ECH} and the monotonicity and conformality of ECH spectral invariants, we obtain
	\begin{equation}
		\label{eq:Sharper-spectral-comparison}
		e^{-C_0\varepsilon^2}c_\zeta^{\mathrm{ECH}}(Y,\lambda_{\varepsilon,F})\leq c_\zeta^{\mathrm{ECH}}(Y,\lambda_{\varepsilon})\leq e^{C_0\varepsilon^2}c_\zeta^{\mathrm{ECH}}(Y,\lambda_{\varepsilon,F}).
	\end{equation}
	Moreover, for every $0<\varepsilon\leq1$,
	$$c_\zeta^{\mathrm{ECH}}(Y,\lambda_{\varepsilon,F})\leq m_\zeta T_0 e^{\varepsilon\max F}\leq m_\zeta T_0 e^{\|F\|_{C^0(\Sigma)}}.$$
	Since $1-e^{-x}\leq e^x-1\leq xe^x$ for every $x\geq0$, it follows from \eqref{eq:Sharper-spectral-comparison} that
	\begin{equation}
		\begin{aligned}
			\left|c_\zeta^{\mathrm{ECH}}(Y,\lambda_\varepsilon)-c_\zeta^{\mathrm{ECH}}(Y,\lambda_{\varepsilon,F})\right|&\leq\bigl(e^{C_0\varepsilon^2}-1\bigr)c_\zeta^{\mathrm{ECH}}(Y,\lambda_{\varepsilon,F})\\
			&\leq C_0 m_\zeta T_0\exp\!\left( C_0+\|F\|_{C^0(\Sigma)}\right)\varepsilon^2.
		\end{aligned}
		\label{eq:ECH-average-comparison}
	\end{equation}
	Combining \eqref{eq:ECH-basic-expansion} and \eqref{eq:ECH-average-comparison}, and setting
	$$C_{\zeta}:=D_Y+C_0 m_\zeta T_0 \exp\!\left(C_0+\|F\|_{C^0(\Sigma)}\right),\qquad\varepsilon_{\zeta}:=\min\{1,u_*\},$$
	we obtain \eqref{eq:ECH-first-order-expansion}.
	
	We next prove \eqref{eq:ECH-affine-expansion}. Suppose that $f_\varepsilon(y)=\ln\bigl(1+\varepsilon F(b(y))\bigr)$	for every $y\in Y$ and all sufficiently small $\varepsilon>0$. Then $\lambda_\varepsilon=\bigl(1+\varepsilon(F\circ b)\bigr)\lambda$. For sufficiently small $\varepsilon>0$, set
	$$K_\varepsilon:=\frac{\ln(1+\varepsilon F)}{\varepsilon},\qquad K_0:=F.$$
	Since
	$$K_\varepsilon=\int_0^1\frac{F}{1+t\varepsilon F}\,\mathrm{d}t,$$
	the family $K_\varepsilon$ extends smoothly to $\varepsilon=0$.
	By compactness of $\Sigma$ and $Y$, after decreasing
	$\varepsilon_\zeta$ if necessary, there exists
	$B_Y>0$ such that
	$$1+\varepsilon F>0,\qquad \|K_\varepsilon\circ b\|_{C^2(Y)}\leq B_Y$$
	for every $\varepsilon\in[0,\varepsilon_\zeta]$. Moreover,
	$$\mathrm{d}K_\varepsilon =\frac{\mathrm{d}F}{1+\varepsilon F},$$
	and hence
	\begin{equation}\label{eq:ECH-affine-critical-set}
		\operatorname{Crit}(K_\varepsilon)=\operatorname{Crit}(F).
	\end{equation}
	
	Let $u_Y>0$ be the constant in Corollary~\ref{cor:Zoll-uniform-critical-value-sum} corresponding to $B_Y$ and $m_\zeta$. Decrease $\varepsilon_\zeta$ further so that $\varepsilon_\zeta\leq u_Y$. Since
	$$\lambda_\varepsilon =\bigl(1+\varepsilon(F\circ b)\bigr)\lambda =e^{\varepsilon(K_\varepsilon\circ b)}\lambda =\lambda_{\varepsilon,K_\varepsilon},$$
	Corollary~\ref{cor:Zoll-uniform-critical-value-sum} and \eqref{eq:ECH-affine-critical-set} imply that, for every $0<\varepsilon<\varepsilon_\zeta$, there exist critical points $p_1,\ldots,p_{m_\zeta}$ of $F$, with repetitions allowed, such that
	$$c_\zeta^{\mathrm{ECH}}(Y,\lambda_\varepsilon)=T_0\sum_{j=1}^{m_\zeta}e^{\varepsilon K_\varepsilon(p_j)} =T_0\sum_{j=1}^{m_\zeta}\bigl(1+\varepsilon F(p_j)\bigr) =m_\zeta T_0+\varepsilon T_0\sum_{j=1}^{m_\zeta}F(p_j).$$
	Consequently,
	\begin{equation}\label{eq:ECH-affine-difference-quotient}
		\frac{c_\zeta^{\mathrm{ECH}}(Y,\lambda_\varepsilon)-m_\zeta T_0}{\varepsilon}=T_0\sum_{j=1}^{m_\zeta}F(p_j).
	\end{equation}
	Although the critical points $p_1,\ldots,p_{m_\zeta}$ may depend on $\varepsilon$, we show that the right-hand side of \eqref{eq:ECH-affine-difference-quotient} is independent of $\varepsilon$.
	
	Consider the smooth function
	$$\mathcal F_{m_\zeta}\colon \Sigma^{m_\zeta}\longrightarrow\mathbb R,\qquad \mathcal F_{m_\zeta}(p_1,\ldots,p_{m_\zeta}) :=T_0\sum_{j=1}^{m_\zeta}F(p_j).$$
	Since
	$$\mathrm{d}\mathcal F_{m_\zeta} 	(p_1,\ldots,p_{m_\zeta})(v_1,\ldots,v_{m_\zeta}) =T_0\sum_{j=1}^{m_\zeta}\mathrm{d}F_{p_j}(v_j),$$
	we have
	$$\operatorname{Crit}(\mathcal F_{m_\zeta}) =\operatorname{Crit}(F)^{m_\zeta}.$$
	By Sard's theorem, the set of critical values $\mathcal F_{m_\zeta} \bigl(\operatorname{Crit}(\mathcal F_{m_\zeta})\bigr)$ has Lebesgue measure zero in $\mathbb R$.
	
	On the other hand, by \eqref{eq:ECH-affine-difference-quotient}, we have
	$$\frac{c_\zeta^{\mathrm{ECH}}(Y,\lambda_\varepsilon) -m_\zeta T_0}{\varepsilon} \in\mathcal F_{m_\zeta} 	\bigl(\operatorname{Crit}(\mathcal F_{m_\zeta})\bigr)$$
	for every $0<\varepsilon<\varepsilon_\zeta$. By continuity of ECH spectral invariants, the function
	$$\varepsilon\longmapsto\frac{c_\zeta^{\mathrm{ECH}}(Y,\lambda_\varepsilon)-m_\zeta T_0}{\varepsilon}$$
	is continuous on $(0,\varepsilon_\zeta)$. Its image is therefore a connected subset of $\mathbb R$ of Lebesgue measure zero and hence consists of a single point. Thus the difference quotient is constant on $(0,\varepsilon_\zeta)$.
	
	Taking the limit as $\varepsilon\to0^+$ and using \eqref{eq:ECH-right-derivative}, we conclude that
	$$\frac{c_\zeta^{\mathrm{ECH}}(Y,\lambda_\varepsilon) -m_\zeta T_0}{\varepsilon}=a_\zeta(F)$$
	for every $0<\varepsilon<\varepsilon_\zeta$. Therefore, $c_\zeta^{\mathrm{ECH}}(Y,\lambda_\varepsilon) =m_\zeta T_0+\varepsilon a_\zeta(F)$. This proves \eqref{eq:ECH-affine-expansion} and completes the proof.
\end{proof}

We now consider two ECH classes related by the $U$-map and having the same positive spectral value. Combining \eqref{eq:ECH-affine-expansion} with the ECH spectral characterization of Besse contact forms established in \cite{CristofaroGardinerMazzucchelli2020}, we obtain the following rigidity property of the right derivatives.

\begin{proposition}
	\label{pro:right-derivative-rigidity}
	Let $\sigma\in\mathrm{ECH}(Y,\xi)$ satisfy $U\sigma\neq0$ and
	$$	c_\sigma^{\mathrm{ECH}}(Y,\lambda)=c_{U\sigma}^{\mathrm{ECH}}(Y,\lambda)=E_*=mT_0$$
	for some integer $m\geq1$. Then, for every $K\in C^\infty(\Sigma,\mathbb R)$, one has
	\begin{equation}\label{eq:right-derivative-bounds}
		E_*\min K\leq a_{U\sigma}(K)\leq a_\sigma(K)\leq E_*\max K.
	\end{equation}
	Moreover,
	\begin{equation}\label{eq:right-derivative-rigidity}
		a_{U\sigma}(K)=a_\sigma(K) \quad\Longleftrightarrow\quad K\text{ is constant}.
	\end{equation}
\end{proposition}

\begin{proof}
	Fix $K\in C^\infty(\Sigma,\mathbb R)$. Since $U\sigma\neq0$, we have
	$$c_{U\sigma}^{\mathrm{ECH}}(Y,\lambda_{u,K})\leq c_\sigma^{\mathrm{ECH}}(Y,\lambda_{u,K}),$$
	where $\lambda_{u,K}=e^{u(K\circ b)}\lambda$. Subtracting $E_*$ from both sides, dividing by $u>0$, and letting $u\to0^+$, we obtain
	$$a_{U\sigma}(K)\leq a_\sigma(K).$$
	Since $m_\sigma=m_{U\sigma}=m$, applying \eqref{eq:right-derivative-single-bounds} to $\sigma$ and $U\sigma$ gives \eqref{eq:right-derivative-bounds}.
	
	We next prove \eqref{eq:right-derivative-rigidity}. If $K$ is constant, then $\min K=\max K$, and \eqref{eq:right-derivative-bounds} immediately gives $a_{U\sigma}(K)=a_\sigma(K)$.
	
	Conversely, suppose that $a_{U\sigma}(K)=a_\sigma(K)$. Since $\Sigma$ is compact, we have $1+uK>0$ for all sufficiently small $u\geq0$. For such $u$, consider the family of contact forms
	$$\widehat\lambda_u:=\bigl(1+u(K\circ b)\bigr)\lambda=e^{\widehat f_u}\lambda,\qquad\widehat f_u:=\ln\bigl(1+u(K\circ b)\bigr).$$
	Since
	$$\widehat f_0=0,\qquad\left.\frac{\partial\widehat f_u}{\partial u}\right|_{u=0}=K\circ b$$
	and $b\circ\varphi_\lambda^t=b$, we have
	$$\frac1{T_0}\int_0^{T_0}(K\circ b)(\varphi_\lambda^t(y))\,\mathrm{d}t=K(b(y)).$$
	Thus the orbit average of the first variation of $\widehat f_u$ is $K$. Applying \eqref{eq:ECH-affine-expansion} to $\sigma$ and $U\sigma$, we obtain
	\begin{equation}\label{eq:special-ECH-affine-expansion}
		c_\sigma^{\mathrm{ECH}}(Y,\widehat\lambda_u)=E_*+ua_\sigma(K),\qquad c_{U\sigma}^{\mathrm{ECH}}(Y,\widehat\lambda_u)=E_*+ua_{U\sigma}(K)
	\end{equation}
	for all sufficiently small $u>0$. Since $a_{U\sigma}(K)=a_\sigma(K)$, there exists $u_*>0$ such that
	$$c_\sigma^{\mathrm{ECH}}(Y,\widehat\lambda_u)=c_{U\sigma}^{\mathrm{ECH}}(Y,\widehat\lambda_u)$$
	for every $u\in(0,u_*)$. By \cite[Lemma~3.1]{CristofaroGardinerMazzucchelli2020}, the contact form $\widehat\lambda_u$ is Besse for every $u\in(0,u_*)$.
	
	Choose $p_+,p_-\in\Sigma$ such that
	$$K(p_+)=\max K,\qquad K(p_-)=\min K.$$
	Since $\mathrm{d}K_{p_+}=\mathrm{d}K_{p_-}=0$, we have $\mathrm{d}(K\circ b)_y=0$ for every $y\in b^{-1}(p_+)\cup b^{-1}(p_-)$. Using
	$$\mathrm{d}\widehat\lambda_u=u\,\mathrm{d}(K\circ b)\wedge\lambda+\bigl(1+u(K\circ b)\bigr)\mathrm{d}\lambda,$$
	we obtain
	$$R_{\widehat\lambda_u}(y)=\frac{1}{1+uK(b(y))}R_\lambda(y)$$
	for every $y\in b^{-1}(p_+)\cup b^{-1}(p_-)$. Hence the fibres $b^{-1}(p_+)$ and $b^{-1}(p_-)$
	are simple closed Reeb orbits of $\widehat\lambda_u$ with minimal periods
	$$T_+(u):=T_0(1+u\max K),\qquad T_-(u):=T_0(1+u\min K),$$
	respectively.
	
	Since $\widehat\lambda_u$ is Besse, its Reeb flow admits a common period $\tau_u>0$ by \cite[Section~4.1]{CristofaroGardinerMazzucchelli2020}. Thus there exist positive integers $k_+(u)$ and $k_-(u)$ such that
	$$T_+(u)=\frac{\tau_u}{k_+(u)},\qquad T_-(u)=\frac{\tau_u}{k_-(u)}.$$
	Consequently,
	\begin{equation}\label{eq:Besse-period-ratio}
		\frac{1+u\max K}{1+u\min K}=\frac{T_+(u)}{T_-(u)}=\frac{k_-(u)}{k_+(u)}\in\mathbb Q
	\end{equation}
	for every $u\in(0,u_*)$.
	
	Since the function
	$$u\longmapsto\frac{1+u\max K}{1+u\min K}$$
	is continuous on the connected interval $(0,u_*)$ and takes values in $\mathbb Q$, it must be constant. Moreover,
	$$\lim_{u\to0^+} \frac{1+u\max K}{1+u\min K}=1.$$
	It follows that
	$$\frac{1+u\max K}{1+u\min K}=1$$
	for every $u\in(0,u_*)$. Hence $\max K=\min K$, and $K$ is constant. This proves \eqref{eq:right-derivative-rigidity} and completes the proof.
\end{proof}

\subsection{Differentiability of ECH spectral invariants}
Equation~\eqref{eq:ECH-right-derivative} also yields a formula for the left derivative by reversing the deformation parameter. Indeed, consider the smooth one-parameter family of contact forms
$$\widehat\lambda_\varepsilon:=\lambda_{-\varepsilon}=e^{f_{-\varepsilon}}\lambda.$$
The corresponding first variation is
$$\widehat H:=\left.\frac{\partial f_{-\varepsilon}}{\partial\varepsilon}\right|_{\varepsilon=0}=-H.$$
Consequently, its average along the Reeb orbits of $\lambda$ satisfies
$$\widehat F(b(y))=\frac{1}{T_0}\int_0^{T_0}\widehat H(\varphi_\lambda^t(y))\,\mathrm{d}t=-F(b(y)).$$
Applying \eqref{eq:ECH-right-derivative} to the family $\widehat\lambda_\varepsilon$, we obtain
$$\lim_{\varepsilon\to0^+}\frac{c_\zeta^{\mathrm{ECH}}(Y,\lambda_{-\varepsilon})-c_\zeta^{\mathrm{ECH}}(Y,\lambda)}{\varepsilon}=a_\zeta(-F).$$
It follows that
\begin{equation}\label{eq:ECH-left-derivative}
	\begin{aligned}
		\left.\frac{\mathrm{d}}{\mathrm{d}\varepsilon}c_\zeta^{\mathrm{ECH}}(Y,\lambda_\varepsilon)\right|_{\varepsilon=0^-}&=\lim_{\varepsilon\to0^-}\frac{c_\zeta^{\mathrm{ECH}}(Y,\lambda_\varepsilon)-c_\zeta^{\mathrm{ECH}}(Y,\lambda)}{\varepsilon}\\
		&=-\lim_{u\to0^+}\frac{c_\zeta^{\mathrm{ECH}}(Y,\lambda_{-u})-c_\zeta^{\mathrm{ECH}}(Y,\lambda)}{u}\\
		&=-a_\zeta(-F).
	\end{aligned}
\end{equation}
Since $\operatorname{Crit}(-F)=\operatorname{Crit}(F)$, there exist critical points $p_1^\zeta,\ldots,p_{m_{\zeta}}^\zeta$ and $q_1^\zeta,\ldots,q_{m_{\zeta}}^\zeta$ of $F$, with repetitions allowed, such that
$$\left.\frac{\mathrm{d}}{\mathrm{d}\varepsilon}c_\zeta^{\mathrm{ECH}}(Y,\lambda_\varepsilon)\right|_{\varepsilon=0^+}=T_0\sum_{j=1}^{m_{\zeta}} F(p_j^\zeta),\qquad \left.\frac{\mathrm{d}}{\mathrm{d}\varepsilon}c_\zeta^{\mathrm{ECH}}(Y,\lambda_\varepsilon)\right|_{\varepsilon=0^-}=T_0\sum_{j=1}^{m_{\zeta}} F(q_j^\zeta).$$
In particular, the function $\varepsilon\mapsto c_\zeta^{\mathrm{ECH}}(Y,\lambda_\varepsilon)$ is differentiable at $\varepsilon=0$ if and only if
$$a_\zeta(F)+a_\zeta(-F)=0.$$

\begin{example}
	The following example shows that the right and left derivatives of ECH spectral invariants at a Zoll contact form need not coincide.
	
	For $a_1,a_2>0$, consider the ellipsoid
	$$E(a_1,a_2):=\left\{(z_1,z_2)\in\mathbb C^2\ \middle|\ \frac{\pi|z_1|^2}{a_1}+\frac{\pi|z_2|^2}{a_2}\leq1\right\}$$
	and the standard Liouville form
	$$\lambda_{\mathrm{std}}=\frac12\sum_{j=1}^2(x_j\,\mathrm{d}y_j-y_j\,\mathrm{d}x_j),\qquad z_j=x_j+\mathrm{i}y_j.$$
	Fix $T_0>0$, and set
	$$Y:=\partial E(T_0,T_0),\qquad\lambda:=\lambda_{\mathrm{std}}|_Y,\qquad\xi:=\ker\lambda.$$
	By \cite{Hutchings2011}, the Reeb flow of $\lambda$ is given by
	$$\varphi_\lambda^t(z_1,z_2)=\left(e^{2\pi\mathrm{i}t/T_0}z_1,e^{2\pi\mathrm{i}t/T_0}z_2\right).$$
	Thus $\lambda$ is Zoll with common minimal period $T_0$, and the associated principal $S^1$-bundle is the Hopf fibration
	$$b\colon Y\to\mathbb CP^1\cong S^2,\qquad b(z_1,z_2)=[z_1:z_2].$$
	
	With coefficients in $\mathbb{Z}/2$ and the grading normalized so that the empty orbit set has grading zero, Hutchings's computation of the ECH of an ellipsoid gives
	$$\mathrm{ECH}_k(Y,\xi,0)\cong
	\begin{cases}
		\mathbb{Z}/2,& k=0,2,4,\ldots,\\
		0,&\text{otherwise},
	\end{cases}
	$$
	see \cite[Section~3.7, equation~(3.13)]{Hutchings2014}. For each integer $k\geq0$, let $\zeta_k$ denote the unique nonzero element of $\mathrm{ECH}_{2k}(Y,\xi,0)$. By \cite[Proposition~4.1]{Hutchings2014},
	$$U\zeta_k=\zeta_{k-1},\qquad k\geq1.$$
	
	Let $\{N_k(a_1,a_2)\}_{k\geq0}$ be the sequence obtained by arranging the numbers
	$$ra_1+sa_2,\qquad r,s\in\mathbb Z_{\geq0},$$
	in nondecreasing order, counted with multiplicity and indexed starting at $N_0(a_1,a_2)=0$. By the ellipsoid formula 	\cite{Hutchings2011}, the ECH spectral invariant of the nonzero class of grading $2k$ on $\partial E(a_1,a_2)$ is $N_k(a_1,a_2)$.
	
	In particular, for $a_1=a_2=T_0$, the first few terms of this sequence are
	$$0,\quad T_0,\quad T_0,\quad 2T_0,\quad 2T_0,\quad 2T_0,\quad\ldots.$$
	Taking $\zeta=\zeta_2$, we have $U\zeta=\zeta_1\neq0$ and
	\begin{equation}\label{eq:ellipsoid-common-ECH}
		c_\zeta^{\mathrm{ECH}}(Y,\lambda) =c_{U\zeta}^{\mathrm{ECH}}(Y,\lambda) =T_0.
	\end{equation}
	Thus both $\zeta$ and $U\zeta$ satisfy the assumptions of Theorem~\ref{thm:ECH-right-derivative}, with $m_\zeta=m_{U\zeta}=1$.
	
	Consider the smooth family of ellipsoids
	$$E(T_0e^\varepsilon,T_0e^{-\varepsilon}), \qquad \varepsilon\in\mathbb R.$$
	Define the radial diffeomorphism
	$$\Psi_\varepsilon\colon Y\longrightarrow \partial E(T_0e^\varepsilon,T_0e^{-\varepsilon}), \qquad \Psi_\varepsilon(z)=r_\varepsilon(z)z,$$
	where
	$$r_\varepsilon(z):= \left( \frac{|z_1|^2+|z_2|^2} {e^{-\varepsilon}|z_1|^2 +e^\varepsilon|z_2|^2} \right)^{1/2}.$$
	Indeed, since $\pi(|z_1|^2+|z_2|^2)=T_0$ on $Y$, we have
	$$\frac{\pi r_\varepsilon(z)^2|z_1|^2} {T_0e^\varepsilon} +\frac{\pi r_\varepsilon(z)^2|z_2|^2} {T_0e^{-\varepsilon}}=1.$$
	For every $w\in T_zY$, we have
	$$\mathrm{d}\Psi_\varepsilon(z)w =r_\varepsilon(z)w +\mathrm{d}r_\varepsilon(z)(w)z.$$
	Since $\lambda_{\mathrm{std}}$ vanishes on radial vectors, it follows that
	$$(\Psi_\varepsilon^*\lambda_{\mathrm{std}})_z(w)=(\lambda_{\mathrm{std}})_{r_\varepsilon(z)z}\bigl(\mathrm{d}\Psi_\varepsilon(z)w\bigr)=r_\varepsilon(z)^2(\lambda_{\mathrm{std}})_z(w).$$
	Consequently, the pullback contact form on $Y$ is
	\begin{equation}\label{eq:ellipsoid-deformation}
		\lambda_\varepsilon:=\Psi_\varepsilon^*\bigl(\lambda_{\mathrm{std}}|_{\partial E(T_0e^\varepsilon,T_0e^{-\varepsilon})}\bigr)=\frac{|z_1|^2+|z_2|^2}{e^{-\varepsilon}|z_1|^2+e^\varepsilon|z_2|^2}\lambda=e^{f_\varepsilon}\lambda,
	\end{equation}
	where
	$$f_\varepsilon(z):=\ln\left(\frac{|z_1|^2+|z_2|^2}{e^{-\varepsilon}|z_1|^2+e^\varepsilon|z_2|^2}\right).$$
	Clearly, $f_0\equiv0$.
	
	Differentiating with respect to $\varepsilon$, we obtain
	$$\frac{\partial f_\varepsilon}{\partial\varepsilon}(z)=\frac{e^{-\varepsilon}|z_1|^2-e^\varepsilon|z_2|^2}{e^{-\varepsilon}|z_1|^2+e^\varepsilon|z_2|^2}.$$
	Hence the first variation is
	$$H(z)=\left.\frac{\partial f_\varepsilon}{\partial\varepsilon}(z)\right|_{\varepsilon=0}=\frac{|z_1|^2-|z_2|^2}{|z_1|^2+|z_2|^2}.$$
	Since $H\circ\varphi_\lambda^t=H$ for every $t\in\mathbb R$, it follows from \eqref{eq:f-H-F} that
	$$F(b(z))=\frac1{T_0}\int_0^{T_0}	H(\varphi_\lambda^t(z))\,\mathrm{d}t=H(z)=\frac{|z_1|^2-|z_2|^2}{|z_1|^2+|z_2|^2}.$$
	Under the identification $\mathbb CP^1\cong S^2$ given by
	$$[z_1:z_2]\longmapsto \frac{1}{|z_1|^2+|z_2|^2} \left( 2\operatorname{Re}(z_1\overline{z_2}), 2\operatorname{Im}(z_1\overline{z_2}), |z_1|^2-|z_2|^2 \right),$$
	the function $F$ is the height function $F(x)=x_3$ on $S^2$. In particular, $F$ is a perfect Morse function with precisely two critical points
	$$p_+=[1:0],\qquad p_-=[0:1],$$
	satisfying
	$$F(p_+)=\max F=1,\qquad F(p_-)=\min F=-1.$$
	
	We now compute the ECH spectral invariants of $\lambda_\varepsilon$. Set
	$$a_1(\varepsilon):=T_0e^\varepsilon,\qquad a_2(\varepsilon):=T_0e^{-\varepsilon}.$$
	For $|\varepsilon|<(\ln2)/2$, we have
	$$\max\{a_1(\varepsilon),a_2(\varepsilon)\}=T_0e^{|\varepsilon|}<2T_0e^{-|\varepsilon|}=2\min\{a_1(\varepsilon),a_2(\varepsilon)\}.$$
	For every $r,s\in\mathbb Z_{\geq0}$ with $r+s\geq2$, we have
	$$ra_1(\varepsilon)+sa_2(\varepsilon)\geq2\min\{a_1(\varepsilon),a_2(\varepsilon)\}>\max\{a_1(\varepsilon),a_2(\varepsilon)\}.$$
	Thus the first two positive terms of the sequence $\{N_k(a_1(\varepsilon),a_2(\varepsilon))\}_{k\geq0}$ are $\min\{a_1(\varepsilon),a_2(\varepsilon)\}$ and $\max\{a_1(\varepsilon),a_2(\varepsilon)\}$.
	
	Since $\zeta=\zeta_2$ and $U\zeta=\zeta_1$, the ellipsoid formula and the radial identification above give
	\begin{equation}\label{eq:ellipsoid-ECH-example}
		\begin{aligned}
			c_\zeta^{\mathrm{ECH}}(Y,\lambda_\varepsilon)
			&=N_2(a_1(\varepsilon),a_2(\varepsilon)) =T_0e^{|\varepsilon|},\\
			c_{U\zeta}^{\mathrm{ECH}}(Y,\lambda_\varepsilon)
			&=N_1(a_1(\varepsilon),a_2(\varepsilon)) =T_0e^{-|\varepsilon|}.
		\end{aligned}
	\end{equation}
	
	Consequently, by \eqref{eq:ECH-right-derivative} and \eqref{eq:ECH-left-derivative}, we obtain
	\begin{align*}
		a_\zeta(F) &=\left.\frac{\mathrm{d}}{\mathrm{d}\varepsilon} c_\zeta^{\mathrm{ECH}}(Y,\lambda_\varepsilon) \right|_{\varepsilon=0^+} =T_0=T_0F(p_+),\\
		-a_\zeta(-F) &=\left.\frac{\mathrm{d}}{\mathrm{d}\varepsilon} c_\zeta^{\mathrm{ECH}}(Y,\lambda_\varepsilon) 	\right|_{\varepsilon=0^-} =-T_0=T_0F(p_-).
	\end{align*}
	Similarly,
	\begin{align*}
		a_{U\zeta}(F) &=\left.\frac{\mathrm{d}}{\mathrm{d}\varepsilon} c_{U\zeta}^{\mathrm{ECH}}(Y,\lambda_\varepsilon) \right|_{\varepsilon=0^+} 	=-T_0=T_0F(p_-),\\
		-a_{U\zeta}(-F) &=\left.\frac{\mathrm{d}}{\mathrm{d}\varepsilon} c_{U\zeta}^{\mathrm{ECH}}(Y,\lambda_\varepsilon) \right|_{\varepsilon=0^-} =T_0=T_0F(p_+).
	\end{align*}
	In particular,
	$$a_\zeta(F)+a_\zeta(-F)=2T_0\neq0,$$
	whereas
	$$a_{U\zeta}(F)+a_{U\zeta}(-F)=-2T_0\neq0.$$
	Thus neither of the functions
	$$\varepsilon\longmapsto c_\zeta^{\mathrm{ECH}}(Y,\lambda_\varepsilon), \qquad \varepsilon\longmapsto c_{U\zeta}^{\mathrm{ECH}}(Y,\lambda_\varepsilon)$$
	is differentiable at $\varepsilon=0$, even though the family $\lambda_\varepsilon$ is real analytic in $\varepsilon$ and $F$ is a perfect Morse function.
\end{example}

\section{Contact volume integrals and equidistribution of closed Reeb orbits}
\label{sec:contact-volume-equidistribution}

The study of equidistribution of closed Reeb orbits is closely related to the asymptotic and variational properties of ECH spectral invariants. Motivated by the work of Marques, Neves and Song \cite{MarquesNevesSong2019} on the equidistribution of minimal hypersurfaces, Irie \cite[Theorem~1.1]{Irie2021} proved that, for a $C^\infty$-generic contact form $\lambda$ on a closed contact three-manifold, there exists a sequence of positive Reeb currents converging weakly to $\mathrm{d}\lambda$. As a consequence, he obtained an equidistributed sequence of simple closed Reeb orbits \cite[Corollary~1.4]{Irie2021}.

In the setting of geodesic flows, H.~Liu and L.~Liu \cite[Theorems~1.1 and~1.2]{LiuLiu2025} established analogous approximation results for contact volume integrals on unit cotangent bundles of closed surfaces, where the functions are pulled back from the base surface. They further proved the existence of equidistributed sequences of nondegenerate closed geodesics for $C^\infty$-generic Finsler, symmetric Finsler and Riemannian metrics on closed surfaces \cite[Theorems~1.3 and~1.4]{LiuLiu2025}.

An important ingredient in Irie's argument is the relation between derivatives of ECH spectral invariants and positive Reeb currents. More precisely, \cite[Lemma~3.4]{Irie2021} expresses the derivatives of an ECH spectral invariant along a finite-dimensional family of contact forms at a nondegenerate contact form, under a differentiability assumption, in terms of a positive Reeb current.

In this section, we consider a fixed Zoll contact form $\lambda$. Although $\lambda$ is degenerate, Theorem~\ref{thm:ECH-right-derivative} allows us to regard the right derivatives of ECH spectral invariants as functionals $a_\zeta$ on $C^\infty(\Sigma,\mathbb R)$. We investigate the directional derivatives of these functionals at suitable functions and use them to obtain an exact representation of finitely many contact volume integrals. The same Hamiltonian diffeomorphisms and positive weights can be chosen simultaneously for all nonzero ECH classes with positive spectral invariant. As a consequence, we obtain a sequence of positive Reeb currents, independent of the choice of the ECH class, converging weakly to $\mathrm{d}\lambda$. We further obtain an equidistributed sequence of pairwise distinct simple closed Reeb orbits of $\lambda$.

Throughout this section, let $(Y,\lambda)$ be a closed connected contact three-manifold with $\lambda$ Zoll, and write $\xi=\ker\lambda$. Denote by $T_0$ the common minimal period of its Reeb orbits and by $b\colon Y\to\Sigma$ the associated principal $S^1$-bundle. Let $\omega$ be the symplectic form on $\Sigma$ determined by $b^*\omega=\mathrm{d}\lambda$.

\subsection{Orbit averages and positive Reeb currents}
\label{subsec:orbit-averages-currents}
For every $\psi\in C^\infty(Y,\mathbb R)$, define its orbit average $F_\psi\in C^\infty(\Sigma,\mathbb R)$ by
\begin{equation}\label{eq:orbit-average-psi}
	F_\psi(b(y)):=\frac{1}{T_0}\int_0^{T_0}\psi\bigl(\varphi_\lambda^t(y)\bigr)\,\mathrm{d}t.
\end{equation}
By periodicity of the Reeb flow, the right-hand side depends only on $b(y)$. Moreover, $F_\psi$ is smooth since $b$ admits smooth local sections. For each $p\in\Sigma$, denote by $\gamma_p$ the simple closed Reeb orbit with image $b^{-1}(p)$, oriented by $R_\lambda$.

Set
$$V:=\operatorname{vol}(Y,\lambda)=\int_Y\lambda\wedge\mathrm{d}\lambda$$
and let $\mu$ be the probability measure on $\Sigma$ given by
$$\mathrm{d}\mu:=\frac{\omega}{\int_\Sigma\omega}.$$

\begin{lemma}\label{lem:contact-volume-average}
	For every $\psi\in C^\infty(Y,\mathbb R)$, one has
	\begin{equation}\label{eq:contact-volume-average}
		\int_Y\psi\lambda\wedge\mathrm{d}\lambda=T_0\int_\Sigma F_\psi\,\omega.
	\end{equation}
	In particular,
	\begin{equation}\label{eq:contact-volume-normalized}
		V=T_0\int_\Sigma\omega,\qquad\frac1V\int_Y\psi\lambda\wedge\mathrm{d}\lambda=\int_\Sigma F_\psi\,\mathrm{d}\mu.
	\end{equation}
\end{lemma}

\begin{proof}
	Since $\mathrm{d}\lambda=b^*\omega$, integration along the fibres gives
	$$\int_Y\psi\lambda\wedge\mathrm{d}\lambda=\int_\Sigma\left(\int_{\gamma_p}\psi\lambda\right)\omega.$$
	For every $p\in\Sigma$ and every $y\in b^{-1}(p)$, using $\lambda(R_\lambda)=1$, we obtain
	$$\int_{\gamma_p}\psi\lambda=\int_0^{T_0}\psi\bigl(\varphi_\lambda^t(y)\bigr)	\,\mathrm{d}t=T_0F_\psi(p).$$
	This proves \eqref{eq:contact-volume-average}. Taking $\psi\equiv1$, we obtain
	$$V=T_0\int_\Sigma\omega.$$
	The second identity in \eqref{eq:contact-volume-normalized} now follows from \eqref{eq:contact-volume-average} and the definition of $\mu$.
\end{proof}

Following Irie \cite[Section~1.1]{Irie2021}, set
$$
\begin{aligned}
	\mathscr{P}(Y,\lambda)&:= \left\{ \gamma\colon\mathbb R/T_\gamma\mathbb Z\to Y\ \middle|\ T_\gamma>0,\ \dot\gamma=R_\lambda(\gamma)\right\},\\
	\mathscr{P}_{\mathrm{inj}}(Y,\lambda)&:=\left\{\gamma\in\mathscr{P}(Y,\lambda)\ \middle|\ \gamma\text{ is injective}\right\},\\
	\mathscr{P}_{\mathrm{emb}}(Y,\lambda)&:=\left\{\operatorname{Im}(\gamma)\ \middle|\ \gamma\in\mathscr{P}(Y,\lambda)\right\}.
\end{aligned}
$$

\begin{definition}[{\cite[Section~1.1]{Irie2021}}]
	A \emph{positive Reeb current} on $(Y,\lambda)$ is a $1$-current on $Y$ of the form
	$$C=\sum_{i=1}^k a_i\gamma_i,$$
	where $k$ is a nonnegative integer, $a_1,\ldots,a_k$ are positive real numbers and $\gamma_1,\ldots,\gamma_k$ are distinct elements of $\mathscr{P}_{\mathrm{emb}}(Y,\lambda)$, oriented by $R_\lambda$. Thus
	$$C(\alpha)=\sum_{i=1}^k a_i\int_{\gamma_i}\alpha,\qquad\alpha\in\Omega^1(Y).$$
	We denote by $\mathscr{C}(Y,\lambda)$ the set of all positive Reeb currents on $(Y,\lambda)$. We also set
	$$\mathscr{C}_{\mathbb Z}(Y,\lambda):=\left\{\sum_{i=1}^k a_i\gamma_i\in\mathscr{C}(Y,\lambda)\;\middle|\;a_1,\ldots,a_k\in\mathbb Z_{>0}\right\}.$$
\end{definition}

For $C=\sum_{i=1}^k a_i\gamma_i \in\mathscr{C}(Y,\lambda)$, its support, by the definition of \cite{Schwartz1955}, is
$$\operatorname{supp}(C):=\bigcup_{i=1}^k\gamma_i.$$
Since $\lambda$ is Zoll with common minimal period $T_0$, we have
$$C(\lambda)=T_0\sum_{i=1}^k a_i.$$

We regard $\mathrm{d}\lambda$ as the $1$-current defined by
$$d\lambda(\alpha)=\int_Y\alpha\wedge\mathrm{d}\lambda,\qquad\alpha\in\Omega^1(Y).$$
A sequence $\{C_N\}_{N\geq1}\subset\mathscr{C}(Y,\lambda)$ is said to \emph{converge weakly} to $\mathrm{d}\lambda$ if
$$\lim_{N\to\infty}C_N(\alpha)=\int_Y\alpha\wedge\mathrm{d}\lambda$$
for every $\alpha\in\Omega^1(Y)$.

As observed in \cite[Remark~1.2]{Irie2021}, it is equivalent to
$$\lim_{N\to\infty}C_N(\psi \lambda)=\int_Y \psi\lambda\wedge\mathrm{d}\lambda,$$
where $\psi\in C^\infty(Y,\mathbb R)$. Indeed, for every $\alpha\in\Omega^1(Y)$, set
$$\psi:=\alpha(R_\lambda),\qquad\beta:=\alpha-\psi\lambda.$$
Then $\beta(R_\lambda)=0$, and hence
$$C(\beta)=0,\qquad\beta\wedge\mathrm{d}\lambda=0$$
for every $C\in\mathscr{C}(Y,\lambda)$. Consequently,
\begin{equation}\label{eq:Reeb-current-test}
	C(\alpha)=C(\psi\lambda),\qquad \int_Y\alpha\wedge\mathrm{d}\lambda
	=\int_Y\psi\lambda\wedge\mathrm{d}\lambda.
\end{equation}

\subsection{G\^ateaux derivatives and critical point multiplicities}
\label{subsec:directional-derivatives}
For convenience, set
$$\mathscr{E}_+(Y,\lambda):=\left\{\zeta\in\mathrm{ECH}(Y,\xi)\setminus\{0\}\ \middle|\ c_\zeta^{\mathrm{ECH}}(Y,\lambda)>0\right\}.$$
For any $\zeta\in\mathscr{E}_+(Y,\lambda)$, by spectrality and the Zoll assumption, we may write
$$E_\zeta:=c_\zeta^{\mathrm{ECH}}(Y,\lambda)=m_\zeta T_0,\qquad m_\zeta\in\mathbb Z_{>0}.$$

By Theorem~\ref{thm:ECH-right-derivative}, the functional
$$a_\zeta\colon C^\infty(\Sigma,\mathbb R)\longrightarrow\mathbb R$$
is well defined by
$$a_\zeta(K):= \left.\frac{\mathrm{d}}{\mathrm{d}u} c_\zeta^{\mathrm{ECH}}(Y,\lambda_{u,K}) \right|_{u=0^+},\qquad \lambda_{u,K}:=e^{u(K\circ b)}\lambda.$$

Let $K\in C^\infty(\Sigma,\mathbb R)$ satisfy the assumptions of Theorem~\ref{thm:contact-volume}. Such functions exist on every closed surface. Indeed, let $K_0$ be a Morse function on $\Sigma$ with $\operatorname{Crit}(K_0)=\{q_1,\ldots,q_d\}$. Choose pairwise disjoint open neighbourhoods $U_j$ of $q_j$ and smooth cutoff functions $\chi_j\in C^\infty(\Sigma,[0,1])$ satisfying
$$\operatorname{supp}(\chi_j)\subset U_j,\qquad\chi_j\equiv1\quad\text{in a neighbourhood of }q_j.$$
For $\mathbf t=(t_1,\ldots,t_d)\in\mathbb R^d$, set
$$K_{\mathbf t}:=K_0+\sum_{j=1}^d t_j\chi_j.$$
Since the cutoff functions are fixed and locally constant near the critical points of $K_0$, and since $|\mathrm{d}K_0|$ is bounded away from zero outside these neighbourhoods, for all sufficiently small $|\mathbf t|$ we have
$$\operatorname{Crit}(K_{\mathbf t})=\operatorname{Crit}(K_0),\qquad K_{\mathbf t}(q_j)=K_0(q_j)+t_j,\quad 1\leq j\leq d.$$
The vectors of critical values violating \eqref{eq:distinct-critical-value-sums} form a countable union of proper hyperplanes in $\mathbb R^d$. Since this union has Lebesgue measure zero, $\mathbf t$ can be chosen arbitrarily close to zero so that $K_{\mathbf t}$ satisfies \eqref{eq:distinct-critical-value-sums}.

The following lemma provides an analogue of Irie's variational formula \cite[Lemma~3.4]{Irie2021} for the functionals $a_\zeta$. In particular, we establish the G\^ateaux differentiability \cite{Yamamuro1975} of $a_\zeta$ at $K$ without requiring the critical points of $K$ to be nondegenerate.

\begin{lemma}\label{lem:ECH-directional-derivative}
	For any $\zeta\in\mathscr{E}_+(Y,\lambda)$, there exist unique nonnegative integers $m_1^\zeta,\ldots,m_d^\zeta$ satisfying
	\begin{equation}\label{eq:ECH-critical-multiplicities}
		\sum_{j=1}^d m_j^\zeta=m_\zeta,\qquad a_\zeta(K)=T_0\sum_{j=1}^d m_j^\zeta K(q_j).
	\end{equation}
	Moreover, $a_\zeta$ is G\^ateaux differentiable at $K$, with
	\begin{equation}\label{eq:ECH-directional-derivative}
		Da_\zeta(K)[G]:=\left.\frac{\mathrm{d}}{\mathrm{d}t} a_\zeta(K+tG)\right|_{t=0} =T_0\sum_{j=1}^d m_j^\zeta G(q_j)
	\end{equation}
	for any $G\in C^\infty(\Sigma,\mathbb R)$.
\end{lemma}

\begin{proof}
	Fix $\zeta\in\mathscr{E}_+(Y,\lambda)$. By Theorem~\ref{thm:ECH-right-derivative}, there exist critical points $p_1^\zeta,\ldots,p_{m_\zeta}^\zeta$ of $K$, with repetitions allowed, such that
	$$a_\zeta(K)=T_0\sum_{i=1}^{m_\zeta}K(p_i^\zeta).$$
	For each $1\leq j\leq d$, set
	$$m_j^\zeta:=\#\left\{i\in\{1,\ldots,m_\zeta\}\mid p_i^\zeta=q_j\right\}.$$
	Then \eqref{eq:ECH-critical-multiplicities} holds. The uniqueness of $m_1^\zeta,\ldots,m_d^\zeta$ follows from \eqref{eq:distinct-critical-value-sums}.
	
	We first suppose that $G$ is constant in a neighbourhood of each critical point of $K$. Choose pairwise disjoint open neighbourhoods $U_j$ of $q_j$ such that
	$$G|_{U_j}\equiv G(q_j),\qquad 1\leq j\leq d.$$
	Then
	$$\mathrm{d}(K+tG)=\mathrm{d}K \qquad\text{on }\bigcup_{j=1}^d U_j.$$
	Since the compact set $\Sigma\setminus\bigcup_{j=1}^d U_j$ contains no critical point of $K$, there exists $\delta>0$ such that
	$$|\mathrm{d}K|\geq\delta\qquad\text{on }\Sigma\setminus\bigcup_{j=1}^d U_j.$$
	For sufficiently small $|t|$, we have
	$$|\mathrm{d}(K+tG)|\geq\delta-|t|\|\mathrm{d}G\|_{C^0(\Sigma)}>0$$
	on $\Sigma\setminus\bigcup_{j=1}^d U_j$. It follows that
	$$\operatorname{Crit}(K+tG)=\operatorname{Crit}(K).$$
	
	Set
	$$\mathcal M_\zeta:=\left\{\mathbf n=(n_1,\ldots,n_d)\in\mathbb Z_{\geq0}^d\ \middle|\ \sum_{j=1}^d n_j=m_\zeta\right\}.$$
	For each $\mathbf n\in\mathcal M_\zeta$, define
	$$h_{\mathbf n}(t):=T_0\sum_{j=1}^d n_j\bigl(K(q_j)+tG(q_j)\bigr).$$
	By Theorem~\ref{thm:ECH-right-derivative}, we have
	\begin{equation}\label{eq:ECH-finite-affine-values}
		a_\zeta(K+tG)\in\left\{h_{\mathbf n}(t)\mid\mathbf n\in\mathcal M_\zeta\right\}
	\end{equation}
	for all sufficiently small $|t|$.
	
	Write $\mathbf m^\zeta:=(m_1^\zeta,\ldots,m_d^\zeta)$. By \eqref{eq:ECH-critical-multiplicities} and \eqref{eq:distinct-critical-value-sums}, we have
	$$a_\zeta(K)=h_{\mathbf m^\zeta}(0)\neq h_{\mathbf n}(0)$$
	for every $\mathbf n\in\mathcal M_\zeta \setminus\{\mathbf m^\zeta\}$. By \eqref{eq:right-derivative-Lipschitz}, the function $t\mapsto a_\zeta(K+tG)$ is continuous. Since $\mathcal M_\zeta$ is finite and each $h_{\mathbf n}$ is continuous, for all sufficiently small $|t|$ we have
	$$a_\zeta(K+tG)\neq h_{\mathbf n}(t)$$
	for every $\mathbf n\in\mathcal M_\zeta \setminus\{\mathbf m^\zeta\}$. Consequently, \eqref{eq:ECH-finite-affine-values} gives
	$$a_\zeta(K+tG)=h_{\mathbf m^\zeta}(t)=T_0\sum_{j=1}^d m_j^\zeta
	\bigl(K(q_j)+tG(q_j)\bigr).$$
	Subtracting $a_\zeta(K)$ from both sides, we obtain
	\begin{equation}\label{eq:locally-constant-variation}
		a_\zeta(K+tG)-a_\zeta(K)=tT_0\sum_{j=1}^d m_j^\zeta G(q_j)
	\end{equation}
	for all sufficiently small $|t|\geq 0$.
	
	We now consider an arbitrary $G\in C^\infty(\Sigma,\mathbb R)$. Fix $\eta>0$ and choose pairwise disjoint open neighbourhoods $U_j$ of $q_j$ such that
	$$|G(x)-G(q_j)|<\eta\qquad\text{for every }x\in U_j,\quad 1\leq j\leq d.$$
	Choose smooth cutoff functions $\chi_j\in C^\infty(\Sigma,[0,1])$ satisfying
	$$\operatorname{supp}(\chi_j)\subset U_j,\qquad \chi_j\equiv1\quad\text{in a neighbourhood of }q_j,$$
	and set
	$$G_\eta:=G+\sum_{j=1}^d \chi_j\bigl(G(q_j)-G\bigr).$$
	Then $G_\eta$ is constant in a neighbourhood of each critical point of $K$. Moreover, since the sets $U_j$ are pairwise disjoint, we have
	$$G_\eta(q_j)=G(q_j),\qquad 1\leq j\leq d,\qquad 	\|G_\eta-G\|_{C^0(\Sigma)}\leq\eta.$$
	
	Applying \eqref{eq:locally-constant-variation} to $G_\eta$, we obtain
	$$\frac{a_\zeta(K+tG_\eta)-a_\zeta(K)}{t} =T_0\sum_{j=1}^d m_j^\zeta G_\eta(q_j) =T_0\sum_{j=1}^d m_j^\zeta G(q_j)$$
	for all sufficiently small $|t|>0$.
	
	By \eqref{eq:right-derivative-Lipschitz}, we have
	\begin{align*}
		\left|\frac{a_\zeta(K+tG)-a_\zeta(K)}{t}-T_0\sum_{j=1}^d m_j^\zeta G(q_j)\right|& =\frac{|a_\zeta(K+tG)-a_\zeta(K+tG_\eta) |}{|t|}\\
		&\leq E_\zeta\|G-G_\eta\|_{C^0(\Sigma)}\leq E_\zeta\eta.
	\end{align*}
	Taking the upper limit as $t\to0$, we obtain
	$$\limsup_{t\to0} \left| \frac{a_\zeta(K+tG)-a_\zeta(K)}{t} 	-T_0\sum_{j=1}^d m_j^\zeta G(q_j) \right| \leq E_\zeta\eta.$$
	Since $\eta>0$ is arbitrary, it follows that
	$$Da_\zeta(K)[G] =T_0\sum_{j=1}^d m_j^\zeta G(q_j).$$
	
	The right-hand side is linear in $G$ and satisfies
	$$|Da_\zeta(K)[G]| \leq T_0\sum_{j=1}^d m_j^\zeta\|G\|_{C^0(\Sigma)} 	=E_\zeta\|G\|_{C^0(\Sigma)}.$$
	Thus $Da_\zeta(K)$ is a continuous linear functional on $C^\infty(\Sigma,\mathbb R)$. This completes the proof.
\end{proof}

\subsection{Diffeomorphism invariance}
\label{subsec:diffeomorphism-Reeb-currents}

Let $\operatorname{Diff}_0(\Sigma)$ denote the group of smooth diffeomorphisms of $\Sigma$ that are smoothly isotopic to the identity. For every $K\in C^\infty(\Sigma,\mathbb R)$ and every $\phi\in\operatorname{Diff}_0(\Sigma)$, set
$$K_\phi:=K\circ\phi^{-1}.$$

It is a classical fact that every Hamiltonian diffeomorphism of the base of a Boothby--Wang bundle admits a lift to a strict contact diffeomorphism isotopic to the identity through strict contact diffeomorphisms. See \cite[Section~3]{MullerSpaeth2013}. Together with \eqref{eq:contact-isotopy-ECH}, this implies the invariance of $a_\zeta$ under Hamiltonian diffeomorphisms of $(\Sigma,\omega)$.

In fact, the critical value formula \eqref{eq:ECH-right-derivative} and the continuity of $a_\zeta$ \eqref{eq:right-derivative-Lipschitz} yield a stronger invariance property. We show that $a_\zeta$ is invariant under the action of $\operatorname{Diff}_0(\Sigma)$ and describe the corresponding transformation of its G\^ateaux derivatives.

\begin{lemma}\label{lem:Hamiltonian-ECH-invariance}
	For every $\zeta\in\mathscr{E}_+(Y,\lambda)$, every $K\in C^\infty(\Sigma,\mathbb R)$ and every $\phi\in\operatorname{Diff}_0(\Sigma)$, one has
	\begin{equation}\label{eq:Hamiltonian-ECH-invariance}
		a_\zeta(K_\phi)=a_\zeta(K).
	\end{equation}
	
	Moreover, suppose that $\operatorname{Crit}(K)=\{q_1,\ldots,q_d\}$
	and that $K$ satisfies \eqref{eq:distinct-critical-value-sums}. Then $a_\zeta$ is G\^ateaux differentiable at $K_\phi$ and, for every $G\in C^\infty(\Sigma,\mathbb R)$,
	\begin{equation}\label{eq:Hamiltonian-ECH-derivative}
		Da_\zeta(K_\phi)[G]=Da_\zeta(K)[G\circ\phi]=T_0\sum_{j=1}^d m_j^\zeta G(\phi(q_j)),
	\end{equation}
	where the nonnegative integers $m_1^\zeta,\ldots,m_d^\zeta$ are uniquely determined by \eqref{eq:ECH-critical-multiplicities}.
\end{lemma}

\begin{proof}
	Fix $\zeta\in\mathscr{E}_+(Y,\lambda)$, $K\in C^\infty(\Sigma,\mathbb R)$ and $\phi\in\operatorname{Diff}_0(\Sigma)$. Choose a smooth isotopy $\{\phi_t\}_{t\in[0,1]}$ satisfying
	$$\phi_0=\mathrm{id}_\Sigma,\qquad\phi_1=\phi,$$
	and set $K_t:=K\circ\phi_t^{-1}$. Since
	$$\mathrm{d}(K_t)_{\phi_t(p)}=\mathrm{d}K_p\circ\mathrm{d}(\phi_t^{-1})_{\phi_t(p)}$$
	for every $p\in\Sigma$, we have
	$$\operatorname{Crit}(K_t)=\phi_t(\operatorname{Crit}(K)).$$
	Moreover, $K_t(\phi_t(p))=K(p)$. Consequently,
	\begin{equation}\label{eq:diffeomorphism-critical-values}
		K_t(\operatorname{Crit}(K_t))
		=K(\operatorname{Crit}(K))
	\end{equation}
	for every $t\in[0,1]$.
	
	Consider the smooth function
	$$\mathcal F_{m_\zeta}\colon \Sigma^{m_\zeta}\longrightarrow\mathbb R,\qquad \mathcal F_{m_\zeta}(p_1,\ldots,p_{m_\zeta}):=T_0\sum_{j=1}^{m_\zeta}K(p_j).$$
	Since
	$$\mathrm{d}(\mathcal F_{m_\zeta})_{(p_1,\ldots,p_{m_\zeta})}(v_1,\ldots,v_{m_\zeta})=T_0\sum_{j=1}^{m_\zeta}\mathrm{d}K_{p_j}(v_j),$$
	we obtain
	$$\operatorname{Crit}(\mathcal F_{m_\zeta})=\operatorname{Crit}(K)^{m_\zeta}.$$
	By Sard's theorem, the set of critical values
	$$\mathcal F_{m_\zeta} \bigl(\operatorname{Crit}(\mathcal F_{m_\zeta})\bigr)$$
	has Lebesgue measure zero in $\mathbb R$.
	
	On the other hand, by Theorem~\ref{thm:ECH-right-derivative}, for every $t\in[0,1]$ there exist critical points $p_1(t),\ldots,p_{m_\zeta}(t)$ of $K_t$, with repetitions allowed, such that
	$$a_\zeta(K_t)=T_0\sum_{j=1}^{m_\zeta}K_t(p_j(t)).$$
	It follows from \eqref{eq:diffeomorphism-critical-values} that
	\begin{equation}\label{eq:diffeomorphism-critical-set}
		a_\zeta(K_t)\in \mathcal F_{m_\zeta} \bigl(\operatorname{Crit}(\mathcal F_{m_\zeta})\bigr)
	\end{equation}
	for every $t\in[0,1]$.
	
	By \eqref{eq:right-derivative-Lipschitz}, we have
	$$|a_\zeta(K_t)-a_\zeta(K_s)|\leq E_\zeta\|K_t-K_s\|_{C^0(\Sigma)}$$
	for every $s,t\in[0,1]$. Since $\{\phi_t\}_{t\in[0,1]}$ is a smooth isotopy and $\Sigma$ is compact, the map
	$$[0,1]\longrightarrow C^0(\Sigma,\mathbb R), \qquad t\longmapsto K_t$$
	is continuous. Hence the function $t\mapsto a_\zeta(K_t)$ is continuous on $[0,1]$. However, by \eqref{eq:diffeomorphism-critical-set}, its image is contained in a set of Lebesgue measure zero. Thus this function is constant, and
	$$a_\zeta(K_\phi)=a_\zeta(K_1)=a_\zeta(K_0)=a_\zeta(K).$$
	This proves \eqref{eq:Hamiltonian-ECH-invariance}.
	
	Suppose now that $\operatorname{Crit}(K)=\{q_1,\ldots,q_d\}$ and that $K$ satisfies \eqref{eq:distinct-critical-value-sums}. Since
	$$\operatorname{Crit}(K_\phi)=\phi(\operatorname{Crit}(K))=\{\phi(q_1),\ldots,\phi(q_d)\},\qquad
	K_\phi(\phi(q_j))=K(q_j),$$
	the function $K_\phi$ also satisfies \eqref{eq:distinct-critical-value-sums}. By Lemma~\ref{lem:ECH-directional-derivative}, $a_\zeta$ is G\^ateaux differentiable at both $K$ and $K_\phi$.
	
	For every $G\in C^\infty(\Sigma,\mathbb R)$ and 	$t\in\mathbb R$, we have
	$$K_\phi+tG=(K+tG\circ\phi)\circ\phi^{-1}.$$
	Applying \eqref{eq:Hamiltonian-ECH-invariance} to $K+tG\circ\phi$, we obtain
	$$a_\zeta(K_\phi+tG)=a_\zeta(K+tG\circ\phi).$$
	Differentiating both sides at $t=0$ and using \eqref{eq:ECH-directional-derivative}, we conclude that
	$$Da_\zeta(K_\phi)[G]=Da_\zeta(K)[G\circ\phi]=T_0\sum_{j=1}^d m_j^\zeta(G\circ\phi)(q_j)=T_0\sum_{j=1}^d m_j^\zeta G(\phi(q_j)).$$
	This proves \eqref{eq:Hamiltonian-ECH-derivative} and completes the proof.
\end{proof}

\begin{remark}
	The invariance property	\eqref{eq:Hamiltonian-ECH-invariance} holds for every smooth function $K$ on $\Sigma$, without any assumption on its critical points or critical values. In particular, it does not require $\phi$ to preserve the symplectic form $\omega$. The additional assumptions on $K$ are used to obtain the explicit derivative formula \eqref{eq:Hamiltonian-ECH-derivative}.
\end{remark}

We now relate the directional derivatives of $a_\zeta$ to positive Reeb currents. This gives an analogue of Irie's variational formula \cite[Lemma~3.4]{Irie2021} for the functionals $a_\zeta$ at a fixed Zoll contact form.

In the remainder of this section, let $K\in C^\infty(\Sigma,\mathbb R)$ satisfy \eqref{eq:distinct-critical-value-sums}, with $\operatorname{Crit}(K)=\{q_1,\ldots,q_d\}$. For every $\zeta\in\mathscr{E}_+(Y,\lambda)$ and every $\phi\in\operatorname{Diff}_0(\Sigma)$, define the positive Reeb current
\begin{equation}\label{eq:ECH-Reeb-current}
	C_\phi^\zeta:=\sum_{j=1}^d m_j^\zeta\gamma_{\phi(q_j)}\in\mathscr{C}_{\mathbb Z}(Y,\lambda),
\end{equation}
where terms with zero multiplicity are omitted.

\begin{corollary}\label{cor:ECH-derivative-Reeb-current}
	For every $\zeta\in\mathscr{E}_+(Y,\lambda)$ and every $\phi\in\operatorname{Diff}_0(\Sigma)$, one has
	\begin{equation}\label{eq:ECH-Reeb-current-action}
		C_\phi^\zeta(\lambda)=E_\zeta.
	\end{equation}
	Moreover, for every $\psi\in C^\infty(Y,\mathbb R)$,
	\begin{equation}\label{eq:derivative-current-identity}
		Da_\zeta(K_\phi)[F_\psi]=C_\phi^\zeta(\psi\lambda).
	\end{equation}
\end{corollary}

\begin{proof}
	Since $\lambda$ is Zoll with common minimal period $T_0$, it follows from \eqref{eq:ECH-critical-multiplicities} that
	$$C_\phi^\zeta(\lambda)=\sum_{j=1}^d m_j^\zeta\int_{\gamma_{\phi(q_j)}}\lambda=T_0\sum_{j=1}^d m_j^\zeta=m_\zeta T_0=E_\zeta.$$
	This proves \eqref{eq:ECH-Reeb-current-action}.
	
	For every $\psi\in C^\infty(Y,\mathbb R)$ and every $p\in\Sigma$, \eqref{eq:orbit-average-psi} gives
	$$\int_{\gamma_p}\psi\lambda=T_0F_\psi(p).$$
	Consequently, by \eqref{eq:Hamiltonian-ECH-derivative}, we obtain
	$$C_\phi^\zeta(\psi\lambda)=\sum_{j=1}^d m_j^\zeta
		\int_{\gamma_{\phi(q_j)}}\psi\lambda=T_0\sum_{j=1}^d m_j^\zeta F_\psi(\phi(q_j))=Da_\zeta(K_\phi)[F_\psi].$$
	This proves \eqref{eq:derivative-current-identity}.
\end{proof}

In particular, the preceding construction allows us to move the supports of the positive Reeb currents $C_\phi^\zeta$ by varying $\phi$, while keeping their multiplicities and total actions unchanged. Since $\operatorname{Ham}(\Sigma,\omega) \subset\operatorname{Diff}_0(\Sigma)$, all the preceding identities hold, in particular, for Hamiltonian diffeomorphisms of $(\Sigma,\omega)$. We shall use this observation in the proof of
Theorem~\ref{thm:contact-volume}.

\subsection{Proof of Theorem~\ref{thm:contact-volume} and weak convergence}
\label{subsec:proof-contact-volume}

We recall two results used in the proof of Theorem~\ref{thm:contact-volume}. The first lemma is an immediate consequence of \cite[Corollary~2]{BayerTeichmann2006} applied to the map $(G_1,\ldots,G_N)$ with $G_1\equiv1$. The second is the multiple transitivity of the Hamiltonian diffeomorphism group.

\begin{lemma}[{\cite[Corollary~2]{BayerTeichmann2006}}]
	\label{lem:finite-integration}
	Let $(X,\nu)$ be a probability space, let $A\subset X$ be a measurable subset of full measure, and let $G_1,\ldots,G_N$ be integrable real-valued functions on $X$ with $G_1\equiv1$. Then there exist an integer $1\leq r\leq N$, points $x_1,\ldots,x_r\in A$ and positive weights $\theta_1,\ldots,\theta_r$ with $\sum_{h=1}^r\theta_h=1$ such that
	$$\int_XG_i\,\mathrm{d}\nu=\sum_{h=1}^r\theta_hG_i(x_h),\qquad 1\leq i\leq N.$$
\end{lemma}

\begin{lemma}[{\cite[Theorem, part~(3)]{MichorVizman1994}}]
	\label{lem:Hamiltonian-transitivity}
	Let $(\Sigma,\omega)$ be a connected closed	symplectic surface. For every integer $d\geq1$ and any two ordered $d$-tuples of pairwise distinct points
	$$(q_1,\ldots,q_d),\qquad(x_1,\ldots,x_d)$$
	in $\Sigma$, there exists $\phi\in\operatorname{Ham}(\Sigma,\omega)$ such that
	$$\phi(q_j)=x_j,\qquad 1\leq j\leq d.$$
\end{lemma}

We are now ready to prove Theorem~\ref{thm:contact-volume}.

\begin{proof}[Proof of Theorem~\ref{thm:contact-volume}]
	Fix an integer $N\geq1$ and functions $\psi_1,\ldots,\psi_N\in C^\infty(Y,\mathbb R)$ with $\psi_1\equiv1$. Set $F_i:=F_{\psi_i}$ for $1\leq i\leq N$. In particular, $F_1\equiv1$.
	
	Each point $p\in\Sigma$ corresponds to a unique simple closed Reeb orbit, which we identify with its image $\gamma_p:=b^{-1}(p)$. Let $\gamma_{p_1},\ldots,\gamma_{p_l}$ be the prescribed simple  closed Reeb orbits to be avoided, and let
	$$A:=\{p_1,\ldots,p_l\}\subset\Sigma$$
	be the finite set corresponding to them. Since distinct fibres of $b$ are disjoint, for every $x\in\Sigma\setminus A$ we have
	$$\gamma_x\cap\gamma_{p_\tau} =b^{-1}(x)\cap b^{-1}(p_\tau) =\varnothing,\qquad 1\leq \tau\leq l.$$
	Consider the subset
	$$\mathcal P:=\left\{(x_1,\ldots,x_d)\in(\Sigma\setminus A)^d\ \middle|\ x_j\neq x_k\text{ for }j\neq k\right\},$$
	which is open in $\Sigma^d$ and hence measurable.
	
	Since $\mu$ has no atoms and $A$ is finite, we have 
	$$\mu(A)=\sum_{\tau=1}^l\mu(\{p_\tau\})=0,$$
	and thus $\mu(\Sigma\setminus A)=1$. Let $\mu^{\otimes d}$ denote the $d$-fold product measure of $\mu$ on $\Sigma^d$. For distinct indices $j,k\in\{1,\ldots,d\}$, define
	$$\Delta_{jk}:=\{(x_1,\ldots,x_d)\in\Sigma^d\mid x_j=x_k\}.$$
	By Fubini's theorem, we have
	$$\mu^{\otimes d}(\Delta_{jk})=\int_{\Sigma^d}\mathbf{1}_{\{x_j=x_k\}}\ d\mu^{\otimes d}=\int_\Sigma\left(\int_\Sigma\mathbf{1}_{\{x_j=x_k\}}\,d\mu(x_k)\right)d\mu(x_j)=\int_\Sigma \mu(\{x_j\})\,d\mu(x_j)=0.$$
	Consequently, $\mu^{\otimes d}(\mathcal P)=1$.
	
	For $1\leq i\leq N$, define
	$$G_i\colon\Sigma^d\longrightarrow\mathbb R,\qquad G_i(x_1,\ldots,x_d) :=\frac1d\sum_{j=1}^dF_i(x_j).$$
	Then $G_1\equiv1$, and Fubini's theorem gives
	$$\int_{\Sigma^d}G_i\,\mathrm{d}\mu^{\otimes d}
	=\int_\Sigma F_i\,\mathrm{d}\mu.$$
	By Lemma~\ref{lem:finite-integration}, there exist an integer $1\leq r\leq N$, points
	$$(x_{h,1},\ldots,x_{h,d})\in\mathcal P,\qquad 1\leq h\leq r,$$
	and positive weights $\theta_1,\ldots,\theta_r$ with $\sum_{h=1}^r\theta_h=1$ such that
	\begin{equation}\label{eq:finite-orbit-integration}
		\begin{aligned}
				\int_\Sigma F_i\,\mathrm{d}\mu&=\int_{\Sigma^d}G_i\,\mathrm{d}\mu^{\otimes d}=\sum_{h=1}^r\theta_h G_i(x_{h,1},\ldots,x_{h,d})\\
				&=\sum_{h=1}^r\frac{\theta_h}{d} \sum_{j=1}^dF_i(x_{h,j}),\qquad 1\leq i\leq N.
		\end{aligned}
	\end{equation}
	
	We next average over all cyclic shifts of each ordered $d$-tuple $(x_{h,1},\ldots,x_{h,d})$ to construct Hamiltonian diffeomorphisms $\phi_{h,k}$ and positive weights $w_{h,k}$ such that the normalized weighted sums of the G\^ateaux derivatives of $a_\zeta$ are independent of the multiplicities $m_j^\zeta$. For each $1\leq h\leq r$, extend the sequence $(x_{h,j})_{j=1}^d$ periodically in $j$ with period $d$, so that $x_{h,j+d}:=x_{h,j}$. By Lemma~\ref{lem:Hamiltonian-transitivity}, for each $1\leq h\leq r$ and $0\leq k\leq d-1$, there exists $\phi_{h,k}\in\operatorname{Ham}(\Sigma,\omega)$ such that
 	$$\phi_{h,k}(q_j)=x_{h,j+k},\qquad 1\leq j\leq d.$$
	Set
	$$w_{h,k}:=\frac{\theta_h}{d}.$$
	Then
	$$\sum_{h=1}^r\sum_{k=0}^{d-1}w_{h,k}=\sum_{h=1}^r d\ \frac{\theta_h}{d}=\sum_{h=1}^r \theta_h=1,\qquad s:=rd\leq dN.$$
	Now fix an arbitrary $\zeta\in\mathscr{E}_+(Y,\lambda)$. For every $1\leq i\leq N$, we obtain
	\begin{align*}
		\frac1{E_\zeta}\sum_{h=1}^r\sum_{k=0}^{d-1}w_{h,k}Da_\zeta(K_{\phi_{h,k}})[F_i]
		&\xlongequal{\eqref{eq:Hamiltonian-ECH-derivative}}\frac{T_0}{E_\zeta}\sum_{j=1}^dm_j^\zeta\sum_{h=1}^r\sum_{k=0}^{d-1}\frac{\theta_h}{d}F_i(\phi_{h,k}(q_j))\\
		&=\frac{T_0}{E_\zeta}\sum_{j=1}^dm_j^\zeta\sum_{h=1}^r\frac{\theta_h}{d}\sum_{\ell=1}^d F_i(x_{h,\ell})\\
		&\xlongequal{\eqref{eq:finite-orbit-integration}}\frac{T_0}{E_\zeta}\sum_{j=1}^dm_j^\zeta\int_\Sigma F_i\,\mathrm{d}\mu\\
		&\xlongequal{\eqref{eq:ECH-critical-multiplicities}}\int_\Sigma F_i\,\mathrm{d}\mu\\
		&\xlongequal{\eqref{eq:contact-volume-normalized}}\frac1V\int_Y\psi_i\lambda\wedge\mathrm{d}\lambda.
		\end{align*}
	 Since the Hamiltonian diffeomorphisms and the weights were chosen independently of $\zeta$, this proves \eqref{eq:contact-volume-spectral-derivative} simultaneously for all $\zeta\in\mathscr{E}_+(Y,\lambda)$.
	
	We next prove \eqref{eq:common-Reeb-current}. By \eqref{eq:ECH-Reeb-current}, we have
	\begin{align*}
		\frac{V}{E_\zeta}\sum_{h=1}^r\sum_{k=0}^{d-1}w_{h,k}C_{\phi_{h,k}}^\zeta&=\frac{V}{E_\zeta}\sum_{j=1}^dm_j^\zeta\sum_{h=1}^r\frac{\theta_h}{d}\sum_{k=0}^{d-1}\gamma_{x_{h,j+k}}\\
		&=\frac{V}{E_\zeta}\sum_{j=1}^dm_j^\zeta\sum_{h=1}^r\frac{\theta_h}{d}\sum_{\ell=1}^d\gamma_{x_{h,\ell}}\\
		&=\frac{V}{T_0}\sum_{h=1}^r\frac{\theta_h}{d}\sum_{\ell=1}^d\gamma_{x_{h,\ell}}.
	\end{align*}
	The last expression is independent of $\zeta$. Define
	\begin{equation}\label{eq:explicit-common-current}
		C_N:=\frac{V}{T_0}\sum_{h=1}^r\frac{\theta_h}{d}\sum_{\ell=1}^d \gamma_{x_{h,\ell}}.
	\end{equation}
	Combining the coefficients of any repeated fibres, we obtain a positive Reeb current $C_N\in\mathscr{C}(Y,\lambda)$. The preceding computation shows that \eqref{eq:common-Reeb-current} holds simultaneously for all $\zeta\in\mathscr{E}_+(Y,\lambda)$.
	
	Moreover, by \eqref{eq:common-Reeb-current}, \eqref{eq:derivative-current-identity} and \eqref{eq:contact-volume-spectral-derivative}, we obtain
	\begin{align*}
		C_N(\psi_i\lambda)&=\frac{V}{E_\zeta} \sum_{h=1}^r\sum_{k=0}^{d-1} w_{h,k}C_{\phi_{h,k}}^\zeta(\psi_i\lambda)\\
		&=\frac{V}{E_\zeta} \sum_{h=1}^r\sum_{k=0}^{d-1} w_{h,k}Da_\zeta(K_{\phi_{h,k}})[F_i]\\
		&=\int_Y\psi_i\lambda\wedge\mathrm{d}\lambda, \qquad 1\leq i\leq N.
	\end{align*}
	This proves \eqref{eq:contact-volume-current}.
	
	Finally, since $r\leq N$, it follows from \eqref{eq:explicit-common-current} that $C_N$ is supported on at most $rd\leq dN$ simple closed Reeb orbits. Since all the points $x_{h,\ell}$ belong to $\Sigma\setminus A$, the support of $C_N$ is disjoint from the prescribed finite collection of simple closed Reeb orbits. This completes the proof.
\end{proof}

In analogy with the results of Irie \cite[Theorem~1.1]{Irie2021} and of H.~Liu and L.~Liu \cite[Theorems~1.1 and~1.2]{LiuLiu2025}, we deduce from Theorem~\ref{thm:contact-volume} the following result on the weak convergence of positive Reeb currents for a fixed Zoll contact form.

\begin{corollary}
	\label{cor:weak-convergence}
	Under the assumptions of Theorem~\ref{thm:contact-volume}, there exists a sequence $\{C_N\}_{N\geq1}\subset\mathscr{C}(Y,\lambda)$ such that
	\begin{equation}\label{eq:Reeb-current-weak-convergence}
		\lim_{N\to\infty}C_N(\alpha)=\int_Y\alpha\wedge\mathrm{d}\lambda,\qquad \forall \alpha \in \Omega^1(Y).
	\end{equation}
	
	Moreover, each $C_N$ is supported on at most $dN$ simple closed Reeb orbits, and
	$$\operatorname{supp}(C_N) \cap\operatorname{supp}(C_M)=\emptyset \qquad\text{whenever }N\neq M.$$
	For each $N$, there exist an integer $1\leq s_N\leq dN$, Hamiltonian diffeomorphisms $\phi_{N,1},\ldots,\phi_{N,s_N}$ and positive weights $w_{N,1},\ldots,w_{N,s_N}$ with
	$\sum_{h=1}^{s_N}w_{N,h}=1$ such that
	\begin{equation}
		\label{eq:current-commom-representation}
		C_N=\frac{V}{E_\zeta}\sum_{h=1}^{s_N}w_{N,h}C_{\phi_{N,h}}^\zeta
	\end{equation}
	simultaneously for all $\zeta\in\mathscr{E}_+(Y,\lambda)$.
\end{corollary}

\begin{proof}
	Choose a sequence $\{\psi_i\}_{i\geq1}\subset C^\infty(Y,\mathbb R)$ which is dense in $C^0(Y,\mathbb R)$ with respect to the uniform norm and satisfies $\psi_1\equiv1$.
	
	We construct $C_N$ inductively. Suppose that $C_1,\ldots,C_{N-1}$ have been chosen. Applying Theorem~\ref{thm:contact-volume} to 	$\psi_1,\ldots,\psi_N$ and avoiding all the simple closed Reeb orbits appearing in $C_1,\ldots,C_{N-1}$, we obtain a positive Reeb current $C_N$ satisfying
	\begin{equation}\label{eq:finite-current-exactness}
		C_N(\psi_i\lambda)=\int_Y\psi_i\lambda\wedge\mathrm{d}\lambda,\qquad 1\leq i\leq N.
	\end{equation}
	In particular,
	$$C_N(\lambda)=V.$$
	The assertions concerning the supports and the common representation follow from the construction.
	
	Fix $\psi\in C^\infty(Y,\mathbb R)$ and $\eta>0$. Choose $i\geq1$ such that
	$$\|\psi-\psi_i\|_{C^0(Y)}<\eta.$$
	For every $N\geq i$, positivity of $C_N$ and \eqref{eq:finite-current-exactness} imply that
	\begin{align*}
		\left| C_N(\psi\lambda)-\int_Y \psi\lambda\wedge\mathrm{d}\lambda\right|&\leq |C_N((\psi-\psi_i)\lambda)|+\left| \int_Y(\psi-\psi_i)\lambda\wedge\mathrm{d}\lambda\right|\\
		&\leq 2V\|\psi-\psi_i\|_{C^0(Y)} <2V\eta.
	\end{align*}
	Since $\eta>0$ is arbitrary, we conclude that
	$$\lim_{N\to\infty}C_N(\psi\lambda)	=\int_Y\psi\lambda\wedge\mathrm{d}\lambda.$$
	Equation~\eqref{eq:Reeb-current-weak-convergence} now follows from \eqref{eq:Reeb-current-test}.
\end{proof}

The common representation of the currents also gives a simultaneous approximation of contact volume integrals by G\^ateaux derivatives of the functionals $a_\zeta$.

\begin{corollary}\label{cor:ECH-derivative-equidistribution}
	With the notation of Corollary~\ref{cor:weak-convergence}, for every $\psi\in C^\infty(Y,\mathbb R)$, one has
	\begin{equation}\label{eq:ECH-derivative-equidistribution}
		\lim_{N\to\infty}\sup_{\zeta\in\mathscr{E}_+(Y,\lambda)}\Bigg|\frac1{E_\zeta}\sum_{h=1}^{s_N}w_{N,h}Da_\zeta(K_{\phi_{N,h}})[F_\psi]-\frac1V\int_Y\psi\lambda\wedge\mathrm{d}\lambda \Bigg|=0.
	\end{equation}
\end{corollary}

\begin{proof}
	For every $N\geq1$ and every $\zeta\in\mathscr{E}_+(Y,\lambda)$, we have
	$$\frac1V C_N(\psi\lambda) \xlongequal{\eqref{eq:current-commom-representation}}\frac{1}{E_\zeta}\sum_{h=1}^{s_N}w_{N,h}C_{\phi_{N,h}}^\zeta(\psi\lambda)\xlongequal{\eqref{eq:derivative-current-identity}}\frac1{E_\zeta}\sum_{h=1}^{s_N}w_{N,h}Da_\zeta(K_{\phi_{N,h}})[F_\psi].$$
	Since the left-hand side is independent of $\zeta$, the assertion follows from Corollary~\ref{cor:weak-convergence}.
\end{proof}

\subsection{Equidistribution and density of closed Reeb orbits}
\label{subsec:Reeb-equidistribution}
We finally pass from positive Reeb currents to individual simple closed Reeb orbits. The sequence in \cite[Corollary~1.4]{Irie2021} may contain repetitions, as noted in \cite[Remark~1.5]{Irie2021}. The Zoll assumption allows us to perturb the supporting fibres and thereby avoid repetitions.

\begin{corollary}
	\label{cor:Reeb-orbit-equidistribution}
	There exists a sequence $\{\gamma_k\}_{k\geq1}\subset \mathscr{P}_{\mathrm{emb}}(Y,\lambda)$ of pairwise distinct simple closed Reeb orbits such that, for every $\alpha\in\Omega^1(Y)$,
	\begin{equation}\label{eq:Reeb-equidistribution}
		\lim_{n\to\infty}\frac{\int_{\gamma_1}\alpha+\cdots+\int_{\gamma_n}\alpha}{\int_{\gamma_1}\lambda+\cdots+\int_{\gamma_n}\lambda}=\frac{\int_Y\alpha\wedge\mathrm{d}\lambda}{\operatorname{vol}(Y,\lambda)}.
	\end{equation}
	Moreover, let
	$$\mathcal S:=\left\{(k_j)_{j\geq1}\in\mathbb Z_{>0}^{\mathbb N}\ \middle|\ k_1<k_2<\cdots\right\}$$
	be endowed with the topology induced by the product of the discrete topologies on $\mathbb Z_{>0}$. Then
	$$\left\{(k_j)_{j\geq1}\in\mathcal S\ \middle|\ \text{the union of the Reeb orbits }\gamma_{k_j},\ j\geq1,\ \text{is dense in }Y\right\}$$
	is residual in $\mathcal S$ with respect to the
	product topology.
\end{corollary}

\begin{proof}
	By Corollary~\ref{cor:weak-convergence}, there exists a sequence $\{C_N\}_{N\geq1}\subset\mathscr{C}(Y,\lambda)$ such that $C_N(\lambda)=V=\operatorname{vol}(Y,\lambda)$ for every $N\geq1$ and
	$$\lim_{N\to\infty}C_N(\alpha)=\int_Y\alpha\wedge\mathrm{d}\lambda$$
	for every $\alpha\in\Omega^1(Y)$.
	
	Following the argument in the proof of \cite[Corollary~1.4]{Irie2021}, we first construct an equidistributed sequence of simple closed Reeb orbits, possibly with repetitions.
	
	Set $\widehat C_N:=C_N/V$ and write
	$$\widehat C_N=\sum_{j=1}^{k_N}a_{N,j}\gamma_{p_{N,j}},\qquad a_{N,j}>0,\quad p_{N,j}\in\Sigma.$$
	Since every simple closed Reeb orbit of $\lambda$ has period $T_0$, we have
	$$1=\widehat C_N(\lambda)=T_0\sum_{j=1}^{k_N}a_{N,j}.$$
	Thus, setting $\theta_{N,j}:=T_0a_{N,j}$, we obtain
	$$\theta_{N,j}>0,\qquad\sum_{j=1}^{k_N}\theta_{N,j}=1.$$
	
	For every $\alpha\in\Omega^1(Y)$, set
	$$I_\alpha:=\frac{1}{V}\int_Y\alpha\wedge\mathrm{d}\lambda,\qquad A_\alpha(p) 	:=\frac{1}{T_0}\int_{\gamma_p}\alpha.$$
	By \eqref{eq:orbit-average-psi}, we have $A_\alpha(p)=F_{\alpha(R_\lambda)}(p)$. In particular, $A_\alpha\in C^\infty(\Sigma,\mathbb R)$.
	Moreover,
	$$\widehat C_N(\alpha)=\sum_{j=1}^{k_N}a_{N,j}\int_{\gamma_{p_{N,j}}}\alpha=\sum_{j=1}^{k_N}\theta_{N,j}\left(\frac{1}{T_0}\int_{\gamma_{p_{N,j}}}\alpha\right)=\sum_{j=1}^{k_N}\theta_{N,j}A_\alpha(p_{N,j}).$$
	Consequently,
	\begin{equation}\label{eq:Reeb-weighted-limit}
		\lim_{N\to\infty}\sum_{j=1}^{k_N} \theta_{N,j}A_\alpha(p_{N,j})=\lim_{N\to\infty}\widehat C_N(\alpha)=I_\alpha.
	\end{equation}
	
	We next approximate the weights $\theta_{N,j}$ by positive rational numbers summing to one. For each $N\geq1$, choose positive integers $L_N$ and $\ell_{N,1},\ldots,\ell_{N,k_N}$ such that
	\begin{equation}\label{eq:Reeb-rational-approximation}
		\sum_{j=1}^{k_N}\ell_{N,j}=L_N,\qquad\sum_{j=1}^{k_N}\left|\frac{\ell_{N,j}}{L_N}-\theta_{N,j}\right|<\frac{1}{N}.
	\end{equation}
	Such a choice is possible by the density of the rational points in the relative interior of the standard simplex.
	
	For each $N\geq1$, form an ordered list $(x_{N,1},\ldots,x_{N,L_N})$ by listing each $p_{N,j}$ exactly $\ell_{N,j}$ times. Then
	$$\frac{1}{L_N}\sum_{\ell=1}^{L_N}A_\alpha(x_{N,\ell})=\frac{1}{L_N}\sum_{j=1}^{k_N}\ell_{N,j}A_\alpha(p_{N,j})=\sum_{j=1}^{k_N}\frac{\ell_{N,j}}{L_N}A_\alpha(p_{N,j}).$$
	By \eqref{eq:Reeb-rational-approximation}, we obtain
	\begin{align*}
		\left|\frac{1}{L_N}\sum_{\ell=1}^{L_N}A_\alpha(x_{N,\ell})-\widehat C_N(\alpha)\right|&=\left|\sum_{j=1}^{k_N}\left(\frac{\ell_{N,j}}{L_N}-\theta_{N,j}\right)A_\alpha(p_{N,j})\right|\\
		&\leq\|A_\alpha\|_{C^0(\Sigma)}\sum_{j=1}^{k_N}\left|\frac{\ell_{N,j}}{L_N}-\theta_{N,j}\right|\\
		&\leq\frac{\|A_\alpha\|_{C^0(\Sigma)}}{N}.
	\end{align*}
	Combining this estimate with \eqref{eq:Reeb-weighted-limit}, we obtain
	\begin{equation}\label{eq:Reeb-block-limit}
		\lim_{N\to\infty}\frac{1}{L_N}\sum_{\ell=1}^{L_N}A_\alpha(x_{N,\ell})=I_\alpha
	\end{equation}
	for every $\alpha\in\Omega^1(Y)$.
	
	Set
	$$S_0:=0,\qquad S_N:=\sum_{j=1}^N L_j,\qquad N\geq1,$$
	and define a sequence $\{x_n\}_{n\geq1}\subset\Sigma$ by
	$$x_{S_{N-1}+\ell}:=x_{N,\ell},\qquad 1\leq\ell\leq L_N,\quad N\geq1.$$
	Set $a_n:=T_0$ for every $n\geq1$. Since $\inf_{n\geq1}a_n=T_0>0$ and the sequence $\{S_N\}_{N\geq1}$ is strictly increasing, we may apply \cite[Lemma~1.6]{Irie2021} to the sequences $\{a_n\}_{n\geq1}$ and $\{S_N\}_{N\geq1}$. Let $\{n_k\}_{k\geq1}$ be the resulting sequence of positive integers.
	
	For every $\alpha\in\Omega^1(Y)$, set
	$$b_n:=\int_{\gamma_{x_n}}\alpha=T_0A_\alpha(x_n).$$
	Then
	$$\sup_{n\geq1}\frac{|b_n|}{a_n}\leq\|A_\alpha\|_{C^0(\Sigma)}<\infty.$$
	Moreover, by \eqref{eq:Reeb-block-limit}, we have
	$$\lim_{N\to\infty}\frac{\sum_{n=S_{N-1}+1}^{S_N}b_n}{\sum_{n=S_{N-1}+1}^{S_N}a_n}=\lim_{N\to\infty}\frac{1}{L_NT_0}\sum_{\ell=1}^{L_N}T_0A_\alpha(x_{N,\ell})=I_\alpha.$$
	It follows from \cite[Lemma~1.6]{Irie2021} that
	$$\lim_{n\to\infty}\frac{\sum_{k=1}^n b_{n_k}}{\sum_{k=1}^n a_{n_k}}=I_\alpha.$$
	Notice that the sequence $\{n_k\}_{k\geq1}$ is independent of the choice of $\alpha$.
	
	Consequently, setting
	$$p_k:=x_{n_k},\qquad\widetilde\gamma_k:=\gamma_{p_k},$$
	we obtain a sequence $\{\widetilde\gamma_k\}_{k\geq1} \subset\mathscr{P}_{\mathrm{emb}}(Y,\lambda)$ of simple closed Reeb orbits, possibly with repetitions, satisfying
	\begin{equation}
		\label{eq:Reeb-equidistribution-with-repetitions}
		\lim_{n\to\infty}\frac{1}{nT_0}\sum_{k=1}^n\int_{\widetilde\gamma_k}\alpha=\lim_{n\to\infty}\frac{\sum_{k=1}^n b_{n_k}}{\sum_{k=1}^n a_{n_k}}=I_\alpha
		=\frac{1}{V}\int_Y\alpha\wedge\mathrm{d}\lambda
	\end{equation}
	for every $\alpha\in\Omega^1(Y)$.
	
	It remains to remove the repetitions while preserving equidistribution. Fix a Riemannian metric on $\Sigma$ and denote its induced distance by $\operatorname{dist}_\Sigma$. Since every nonempty open subset of $\Sigma$ contains infinitely many points, we may inductively choose points $p_k'\in\Sigma$ satisfying
	$$p_k'\notin\{p_1',\ldots,p_{k-1}'\},\qquad\operatorname{dist}_\Sigma(p_k',p_k)<\frac{1}{k}.$$
	Set $\gamma_k:=\gamma_{p_k'}$. Since distinct points of $\Sigma$ correspond to distinct fibres of $b$, the simple closed Reeb orbits $\gamma_k$ are pairwise distinct.
	
	For every $\alpha\in\Omega^1(Y)$, the function $A_\alpha$ is uniformly continuous on the compact surface $\Sigma$. Consequently,
	$$\lim_{k\to\infty}|A_\alpha(p_k')-A_\alpha(p_k)|=0.$$
	Taking Ces\`aro averages, we obtain
	$$\lim_{n\to\infty}\frac{1}{nT_0}\sum_{k=1}^n\left(\int_{\gamma_k}\alpha-\int_{\widetilde\gamma_k}\alpha\right)=\lim_{n\to\infty}\frac{1}{n}\sum_{k=1}^n\bigl(A_\alpha(p_k')-A_\alpha(p_k)\bigr)=0.$$
	Together with \eqref{eq:Reeb-equidistribution-with-repetitions} and the identity
	$$\sum_{k=1}^n\int_{\gamma_k}\lambda=nT_0,$$
	we obtain
	\begin{align*}
		\lim_{n\to\infty}\frac{\int_{\gamma_1}\alpha+\cdots+\int_{\gamma_n}\alpha}{\int_{\gamma_1}\lambda+\cdots+\int_{\gamma_n}\lambda}&=\lim_{n\to\infty}\frac{1}{nT_0}\sum_{k=1}^n\int_{\gamma_k}\alpha=\lim_{n\to\infty}\frac{1}{nT_0}\sum_{k=1}^n\left(\int_{\gamma_k}\alpha-\int_{\widetilde\gamma_k}\alpha+\int_{\widetilde\gamma_k}\alpha\right)\\
		&=\lim_{n\to\infty}\frac{1}{nT_0}\sum_{k=1}^n\left(\int_{\gamma_k}\alpha-\int_{\widetilde\gamma_k}\alpha\right)+\lim_{n\to\infty}\frac{1}{nT_0}\sum_{k=1}^n\int_{\widetilde\gamma_k}\alpha\\
		&=\frac{1}{V}\int_Y\alpha\wedge\mathrm{d}\lambda.
	\end{align*}
	This proves \eqref{eq:Reeb-equidistribution}.
	
	Finally, let $\mathcal U\subset Y$ be a nonempty open set. Choose a nonnegative smooth function $\psi\not\equiv0$ satisfying $\operatorname{supp}(\psi)\subset\mathcal U$. Applying \eqref{eq:Reeb-equidistribution} to $\alpha=\psi\lambda$, we obtain
	$$\lim_{n\to\infty}\frac{1}{nT_0}\sum_{k=1}^n\int_{\gamma_k}\psi\lambda=\frac{1}{V}\int_Y\psi\lambda\wedge\mathrm{d}\lambda>0.$$
	If only finitely many of the orbits $\gamma_k$ intersected $\mathcal U$, the sum on the left-hand side would be eventually constant and the limit would be zero. Hence infinitely many of the orbits $\gamma_k$ intersect every nonempty open subset of $Y$. It follows that
	$$\overline{\bigcup_{k\geq1}\gamma_k}=Y.$$
 
	We now follow the Baire category argument in the proof of \cite[Theorem~1.1]{Irie2015}. Let $\{\mathcal U_i\}_{i\geq1}$ be a countable basis of nonempty open sets in $Y$. For each 	$i\geq1$, set
	$$\mathcal S_i:=\left\{(k_j)_{j\geq1}\in\mathcal S\ \middle|\ \gamma_{k_j}\cap\mathcal U_i\neq\emptyset\text{ for some }j\geq1\right\}.$$
	Since the condition $\gamma_{k_j}\cap\mathcal U_i\neq\emptyset$ depends only on the $j$-th coordinate, $\mathcal S_i$ is open in $\mathcal S$.
	
	\medskip
	\noindent
	\textbf{Claim.}
	\textit{For every $i\geq1$, the set $\mathcal S_i$ is dense in $\mathcal S$.}
	\medskip
	
	Indeed, let $\mathcal O\subset\mathcal S$ be a nonempty open set. By the definition of the product topology, there exist positive integers $k_1<\cdots<k_m$ such that
	$$\left\{(\ell_j)_{j\geq1}\in\mathcal S\ \middle|\ \ell_j=k_j,\quad 1\leq j\leq m\right\}\subset\mathcal O.$$
	Since infinitely many of the orbits $\gamma_k$ intersect $\mathcal U_i$, we may choose $k_{m+1}>k_m$ such that
	$$\gamma_{k_{m+1}}\cap\mathcal U_i\neq\emptyset.$$
	Extending $k_1,\ldots,k_{m+1}$ to a strictly increasing sequence of positive integers, we obtain an element of $\mathcal O\cap\mathcal S_i$. Thus $\mathcal S_i$ is dense in $\mathcal S$. This completes the proof of the Claim.
	
	Since $\{\mathcal U_i\}_{i\geq1}$ is a basis for the topology of $Y$, we have
	$$\bigcap_{i\geq1}\mathcal S_i=\left\{(k_j)_{j\geq1}\in\mathcal S\ \middle|\ \overline{\bigcup_{j\geq1}\gamma_{k_j}}=Y\right\}.$$
	The right-hand side is therefore residual in $\mathcal S$. This completes the proof.
\end{proof}

\begin{remark}
	For a Zoll contact form, the existence of an equidistributed sequence of simple closed Reeb orbits in the sense of \cite[Corollary~1.4]{Irie2021} also follows directly from the principal $S^1$-bundle structure.
	
	Indeed, since $\Sigma$ is compact and metrizable, $\mu$ is a non-atomic uniformly regular probability measure on $\Sigma$. By \cite[Proposition~6.7]{KakolSobotaZdomskyy2023}, there exists a sequence of pairwise distinct points $\{p_j\}_{j\geq1}\subset\Sigma$ which is equidistributed
	with respect to $\mu$. That is, for every $G\in C^0(\Sigma,\mathbb R)$, one has
	$$\lim_{N\to\infty}\frac1N\sum_{j=1}^N G(p_j)=\int_\Sigma G\,\mathrm{d}\mu.$$ 
	Then, for every $\psi\in C^\infty(Y,\mathbb R)$, \eqref{eq:orbit-average-psi} and \eqref{eq:contact-volume-normalized} give
	$$\lim_{N\to\infty}\frac{1}{NT_0}\sum_{j=1}^N\int_{\gamma_{p_j}}\psi\lambda=\lim_{N\to\infty}\frac1N\sum_{j=1}^N F_\psi(p_j)=\int_\Sigma F_\psi\,\mathrm{d}\mu=\frac1V\int_Y\psi\lambda\wedge\mathrm{d}\lambda.$$
	Thus, by \eqref{eq:Reeb-current-test},
	$$\lim_{N\to\infty}\frac{1}{NT_0}\sum_{j=1}^N\gamma_{p_j}=\frac{\mathrm{d}\lambda}{V}$$
	weakly as currents.
	
	Theorem~\ref{thm:contact-volume} further provides an exact representation of finitely many contact volume integrals in terms of the G\^ateaux derivatives of the functionals $a_\zeta$, with a common choice of Hamiltonian diffeomorphisms and weights for all $\zeta\in\mathscr{E}_+(Y,\lambda)$. Moreover, the resulting positive Reeb current is supported on at most $dN$ simple closed Reeb orbits and can be chosen to avoid any prescribed finite collection of simple closed Reeb orbits. Corollary~\ref{cor:ECH-derivative-equidistribution} also shows that the corresponding approximation of contact volume integrals is uniform over all ECH classes with positive spectral invariant.
\end{remark}

\section{An ECH proof of Funk's theorem}
\label{sec:Funk}

In this section, we give an alternative proof of Funk's necessary condition for conformal Zoll deformations of the round two-sphere using the right derivatives of ECH spectral invariants.

The problem of characterizing the infinitesimal conformal deformations of the round sphere through Zoll metrics with fixed common minimal period was originally proposed by Hilbert. Funk \cite{Funk1913} proved that the initial conformal variation of such a deformation must be an odd function. The converse was subsequently established by Guillemin \cite[Section~1]{Guillemin1976}.

Our approach is based on the bounds obtained in Proposition~\ref{pro:right-derivative-extrema} and the rigidity of the right derivatives in \eqref{eq:right-derivative-rigidity}. We first establish exact formulas for the right derivatives of ECH spectral invariants at the minimal Reeb action. We then apply these formulas to conformal deformations of the round sphere and characterize the oddness of the initial conformal variation in terms of the differentiability and stationarity of a single ECH spectral invariant.

\subsection{Exact derivative formulas at the minimal action}
\label{subsec:minimal-action-right-derivatives}

Let $(Y,\lambda)$ be a closed connected contact three-manifold with $\lambda$ Zoll, and write $\xi=\ker\lambda$. Denote by $T_0$ the common minimal period of its Reeb orbits and by $b\colon Y\to\Sigma$ the associated principal $S^1$-bundle.

We first consider the case in which the common spectral value of $\sigma$ and $U\sigma$ coincides with the minimal symplectic action.

\begin{proposition}\label{pro:minimal-action-right-derivatives}
	Suppose that $\sigma\in\mathrm{ECH}(Y,\xi)$ satisfies $U\sigma\neq0$ and
	\begin{equation}\label{eq:minimal-common-spectral-value}
		c_\sigma^{\mathrm{ECH}}(Y,\lambda)=c_{U\sigma}^{\mathrm{ECH}}(Y,\lambda)=T_0.
	\end{equation}
	Then, for every $K\in C^\infty(\Sigma,\mathbb R)$, one has
	\begin{equation}\label{eq:minimal-action-right-derivatives}
		a_\sigma(K)=T_0\max K,\qquad a_{U\sigma}(K)=T_0\min K.
	\end{equation}
	In particular,
	\begin{equation}\label{eq:minimal-action-spectral-gap}
		a_\sigma(K)-a_{U\sigma}(K)=T_0(\max K-\min K).
	\end{equation}
\end{proposition}

\begin{proof}
	By \eqref{eq:minimal-common-spectral-value}, we have $m_\sigma=m_{U\sigma}=1$. For each $\zeta\in\{\sigma,U\sigma\}$, let $\ell_\zeta^+$ and $\ell_\zeta^-$ be the nonnegative integers in Proposition~\ref{pro:right-derivative-extrema}. By \eqref{eq:right-derivative-integer-bounds},
	$$\ell_\zeta^++\ell_\zeta^-\leq1.$$
	
	Let $\chi_{p,r}$ be the cutoff function defined in \eqref{eq:right-derivative-cutoff}. By \eqref{eq:cutoff-right-derivatives},
	$$a_\zeta(\chi_{p,r})=\ell_\zeta^+T_0,\qquad a_\zeta(-\chi_{p,r})=-\ell_\zeta^-T_0.$$
	Since both $\chi_{p,r}$ and $-\chi_{p,r}$ are nonconstant, \eqref{eq:right-derivative-bounds} and \eqref{eq:right-derivative-rigidity} imply that
	$$a_{U\sigma}(\chi_{p,r})<a_\sigma(\chi_{p,r}),\qquad a_{U\sigma}(-\chi_{p,r})<a_\sigma(-\chi_{p,r}).$$
	Consequently,
	$$\ell_{U\sigma}^+<\ell_\sigma^+,\qquad\ell_\sigma^-<\ell_{U\sigma}^-.$$
	Since all these integers belong to $\{0,1\}$, we obtain
	$$\ell_\sigma^+=\ell_{U\sigma}^-=1,\qquad \ell_\sigma^-=\ell_{U\sigma}^+=0.$$
	In particular,
	$$\ell_\sigma^++\ell_\sigma^-	=\ell_{U\sigma}^++\ell_{U\sigma}^-=1.$$
	Applying \eqref{eq:right-derivative-extrema-exact} to $\sigma$ and $U\sigma$ gives
	$$a_\sigma(K)=T_0\max K,\qquad a_{U\sigma}(K)=T_0\min K.$$
	Equation~\eqref{eq:minimal-action-spectral-gap} follows by subtraction.
\end{proof}

Combining Proposition~\ref{pro:minimal-action-right-derivatives} with the left derivative formula \eqref{eq:ECH-left-derivative}, we obtain the following differentiability criterion.

\begin{corollary}\label{cor:minimal-action-differentiability}
	Under the assumptions of Proposition~\ref{pro:minimal-action-right-derivatives}, let $\lambda_\varepsilon=e^{f_\varepsilon}\lambda$ be a smooth one-parameter family of contact forms with $f_0\equiv0$, and let $F$ be defined by \eqref{eq:f-H-F}. Then
	\begin{equation}\label{eq:minimal-action-sigma-derivatives}
		\left.\frac{\mathrm{d}}{\mathrm{d}\varepsilon}c_\sigma^{\mathrm{ECH}}(Y,\lambda_\varepsilon)\right|_{\varepsilon=0^+}=T_0\max F,\qquad\left.\frac{\mathrm{d}}{\mathrm{d}\varepsilon}c_\sigma^{\mathrm{ECH}}(Y,\lambda_\varepsilon)\right|_{\varepsilon=0^-}=T_0\min F,
	\end{equation}
	and
	\begin{equation}\label{eq:minimal-action-Usigma-derivatives}
		\left.\frac{\mathrm{d}}{\mathrm{d}\varepsilon}c_{U\sigma}^{\mathrm{ECH}}(Y,\lambda_\varepsilon)\right|_{\varepsilon=0^+}=T_0\min F,\qquad \left.\frac{\mathrm{d}}{\mathrm{d}\varepsilon} c_{U\sigma}^{\mathrm{ECH}}(Y,\lambda_\varepsilon)\right|_{\varepsilon=0^-}=T_0\max F.
	\end{equation}
	
	Consequently, for each $\zeta\in\{\sigma,U\sigma\}$, the absolute difference between the right and left derivatives is given by
	\begin{equation}\label{eq:minimal-action-one-sided-gap}
		|a_\zeta(F)+a_\zeta(-F)|=T_0(\max F-\min F).
	\end{equation}
	
	In particular, for $\zeta\in\{\sigma,U\sigma\}$, the function $\varepsilon\mapsto c_\zeta^{\mathrm{ECH}}(Y,\lambda_\varepsilon)$ is differentiable at $\varepsilon=0$ if and only if $F$ is constant. More precisely, for every $c\in\mathbb R$, one has
	\begin{equation}\label{eq:minimal-action-differentiability}
		\left.\frac{\mathrm{d}}{\mathrm{d}\varepsilon} c_\zeta^{\mathrm{ECH}}(Y,\lambda_\varepsilon) \right|_{\varepsilon=0} =T_0c \quad\Longleftrightarrow\quad F\equiv c.
	\end{equation}
\end{corollary}

\begin{proof}
	By \eqref{eq:ECH-right-derivative} and \eqref{eq:minimal-action-right-derivatives},
	$$a_\sigma(F)=T_0\max F,\qquad a_{U\sigma}(F)=T_0\min F.$$
	Applying \eqref{eq:ECH-left-derivative} gives
	$$-a_\sigma(-F)=-T_0\max(-F)=T_0\min F$$
	and
	$$-a_{U\sigma}(-F)=-T_0\min(-F)=T_0\max F.$$
	This proves \eqref{eq:minimal-action-sigma-derivatives} and \eqref{eq:minimal-action-Usigma-derivatives}.

	Subtracting the left derivative from the right derivative in each case and taking absolute values gives \eqref{eq:minimal-action-one-sided-gap}.
	
	It follows that, for either class, the right and left derivatives coincide if and only if $\max F=\min F$. If $F\equiv c$, their common value is $T_0c$. The remaining assertions follow.
	\end{proof}

\subsection{Conformal deformations of the round sphere}
\label{subsec:round-sphere-deformations}
Let $M=S^2$ be the two-sphere equipped with the standard round metric $g_0$ of constant Gaussian curvature $1$. Consider a smooth one-parameter family of conformal metrics
\begin{equation}\label{eq:round-conformal-deformation}
	g_\varepsilon=e^{2h_\varepsilon}g_0,\qquad h_0\equiv0,
\end{equation}
and set
\begin{equation}\label{eq:round-initial-variation}
	H:=\left. \frac{\partial h_\varepsilon}{\partial\varepsilon}\right|_{\varepsilon=0}.
\end{equation}

Denote by $\pi\colon T^*M\to M$ the canonical projection and by $\lambda_M$ the Liouville form on $T^*M$. Set
$$Y:=S_{g_0}^*M,\qquad\lambda:=\lambda_M|_Y,\qquad\xi:=\ker\lambda.$$
For each $\varepsilon$, define the radial diffeomorphism
$$\Psi_\varepsilon\colon Y\longrightarrow S_{g_\varepsilon}^*M,\qquad
\Psi_\varepsilon(q,p)=\bigl(q,e^{h_\varepsilon(q)}p\bigr).$$
Indeed, since
$$|p|_{g_\varepsilon}=e^{-h_\varepsilon(q)}|p|_{g_0},$$
we have $|e^{h_\varepsilon(q)}p|_{g_\varepsilon}=1$ for every $(q,p)\in Y$. By the definition of the Liouville form,
\begin{equation}\label{eq:round-contact-deformation}
	\lambda_\varepsilon:=\Psi_\varepsilon^*\bigl(\lambda_M|_{S_{g_\varepsilon}^*M}\bigr)=e^{h_\varepsilon\circ\pi}\lambda.
\end{equation}
The Reeb flow of $\lambda_\varepsilon$ is conjugate to the unit-speed geodesic flow of $g_\varepsilon$ under the standard identification of the unit tangent and cotangent bundles.

Since every unit-speed geodesic of $g_0$ is a great circle of length $2\pi$, the contact form $\lambda$ is Zoll with common minimal Reeb period $T_0=2\pi$. The associated principal $S^1$-bundle can be identified with
$$b\colon Y\longrightarrow S_m^2,\qquad b(q,p)=q\times p^\sharp,$$
where $p^\sharp$ denotes the metric dual of $p$ with respect to $g_0$ and $S_m^2$ denotes the sphere of oriented great circles. For every $m\in S_m^2$, let
$$C_m:=\{q\in M\mid\langle q,m\rangle=0\}$$
be the corresponding great circle.

The first variation of the conformal factor in \eqref{eq:round-contact-deformation} is $H\circ\pi$. Hence its orbit average, as defined in \eqref{eq:f-H-F}, is given by
\begin{equation}\label{eq:round-orbit-average}
	F(m)=\frac1{2\pi}\int_{C_m}H\,\mathrm{d}s_{g_0},\qquad m\in S_m^2.
\end{equation}

The manifold $Y$ is diffeomorphic to the lens space $L(2,1)$, which is the quotient of
$$S^3=\{(z_1,z_2)\in\mathbb C^2\mid |z_1|^2+|z_2|^2=1\}$$
by the free $\mathbb Z/2\mathbb Z$-action generated by
$$(z_1,z_2)\longmapsto \bigl(e^{\pi i}z_1,e^{\pi i}z_2\bigr)=(-z_1,-z_2),$$
see \cite[Section~4.2]{CristofaroGardinerMazzucchelli2020}. Recall from \eqref{eq:round-common-ECH} that the fixed nonzero class $\sigma\in\mathrm{ECH}(Y,\xi)$ satisfies $U\sigma\neq0$ and
$$c_\sigma^{\mathrm{ECH}}(Y,\lambda)=c_{U\sigma}^{\mathrm{ECH}}(Y,\lambda)=2\pi.$$
We use this class throughout this section.

We next recall a classical result of Funk \cite{Funk1913} on the kernel of the great circle transform. See also \cite[Theorem~1.4.2]{PaternainSaloUhlmann2023}. For completeness, we give an elementary proof based on the self-adjointness of the great circle transform and the Stone--Weierstrass theorem.

\begin{lemma}\label{lem:great-circle-transform}
	Let $H\in C^\infty(M,\mathbb R)$ and define $F$ by \eqref{eq:round-orbit-average}. Then $F\equiv0$ if and only if
	$$H(q)+H(-q)=0\qquad\text{for every }q\in M.$$
	More generally, for every $c\in\mathbb R$, $F\equiv c$ if and only if 
	$$H(q)+H(-q)=2c$$
	for every $q\in M$.
\end{lemma}

\begin{proof}
	We identify both $M$ and $S_m^2$ with the standard unit sphere $S^2$. Define the normalized great circle transform by
	$$\mathcal R H(m):=\frac1{2\pi}\int_{C_m}H\,\mathrm{d}s_{g_0}.$$
	Thus $F=\mathcal R H$.
	
	Since each great circle is invariant under the antipodal map, the integral of every odd function over a great circle vanishes. It follows that
	$$\mathcal R H=\mathcal R H_{\mathrm{even}},\qquad H_{\mathrm{even}}(q):=\frac{H(q)+H(-q)}2.$$
	
	We show that $\mathcal R$ is injective on the space of smooth even functions. Let $G$ be a smooth even function satisfying $\mathcal R G\equiv0$. Denote by $\mathrm{d}A_0$ the standard area measure on $S^2$.
	
	We first recall that the normalized great circle transform is self-adjoint with respect to the standard area measure on $S^2$ \cite[Section~2.2]{Ivaki2017}. More precisely, for every $G,P\in C^\infty(S^2,\mathbb R)$, one has
	\begin{equation}\label{eq:great-circle-self-adjoint}
		\int_{S^2}(\mathcal R G)P\,\mathrm{d}A_0=\int_{S^2}G(\mathcal R P)\,\mathrm{d}A_0.
	\end{equation}
	Indeed, consider the incidence manifold
	$$\mathcal I:=\{(q,m)\in S^2\times S^2\mid\langle q,m\rangle=0\}.$$
	Choosing $m$ uniformly on $S^2$ and then $q$ uniformly on $C_m$ defines an $\mathrm{SO}(3)$-invariant probability measure on $\mathcal I$. Since $\mathrm{SO}(3)$ acts transitively on $\mathcal I$, this invariant probability measure is unique. The involution $(q,m)\mapsto(m,q)$ commutes with the $\mathrm{SO}(3)$-action and therefore preserves this measure. Integrating $G(q)P(m)$ over $\mathcal I$ gives \eqref{eq:great-circle-self-adjoint}.
	
	Fix $v\in S^2$ and an integer $k\geq0$. Set
	$$P_{v,k}(x):=\langle x,v\rangle^{2k}.$$
	For every $q\in S^2$, the orthogonal projection of $v$ onto $q^\perp$ has length $\sqrt{1-\langle q,v\rangle^2}$. 	Parametrizing the great circle $C_q$, we obtain
	$$\mathcal R P_{v,k}(q)=c_k\bigl(1-\langle q,v\rangle^2\bigr)^k,$$
	where
	$$c_k:=\frac1{2\pi}\int_0^{2\pi}\cos^{2k}t\,\mathrm{d}t>0.$$
	Since $\mathcal R G\equiv0$, \eqref{eq:great-circle-self-adjoint} gives
	$$\int_{S^2}G(q)\bigl(1-\langle q,v\rangle^2\bigr)^k\,\mathrm{d}A_0(q)=0.$$
	Expanding the integrand and arguing by induction on $k$, we obtain
	$$\int_{S^2}G(q)\langle q,v\rangle^{2k} \,\mathrm{d}A_0(q)=0$$
	for every $v\in S^2$ and every integer $k\geq0$.
	
	By homogeneity, the same identity holds for every $v\in\mathbb R^3$. Comparing the coefficients of the resulting polynomial in $v$, we conclude that
	$$\int_{S^2}G(q)P(q)\,\mathrm{d}A_0(q)=0$$
	for every even polynomial $P$ on $\mathbb R^3$. Since $G$ is even, the same identity holds for every odd polynomial and hence for every polynomial.
	
	By the Stone--Weierstrass theorem, the restrictions of polynomials to $S^2$ are dense in $C^0(S^2,\mathbb R)$ with respect to the uniform norm. Approximating $G$ uniformly by such polynomials, we obtain
	$$\int_{S^2}G^2\,\mathrm{d}A_0=0.$$
	Thus $G\equiv0$.
	
	Applying this conclusion to $H_{\mathrm{even}}$ proves that $\mathcal R H\equiv0$ if and only if $H$ is odd. Finally, since $\mathcal R1=1$, applying the preceding result to $H-c$ gives
	$$F\equiv c\quad\Longleftrightarrow\quad H(q)+H(-q)=2c$$
	for every $q\in S^2$.
\end{proof}

We now characterize the initial conformal variation in terms of the differentiability of ECH spectral invariants and prove Theorem~\ref{thm:Funk-spectral-characterization}.

\begin{proof}[Proof of Theorem~\ref{thm:Funk-spectral-characterization}]
	Fix $\zeta\in\{\sigma,U\sigma\}$. By \eqref{eq:round-common-ECH}, the assumptions of Proposition~\ref{pro:minimal-action-right-derivatives} are satisfied with $T_0=2\pi$. Hence \eqref{eq:minimal-action-one-sided-gap} gives
	$$|a_\zeta(F)+a_\zeta(-F)|=2\pi(\max F-\min F).$$
	It follows that the right and left derivatives of $c_\zeta^{\mathrm{ECH}}(Y,\lambda_\varepsilon)$ at $\varepsilon=0$ coincide if and only if $\max F=\min F$. This proves the equivalence of (i) and (ii).
	
	By Lemma~\ref{lem:great-circle-transform}, for every $c\in\mathbb R$, one has
	$$F\equiv c\quad\Longleftrightarrow\quad H(q)+H(-q)=2c
	\quad\text{for every }q\in M.$$
	This proves the equivalence of (ii) and (iii).
	
	If $F\equiv c$, then 	\eqref{eq:minimal-action-right-derivatives} gives $a_\zeta(F)=T_0c=2\pi c$. Since the derivative exists, this proves \eqref{eq:round-ECH-derivative}.
	
	Finally, the derivative at $\varepsilon=0$ exists and vanishes if and only if $F\equiv0$. By Lemma~\ref{lem:great-circle-transform}, this is equivalent to the oddness of $H$.
\end{proof}

\subsection{Proof of Funk's theorem}
\label{subsec:proof-Funk}
We now recover Funk's necessary condition as a consequence of Theorem~\ref{thm:Funk-spectral-characterization}.

\begin{corollary}[Funk {\cite{Funk1913}}]
	\label{cor:Funk}
	Let $\{g_\varepsilon=e^{2h_\varepsilon}g_0\}_{|\varepsilon|<\varepsilon_0}$ be a smooth one-parameter family of Zoll metrics on $M$ with $h_0\equiv0$. Suppose that every unit-speed geodesic of $g_\varepsilon$ has minimal period $2\pi$ for every $|\varepsilon|<\varepsilon_0$. Then the function
	$$H:=\left.\frac{\partial h_\varepsilon}{\partial\varepsilon}\right|_{\varepsilon=0}$$
	is odd.
\end{corollary}

\begin{proof}
	Consider the corresponding family of contact forms
	$$\lambda_\varepsilon=e^{h_\varepsilon\circ\pi}\lambda$$
	on $Y=S_{g_0}^*S^2$. By assumption, every simple closed Reeb orbit of $\lambda_\varepsilon$ has action $2\pi$ for all sufficiently small $|\varepsilon|$.
	
	Fix the class $\sigma$ in \eqref{eq:round-common-ECH}. By spectrality of ECH spectral invariants,
	$$c_\sigma^{\mathrm{ECH}}(Y,\lambda_\varepsilon)\in2\pi\mathbb Z_{\geq0}.$$
	Since the function $\varepsilon\mapsto c_\sigma^{\mathrm{ECH}}(Y,\lambda_\varepsilon)$ is continuous and $c_\sigma^{\mathrm{ECH}}(Y,\lambda)=2\pi$, it follows that $c_\sigma^{\mathrm{ECH}}(Y,\lambda_\varepsilon)=2\pi$ for all sufficiently small $|\varepsilon|$. In particular,
	$$\left.\frac{\mathrm{d}}{\mathrm{d}\varepsilon}c_\sigma^{\mathrm{ECH}}(Y,\lambda_\varepsilon)\right|_{\varepsilon=0}=0.$$
	By Theorem~\ref{thm:Funk-spectral-characterization}, we conclude that $H(q)+H(-q)=0$ for every $q\in S^2$. This proves the assertion.
\end{proof}

\begin{remark}
	Theorem~\ref{thm:Funk-spectral-characterization} applies to arbitrary smooth conformal deformations of the round sphere. In particular, the oddness of the initial conformal variation is characterized by the existence and vanishing of the derivative of either of the spectral invariants in \eqref{eq:round-common-ECH} at $\varepsilon=0$.
	
	Together with Guillemin's converse \cite{Guillemin1976}, this gives a spectral characterization of the infinitesimal conformal variations that can be realized by Zoll deformations with fixed common minimal period $2\pi$.
\end{remark}

\makeatletter
\def\@biblabel#1{[#1]}
\makeatother
\providecommand{\bysame}{\leavevmode\hbox to3em{\hrulefill}\thinspace}
\providecommand{\MR}{\relax\ifhmode\unskip\space\fi MR }
\providecommand{\MRhref}[2]{%
  \href{http://www.ams.org/mathscinet-getitem?mr=#1}{#2}
}
\providecommand{\href}[2]{#2}

\end{document}